\documentclass[a4paper,10pt]{amsart}
\usepackage[utf8]{inputenc}
\usepackage[english]{babel}
\usepackage[T1]{fontenc}

\usepackage{amsmath}
\allowdisplaybreaks
\usepackage{amssymb}
\usepackage{amsfonts}
\usepackage{upgreek}
\usepackage{bbm}
\usepackage{wasysym}
\usepackage{stmaryrd}
\usepackage{bbold}
\usepackage{mathtools}
\usepackage{enumitem}
\usepackage{fancybox}
\usepackage{wrapfig}
\usepackage[hmargin=3cm,vmargin=2cm]{geometry}
\usepackage{tikz}
\usepackage{caption}
\usepackage{subcaption}
\usepackage{graphicx}
\usepackage{float}
\usetikzlibrary{patterns}
\usepackage[all,cmtip]{xy}
\usepackage[colorlinks=true,citecolor=blue,hypertexnames=false]{hyperref}
\usepackage{comment}

\theoremstyle{plain}
\newtheorem{thm}{Theorem}[section]
\newtheorem{lem}[thm]{Lemma}
\newtheorem{prop}[thm]{Proposition}
\newtheorem{cor}[thm]{Corollary}

\theoremstyle{definition}
\newtheorem{defi}[thm]{Definition}
\newtheorem{nota}[thm]{Notation}
\newtheorem{ex}[thm]{Example}
\newtheorem{rem}[thm]{Remark}

\DeclareMathOperator{\spa}{span}
\DeclareMathOperator{\tr}{Tr}
\DeclareMathOperator{\Id}{Id}
\DeclareMathOperator{\id}{id}

\DeclareMathOperator{\rep}{Rep}
\DeclareMathOperator{\irr}{Irr}
\DeclareMathOperator{\mor}{Mor}

\renewcommand{\AA}{\mathcal{A}}
\newcommand{\B}{\mathcal{B}}
\newcommand{\BB}{\mathcal{B}}
\newcommand{\C}{\mathbb{C}}

\newcommand{\E}{\mathbb{E}}
\newcommand{\F}{\mathcal{F}}

\newcommand{\G}{\mathbb{G}}
\newcommand{\h}{\mathcal{H}}
\newcommand{\HH}{\mathbb{H}}
\newcommand{\N}{\mathbb{N}}
\newcommand{\R}{\mathbb{R}}

\newcommand{\e}{\mathcal{E}}
\newcommand{\uu}{\mathbb{1}}
\newcommand{\nt}{\Rightarrow}
\newcommand{\moeqsym}{\sim_{\mathrm{m}}}
\newcommand{\moeq}{\mathfrak{e}}
\newcommand{\tme}[2]{{#2}^{#1}}

\newcommand{\GL}{\mathrm{GL}}

\newcommand{\nes}{\kappa}
\newcommand{\into}{\hookrightarrow}
\newcommand{\hil}{\mathrm{Hilb}}

\newcommand{\pdot}{\odot}

\newcommand{\rop}{D}
\newcommand{\lop}{S}

\newcommand{\com}{\Delta}
\newcommand{\cou}{\varepsilon}
\newcommand{\pol}{\mathcal{O}}
\DeclareMathOperator{\xbox}{\otimes}

\renewcommand{\P}{\mathcal{P}}

\newcommand{\TLJ}{\mathcal{TLJ}}

\numberwithin{equation}{section}

\tikzset{
shaded/.style = {fill=red!10!blue!20!gray!30!white},
Tbox/.style = {circle, draw, thick, fill=white, opaque},
PAdefn/.style = {scale=.7,baseline},
PAdefn:partition/.style = {scale=.6,baseline=7ex},
PAdefn:iota/.style = {scale=.6,baseline=10ex},
}

\title[subfactor planar algebras and ergodic actions]{Subfactor planar algebras and ergodic actions of compact quantum groups}
\author{Frank Taipe}
\address{Instituto de Matemática y Ciencias Afines, Universidad Nacional de Ingeniería, Lima, Peru}
\email{frank.taipe@imca.edu.pe}
\author{Simeng Wang}
\address{Institute for Advanced Study in Mathematics, Harbin Institute of Technology, Harbin, China}
\email{simeng.wang@hit.edu.cn}
\date{}


\hypersetup{%
pdfauthor={Frank Taipe and Simeng Wang},
pdftitle={Subfactor planar algebras and ergodic actions of compact quantum groups},
}

\begin{document}

\begin{abstract}
We establish an equivalence of categories between the category of subfactor planar algebras and that of a natural class of ergodic actions of compact quantum groups~-- more precisely, of planar-type braided commutative Yetter--Drinfeld C*-algebras over free orthogonal quantum groups. Based on the Tannaka--Krein reconstruction techniques in Pinzari--Roberts \cite{PR07} and Freslon--Taipe--Wang \cite{FTW23}, our approach is purely combinatorial and diagrammatic, using simply the data of partition categories and subfactor planar algebras.
\end{abstract}

\maketitle
\hypersetup{linkcolor=black}
\tableofcontents
\hypersetup{linkcolor=red}

\section{Introduction}

The pursuit of symmetry in mathematics has undergone a profound transformation with the rise of noncommutative geometry and operator algebraic quantum group theory. In the classical setting, group actions on topological or algebraic structures serve as a fundamental tool for understanding geometry and dynamics. When passing to the quantum realm, where spaces are replaced by operator algebras and commutative notions are generalized, compact quantum groups arise as natural analogues of classical compact groups. Introduced by Woronowicz in the 1980s, {\em compact quantum groups} encapsulate noncommutative symmetries via a pair $(A,\Delta)$, where $A$ is a unital $C^*$-algebra and $\Delta\colon A\to A\otimes A$ is a coassociative comultiplication satisfying certain density conditions \cite{W87}. The quantum symmetries of spaces and operator algebras can then be formulated and understood through {\em actions} of quantum groups on operator algebras.

Concurrently, another description of quantum symmetries emerged from Jones' theory of {subfactors} \cite{J83}: an inclusion of von Neumann algebras of finite index, together with its standard invariant, captures a notion of symmetry beyond that of groups, naturally arising from mathematical physics and operator algebras. Moreover, emerging from the study of subfactors, {\em planar algebras}, also introduced by Jones, offer a diagrammatic calculus encoding the standard invariant of a subfactor \cite{J21}. At their core, planar algebras are algebraic structures governed by the operations of planar tangles: embedded boxes and strings in the plane define multilinear maps between spaces, respecting isotopy and composition. This elegant framework has not only revolutionized subfactor theory but has also provided new tools for quantum topology, category theory, and the representation theory of Drinfeld--Jimbo quantum groups.

Although compact quantum groups and planar algebras were developed in largely disjoint contexts, the emergence of tensor categories and fusion rules as a unifying language has brought them into closer conceptual proximity. In recent decades, the relation between the two fields has been fruitfully investigated, though a complete picture remains elusive. A first connection was found by Banica \cite{B99-subfactors}, who showed that representation categories of compact quantum groups give rise to Popa's standard $\lambda$-lattices \cite{P95}~-- an equivalent description of the standard invariant of a subfactor. In a parallel line, Nikshych and Vainerman \cite{NV00-2} prove that every finite index finite depth subfactor is completely determined by a finite quantum groupoid together with a coideal $*$-subalgebra. Conversely, Pinzari and Roberts construct ergodic actions of the quantum group $SU_{q}(2)$ from finite index subfactors \cite{PR10}; and Tarrago and Wahl establish a correspondence between subfactor planar subalgebras of a fixed graph planar algebra associated with the bipartite graph of a finite-dimesional C*-algebra inclusion $\C \subset A$ and compact quantum group actions of centrally ergodic type on $A$, recasting free wreath products of quantum automorphism groups in standard invariant language \cite{TW18}.

This paper presents one of the first one-to-one correspondences from subfactor planar algebras to that of a natural diagrammatic class of ergodic actions of compact quantum groups. We state our main result below and refer to Section~\ref{sec:preliminaries} for any terminology left unexplained.

\begin{thm}\label{thm:intro}
Consider a real number $\delta\geq\sqrt{2}$, a real number $q\in ]-1,0[$ such that $-(q+q^{-1} )=\delta^{2} $, and a matrix $F\in\GL(N,\C)$ with $2\leq N\leq \delta^{2}$, $F\bar{F} = \Id_{N}$ and $\tr(F^{*}F) = \delta^{2}$. There is an equivalence of categories between any two of the following categories:
\begin{enumerate}[label=\textup{(\arabic*)}]
\item the category of subfactor planar algebras of modulus $\delta$;
\item the category of planar-type braided commutative Yetter--Drinfeld C*-algebras over the free orthogonal quantum group $O^{+}_{F}$;
\item the category of planar-type braided commutative Yetter--Drinfeld C*-algebras over the quantum group $SU_{q}(2)$.
\end{enumerate}
\end{thm}

Our construction of the equivalences is very simple, and relies {\em purely on the combinatorial and diagrammatic data} of planar algebras and of the representation theory of free orthogonal quantum groups. This research is motivated by a question raised by Jones in a private communication with Pinzari concerning the work \cite{PR10}, proposing a possible direct connection between planar algebras and quantum group actions. Indeed, Jones' idea is that, parallel to the Guionnet--Jones--Shlyakhtenko construction of subfactors, the calculus with planar tangles could be read analogously in terms of ergodic actions of quantum groups. That proposal has, however, become more natural following the appearance of our joint work with Freslon \cite{FTW23}, where a number of quantum group actions have been interpreted as a combinatorial calculus of noncrossing partitions via a refined version of the dynamical Tannaka--Krein reconstruction of quantum group actions studied by Pinzari--Roberts \cite{PR07} and Neshveyev \cite{N14}; this partition calculus bears an essential resemblance to Temperley--Lieb--Jones planar algebras. Following \cite{FTW23}, we construct a simple and explicit correspondence between subfactor planar algebras and the Tannaka--Krein dual of quantum group actions, where the natural intertwiners in $\mathrm{Rep}(O_F^+)$ act diagrammatically on the planar algebras, thereby capturing all the data of an ergodic action of Yetter--Drinfeld type. Composed with the Guionnet--Jones--Shlyakhtenko construction of subfactors from subfactor planar algebras \cite{GJS10}, our functor from (1) to (2) above formally recovers the aforementioned construction of Pinzari--Roberts \cite{PR10}, while its full faithfulness is established here for the first time. Finally, our main theorem makes it possible to view subfactor planar algebras as particular examples of compact quantum groupoids \cite{T23,ET16}, while also opening up the possibility of adapting the De Commer–Yamashita classification of ergodic actions of quantum SU(2) \cite{DCY15} to the study of subfactors.
	
We now briefly outline the organization of this work. After some preliminaries in Section~\ref{sec:preliminaries}, whose main purpose is to fix notations, recall some important facts and establish auxiliary results which will be used afterwards, we give in Section~\ref{sec:ergodic_from_planar} our construction of ergodic actions of free orthogonal quantum groups from a subfactor planar algebra. In Section~\ref{sec:unicity}, we show that the ergodic actions arising from subfactor planar algebras are of braided commutative Yetter--Drinfeld type and actually they remember completely the subfactor planar algebra structure, thereby establishing the correspondence (1) $\Leftrightarrow$ (2) in Theorem~\ref{thm:intro}. Section~\ref{sec:correspondence} is intended to give a categorical transport procedure for ergodic actions of compact quantum groups trough monoidal equivalences. This categorical approach is better suited to interpreting that various possible ergodic actions arising from a subfactor planar algebra are related between them, and in particular realizes the equivalence (2) $\Leftrightarrow$ (3) in Theorem~\ref{thm:intro}. 

\medskip
\noindent\textbf{Acknowledgments.}
The authors thank C. Pinzari for useful discussions and for sharing the aforementioned private correspondence from V.F.R. Jones. F.T. thanks the Institute for Advanced Study in Mathematics of HIT for the kind hospitality during multiple long research stays in which the present work was developed.

\medskip
\noindent\textbf{Declaration of AI Use.}
The authors declare that {\em no} artificial intelligence assistance was used in any part of the preparation of the present work, including the analysis of previous work, the development of mathematical ideas, and the formulation of proofs. Indeed, some of the results were announced at the workshops ``Mathematical Aspects of Quantum Theory'' (BIMSA 2025) and ``Topological quantum groups, quantum symmetries and related topics'' (Harbin 2026) as well as at research seminars in Kyoto and Tokyo (2025) and Caen and Brussels (2026), prior to the widespread adoption of AI tools.

\section{Preliminaries}\label{sec:preliminaries}

In this section, we recall the necessary background on actions of compact quantum groups and planar algebras which will be used in the sequel, mainly to fix notations and terminology. The inner product in any Hilbert space will be always linear in the first component. For any Hilbert space $\h$, $\bar{\h}$ denotes the conjugate Hilbert space of $\h$, and for any linear map of Hilbert spaces $T\in\B(\h,\h')$, $\mathfrak{j}(T)\in\B(\bar{\h}',\bar{\h})$ denotes the linear map given by $\mathfrak{j}(T)\bar{\xi} = \overline{T^{*}\xi}$ for each $\xi\in\h'$. We will freely use the usual {\em leg numbering notations}: if $X$ is an element of a tensor product of two spaces, then $X_{12}$, $X_{23}$ and $X_{13}$ are the natural extensions to a triple tensor product spaces acting on the two tensors indicated as subscripts.

\subsection{Compact quantum groups and their representations}

This work is concerned with compact quantum groups in the following sense,

\begin{defi}
A {\em compact quantum group} is a pair $(C(\G), \com)$ where $C(\G)$ is a C*-algebra and $\com: C(\G)\to C(\G)\otimes C(\G)$ is a unital $*$-homomorphism satisfying the following two conditions:
\begin{enumerate}[label=\textup{(\roman*)}]
\item $(\com\otimes \id)\com = (\id\otimes \com)\com$;
\item $\overline{\spa}\{\com(C(\G))(1\otimes C(\G))\} = C(\G)\otimes C(\G) = \overline{\spa}\{\com(C(\G))(C(\G)\otimes 1)\}$.
\end{enumerate}
We use the notation $\G = (C(\G), \com)$ to denote the compact quantum group.
\end{defi}

A {\em unitary representation} of a compact quantum group $\G$ on a finite-dimensional Hilbert space $\h$ is a unitary element $u\in \B(\h)\otimes C(\G)$ such that $(\id\otimes\com)(u) = u_{12}u_{13}$, and we may write $\h = \h_{u}$ when there is a risk of confusion. Note that the representations considered in this work will always be finite-dimensional unless specified otherwise. The simplest example is the {\em trivial representation} $\uu = 1\otimes 1\in \B(\C)\otimes C(\G)$. If $\{e_{i}\}_{i\in I}$ is an orthonormal basis of $\h_{u}$, then the matrix coefficients of $u$ are $u_{ij} = (\omega_{ij}\otimes \id)u \in C(\G)$, where $\omega_{ij} = \langle \;\cdot\;e_{j}, e_{i}\rangle$. We can then equivalently view $u$ as a coaction
\begin{equation*}
\delta_{u}: \h_{u} \to \h_{u}\otimes C(\G) ,\quad 
e_{j}  \mapsto  u(e_{j} \otimes1) = \displaystyle\sum_{i\in I} e_{i}\otimes u_{ij}.
\end{equation*}
Because we will work in a categorical framework, the morphisms of representations will play a prominent role. They are defined as follows:
\begin{align*}
\mor_{\G}(u,v) & := \left\{T\in\B(\h_{u},\h_{v}) \mid \delta_{v}T = (T\otimes \id)\delta_{u}\right\}.
\end{align*} 
These are usually called the {\em intertwiners} between $u$ and $v$. We will say that a unitary representation $u$ is {\em irreducible} if $\mor_{\G}(u,u) = \C\id_{\h_{u}}$ and we will denote by $\rep(\G)$ the category of all finite-dimensional unitary representations of $\G$ with intertwiners as morphisms. We denote by $\irr(\G)$ the set of equivalence classes of finite-dimensional irreducible unitary representations of $\G$ and we fix, for each $x\in\irr(\G)$, a representative $u^{x}\in\B(\h_{x})\otimes C(\G)$. We use the notation $\uu\in\irr(\G)$ for the equivalent class of the trivial representation $\uu$.

The standard operations on representations are available in this quantum setting. In particular, the tensor product of $u$ and $v$ is defined as
\begin{equation*}
u\boxtimes v := u_{13}v_{23} \in \B(\h_{u}\otimes \h_{v})\otimes C(\G).
\end{equation*}
Given $u\in\rep(\G)$, the {\em contragradient representation} of $u$ is defined as
\[
u^{\mathrm{c}} := (\mathfrak{j} \otimes \id)(u^{*}) \in \B(\bar{\h}_{u})\otimes C(\G)
\]
and is again a representation but not necessarily unitary. The {\em conjugate representation} of $u$, denote by $\bar{u}$, is the unitary representation constructed from $u^{\mathrm{c}}$ such that there exist interwtiners $R_{u}\in\mor_{\G}(\uu,\bar{u} \boxtimes u)$ and $\bar{R}_{u}\in\mor_{\G}(\uu,u \boxtimes \bar{u})$ verifying
\begin{equation*}
(\bar{R}^{*}_{u} \otimes \id)(\id \otimes R_{u}) = \id_{u} , \quad (R^{*}_{u} \otimes \id)(\id \otimes \bar{R}_{u})= \id_{\bar{u}}.
\end{equation*}
Fixing an orthonormal basis $\{e_{i}\}$ of $\h_{u}$, those intwertiners could be written as
\[
R_{u}(1) = \sum_{i} (j^{*}_{u})^{-1}(e_{i}) \otimes e_{i}, \qquad \bar{R}_{u}(1) = \sum_{i} e_{i} \otimes j_{u}(e_{i}),
\]
where $j_{u}: \h_{u} \to \bar{\h}_{u}$ is the anti-linear invertible map satisfying
\[
\langle j_{u}(\xi),\bar{\xi'} \rangle = \langle \bar{R}_{u}(1), \xi \otimes \bar{\xi'} \rangle, \qquad \langle (j^{*}_{u})^{-1}(\xi),\bar{\xi'} \rangle = \langle R_{u}(1), \bar{\xi'} \otimes \xi \rangle,
\]
for all $\xi,\xi'\in\h_{u}$.

\subsection{Free orthogonal quantum groups}

Free orthogonal quantum groups form a class of compact quantum groups generalizing classical orthogonal groups within the framework of noncommutative geometry. They are typically denoted by $O^{+}_{F}$, where $F\in\GL(N,\C)$ is an invertible matrix, and were introduced by Van Daele and Wang in the 1990s as examples of compact (matrix) quantum groups \cite{VDW96}. Given a matrix $F\in\GL(N,\C)$ such that $F\bar{F} = c\,\Id_{N}$ for some $c \in \mathbb{R}$, the compact quantum group $O^{+}_{F}$ is defined through the universal C$^*$-algebra $A_{o}(F)$, generated by the entries of a unitary matrix $u_{F}\in\B(\C^{N}) \otimes A_{o}(F)$ satisfying the relation
\[
u_{F} = (F \otimes 1)\,u^{\mathrm{c}}_{F}\,(F^{-1} \otimes 1).
\]
Then $O^{+}_{F} = (A_{o}(F),u_{F})$ yields a compact (matrix) quantum group called the {\em universal orthogonal quantum group} associated with $F$. The matrix $u_{F}$ is referred to as the {\em fundamental representation} of $O^{+}_{F}$.

A particularly important and widely studied case arises when $F=\Id_{N}$, leading to the free orthogonal quantum group $O_{N}^{+}$. Another closely related and significant family includes the quantum group $SU_q(2)$, a $q$-deformation of the c``lassical group $SU(2)$, introduced by S.L. Woronowicz \cite{W87twisted}. Indeed, for any $q \in [-1, 1] \setminus \{0\}$, we have $A_{o}\left(\begin{matrix}0 & 1 \\-q^{-1} & 0\end{matrix}\right) \cong C(SU_{q}(2))$, in particular $A_{o}\left(\begin{matrix}0 & 1 \\ -1 & 0\end{matrix}\right) \cong C(SU(2))$. Moreover, for any $F\in\GL(2,\C)$ such that $F\bar{F} = \pm\Id_{2}$, the C*-algebra $A_{o}(F)$ is isomorphic to $C(SU_q(2))$, where the deformation parameter $q$ satisfies $\tr(F^{*}F) = \llbracket 2 \rrbracket_{q} := |q^{-1}+q|$ \cite{VDW96}. Although $SU_q(2)$ is not universal in the same strict sense as $O^{+}_{F}$, it shares many structural similarities in its representation theory and plays a central role in the theory of subfactors. These examples illustrate the richness and structural diversity of universal orthogonal quantum groups. They motivate the development of general tools~--both analytic and combinatorial~-- to study their actions, invariants, and representation categories.

For example, in \cite{BDRV06}, the authors were capable to characterise when two universal orthogonal quantum groups are monoidally equivalent (meaning they share the same representation theory). Indeed, given $F_{i}\in\GL(N_{i},\C)$ such that $F_{i}\bar{F}_{i} = c_{i}\Id_{N_{i}}\in\R\id_{N_{i}}$, for $i=1,2$, they show that $c_{1}\tr(F^{*}_{2}F_{2})=c_{2}\tr(F^{*}_{1}F_{1})$ if and only if $O^{+}_{F_{1}}$ is monoidally equivalent to $O^{+}_{F_{2}}$. Moreover, in the case $c_{1}=c_{2}$, there exist a universal unital C*-algebra $A_{o}(F_{1},F_{2})$ generated by the matrix coefficients of a unitary $V\in \B(\C^{N_{1}},\C^{N_{2}}) \otimes A_{o}(F_{1},F_{2})$ verifying the relation
\[
V = (F_{2} \otimes 1)(\mathfrak{j} \otimes \id)(V^{*})(F^{-1}_{1} \otimes 1),
\]
and a unique pair of commuting universal ergodic actions
\[
\theta_{F_{1}}: A_{o}(F_{1},F_{2}) \to A_{o}(F_{1},F_{2}) \otimes C(O^{+}_{F_{1}}), \quad {}_{F_{2}}\theta: A_{o}(F_{1},F_{2}) \to C(O^{+}_{F_{2}}) \otimes A_{o}(F_{1},F_{2})
\]
such that
\[
(\id \otimes \theta_{F_{1}})(V) = V_{12}(u_{F_{1}})_{13} \quad \text{and} \quad (\id \otimes {}_{F_{2}}\theta)(V) = (u_{F_{2}})_{12}V_{13}.
\]

The representation theory of the universal orthogonal quantum group $O^{+}_{F}$, as introduced and developed by Banica in \cite{B96}, generalises that of the free orthogonal quantum group $O_{N}^{+}$ to the setting where the defining relations are twisted by the matrix $F$. Despite this generalisation, the essential features of the representation theory remain intact.

The fundamental representation $u = u_{F}$ generates all irreducible representations via tensor powers. As in the untwisted case, the irreducible representations $u^{(k)} \prec u^{\boxtimes k}$ are indexed by $\mathbb{N}$, with $u^{(0)}$ being the trivial representation and $u^{(1)}$ being the fundamental representation $u$. The fusion rules obey the recursive relation:
\[
u^{(1)} \boxtimes u^{(k)} \cong u^{(k+1)} \oplus u^{(k-1)}, \quad \text{for all } k \geq 1.
\]

Banica proved that this tensor category is rigid, semisimple, and generated by $u$, with intertwiner spaces between tensor powers of $u$ described as follows:

\begin{prop}[{\cite[Prop~1]{B96}}]
Given $k,l\in\N$, the Hilbert space $\mor_{O^{+}_{F}}(u^{\boxtimes k},u^{\boxtimes l})$ is given by the linear combinations of compositions of linear maps of type
\[
\id_{s}, \quad \id_{s} \otimes R_{F} \otimes \id_{t} \quad \text{and} \quad \id_{s} \otimes R^{*}_{F} \otimes \id_{t},
\]
where $\id_{n}$ denotes $\id^{\otimes n}_{\C^{N}}$ and $R_{F}\in\mor_{O^{+}_{F}}(\uu,u^{\boxtimes 2})$ denotes the fundamental intertwiner of $O^{+}_{F}$ given by
\[
R_{F}(1) = \sum^{N}_{i=1} e_{i} \otimes Fe_{i}
\]
with $\{e_{i}\}^{N}_{i=1}$ being an orthonormal basis of $\C^{N}$.
\end{prop}

From now on, we simply write $\mor_{O^{+}_{F}}(k,l)$ for $\mor_{O^{+}_{F}}(u^{\boxtimes k},u^{\boxtimes l})$, and we denote $T_{F}\in\mor_{O^{+}_{F}}(u,\bar{u})$ for the unitary intertwiner of $O^{+}_{F}$ satisfying
\[
R_{u} = (T_{F} \otimes \id)R_{F} \quad\text{and}\quad \bar{R}_{u} = (\id \otimes T_{F})R_{F}.
\]

\subsection{Ergodic actions of compact quantum groups}

The central notion in the present work is that of an ergodic action of a compact quantum group on a C*-algebra. A {\em continuous action of a compact quantum group} $\G = (C(\G),\com)$ on a unital C*-algebra $B$ is a unital C*-morphism $\alpha: B \to B \otimes C(\G)$ satisfying
\begin{enumerate}[label=\textup{(\roman*)}]
\item the co-associativity condition $(\alpha\otimes \id)\alpha = (\id\otimes \com)\alpha$; and
\item the dense condition $\overline{\spa}\{(1\otimes C(\G) )\alpha(B)\} = B \otimes C(\G)$.
\end{enumerate}
For simplicity, we say that the pair $(B,\alpha)$ is a $\G$-C*-algebra. Because we are only interested in continuous actions, we will drop the word ``continuous'' from now on. The corresponding {\em fixed-point subalgebra} is the C*-algebra $B^{\G} := \{b\in B \mid \alpha(b) = b\otimes 1_{C(\G)}\}$ and the action $\alpha$ is called {\em ergodic} if $B^{\G} = \C 1_{B}$. The simplest example of an ergodic action is the {\em trivial action} $\mu_{\G}:\C \to \C \otimes C(\G)$. The notion of intertwiner extends to ergodic actions by setting, for a representation $u$ of $\G$,
\begin{equation*}
\mor_{\G}(u, \alpha) := \left\{T: \h_{u}\to B \mid \alpha T = (T\otimes\id)\delta_{u}\right\}.
\end{equation*}
This {\em morphism space} admits a natural Hilbert space structure if $\alpha$ is ergodic, given by
\begin{equation*}
\langle T, S\rangle 1_{B} := \sum_{i\in I} T(e_{i})S (e_{i})^{*}\in B^{\G} = \C 1_{B}
\end{equation*}
and this defines a suitable inner product. The {\em spectral subspace} of $B$ associated with $u$ is
\begin{equation*}
B_{u} := \left\{T(\xi) \mid T\in \mor_{\G}(u,\alpha), \xi \in \h_{u}\right\}.
\end{equation*}
For any $x\in\irr(\G)$, we write $B_{x}$ for $B_{u^{x}}$ and the map $T\otimes \xi\mapsto T(\xi)$ yields an isomorphism
\begin{equation*}
\mor_{\G}(u^{x},\alpha) \otimes \h_{x} \cong B_{x}.
\end{equation*}
Given a basis $\{T_{i}\}_{i\in I'}$ of $\mor_{\G}(u^{x},\alpha)$ and writing $b_{ij} = T_{i}(e_{j})$, the restriction of $\alpha$ to $B_{x}$ is simply given by
\begin{equation*}
\alpha(b_{ij}) = \sum_{k\in I} b_{ik}\otimes u^{x}_{kj},
\end{equation*}
for any $(i, j)\in I'\times I$. One crucial property of the spectral subspaces is that they enable to recover the whole structure of the action. This is because the linear space
\begin{equation*}
\BB := \bigoplus_{x\in\irr(\G)} B_{x}
\end{equation*}
is a dense $*$-subalgebra of $B$, called the {\em Podleś subalgebra} or {\em algebraic core} of $B$, and the linear map $\alpha_{\mid_{\BB}}: \BB \to \BB \otimes \pol(\G)$ yields a coaction of the Hopf $*$-algebra $(\pol(\G),\com)$ of coefficients of finite-dimensional representations on $\G$. Sometimes $\alpha_{\mid_{\BB}}$ is also called the {\em algebraic core of the action $\alpha$}, and it can be seen as an {\em algebraic action of the algebraic quantum group of compact type $(\pol(\G),\com)$}. We can furthermore take completions of $\BB$ to recover a reduced and a universal version, involving the corresponding completions of $\pol(\G)$. In the present work,{\em  we will always be considering the universal completions of $\BB$ and $\pol(\G)$, together with the corresponding action}.

Associated with any ergodic action $\alpha: B \to B\otimes C(\G)$, there is a $*$-functor $\F_{\alpha}$ from $\rep(\G)$ to the category of finite-dimensional Hilbert spaces (denoted in the sequel by $\hil_{f}$), called the {\em spectral functor associated with $\alpha$}, given by the Hilbert space
\[
\F_{\alpha}(v) = \overline{\mor_{\G}(v,\alpha)}
\]
for each finite-dimensional representation $v$ and the linear map
\[
\begin{array}{lccc}
\F(T): & \F_{\alpha}(v) & \to & \F_{\alpha}(w) \\
& \bar{S} & \mapsto & \overline{ST^{*}}
\end{array}
\]
for each intertwiner $T\in \mor_{\G}(v,w)$. Because $\rep(\G)$ has the extra structure of a monoidal category coming from the tensor product of representations, it is natural to investigate the behavior of this functor with respect to tensor products. It turns out (see \cite[Thm 7.3]{PR07}) that there are isometric inclusions $\iota^{\alpha}_{v,w}: \F_{\alpha}(v) \otimes \F_{\alpha}(w) \into \F_{\alpha}(v\boxtimes w)$ defined by
\[
\iota^{\alpha}_{v,w}(\bar{S} \otimes \bar{S'}) = \overline{\mathrm{m}_{B}(S \otimes S')},
\]
but these fail to be surjective in general. We therefore have the structure of a {\em weak unitary tensor functor} as defined in \cite{N14} (originally called {\em quasitensor $*$-functor} in \cite{PR07}).

\begin{defi}\label{de:weakunitarytensorfunctor}
A weak unitary tensor functor $\F:\rep(\G) \to \hil_{f}$ is given by a finite-dimensional Hilbert space $\F(v)$ for each finite-dimensional representation $v\in\rep(\G)$ and a linear map $\F(T)\in \B(\F(v), \F(w))$ for each intertwiner $T\in\mor_{\G}(v,w)$ such that for all $v, v', w, w'\in\rep(\G)$ and for all $T\in\mor_{\G}(v, v')$, $S\in\mor_{\G}(w, w')$, the following hold:
\begin{enumerate}[label=\textup{(F\arabic*)}]
\item\label{cond:0} we have $\F(\uu) = \C$ and $\F(v\oplus w) = \F(v)\oplus \F(w)$;

\item\label{cond:1} the map $T\mapsto \F(T)$ is linear and satisfies
\begin{enumerate}[label=\textup{(\roman*)}]
\item $\F(\id)=\id$,
\item $\F(TS) = \F(T)\F(S)$ if $w' = v$,
\item $\F(T\oplus S) = \F(T)\oplus \F(S)$,
\item $\F(T^{*}) = \F(T)^{*}$;
\end{enumerate}

\item\label{cond:2} there is an isometric embedding $\iota_{v, w}: \F(v)\otimes \F(w)\to \F(v\boxtimes w)$ such that 
\begin{equation*}
\iota_{v\boxtimes v', w}(\iota_{v, v'}\otimes\id_{\F(w)}) = \iota_{v, v'\boxtimes w}(\id_{\F(v)}\otimes\iota_{v', w})
\end{equation*}
and
\begin{equation*}
\iota_{v',w'}(\F(T)\otimes\F(S)) = \F(T \xbox S)\iota_{v,w};
\end{equation*}

\item\label{cond:3} for all $Y \in \F(w)$, we have
\begin{equation*}
\iota_{v,v'}(\id \otimes (\rop^{v',w}_{Y})^{*}) = (\rop^{v \boxtimes v',w}_{Y})^{*}\iota_{v,v' \boxtimes w},
\end{equation*}
where
\[
\rop^{v',w}_{Y}: \F(v') \to \F(v' \boxtimes w),\quad X \mapsto \iota_{v',w}(X \otimes Y).
\]
\end{enumerate}
\end{defi}

\begin{rem}\label{rem:cond}
Condition \ref{cond:3} is equivalent to the next condition:
\begin{enumerate}[label=\textup{(F4')}]
\item\label{cond:3e} for all $X\in\F(v)$, we have
\begin{equation*}
\iota_{w,w'}((\lop^{v,w}_{X})^{*} \otimes \id) = (\lop^{v,w \boxtimes w'}_{X})^{*}\iota_{v \boxtimes w,w'},
\end{equation*}
where
\[
\lop^{v,w}_{X}: \F(w) \to \F(v \boxtimes w),\quad Y \mapsto \iota_{v,w}(X \otimes Y).
\]
\end{enumerate}
In Appendix~\ref{appendix:weakfunctors}, we discuss this equivalence in detail and we establish the equivalence with the other conditions found in \cite{PR07,PR10,PR17,FTW23}.
\end{rem}

\begin{rem}\label{rem:antilinear-wutf}
Let $\F:\rep(\G)\to\hil_{f}$ be a weak unitary tensor functor. For each $v\in\rep(\G)$, there is an anti-linear bijective map $J_{v}: \F(v) \to \F(\bar{v})$ satisfying
\[
J_{v}(\eta) = (\rop^{\bar{v},v}_{\eta})^{*}\F(R_{v})(1), \qquad J^{*}_{v}(\nu) = (\lop^{\bar{v},v}_{\nu})^{*}\F(R_{v})(1), 
\]
for each $\eta\in\F(v)$ and $\nu\in\F(\bar{v})$. Moreover, $J^{-1}_{v} = J_{\bar{v}}$.
\end{rem}

\medskip

As explained above, any ergodic action $(B,\alpha)$ yields such a functor $\F_{\alpha}$. Pinzari and Roberts proved in \cite{PR07} a Tannaka--Krein duality result for ergodic actions.
%
%
The following is a special case of Tannaka-Krein duality for ergodic actions where we show that weak unitary tensor functors on $\rep(O^{+}_{F})$ only needs to be defined on tensor powers of the fundamental representation $u$. This result is a slightly modified version of the Tannaka--Krein reconstruction for ergodic actions of easy quantum groups proved in \cite[Thm~3.4]{FTW23}. We include the proof in Appendix~\ref{appendix:weakfunctors} for completeness.

\begin{thm}\label{thm:tkergodic}
Let $(K_{n})_{n\in\N}$ be a family of finite-dimensional Hilbert spaces with $K_{0} = \C$, and let $\varphi: \mor_{O^{+}_{F}}(k, l)\to \B(K_{k}, K_{l})$ be a map for all $k, l\in \N$. Assume that $\varphi$ and $(K_{n})_{n\in\N}$ satisfy {\em \ref{cond:0}, \ref{cond:1}, \ref{cond:2}} and {\em \ref{cond:3}} of Definition~\ref{de:weakunitarytensorfunctor} for $v = u^{\boxtimes k}$, $v' = u^{\boxtimes k'}$, $w = u^{\boxtimes l}$ and $w' = u^{\boxtimes l'}$. Then, there exists a unique weak unitary tensor $\F: \rep(O^{+}_{F})\to \hil_{f}$ such that for all $n,k,l\in\N$,
\begin{equation*}
\F(u^{\boxtimes n} ) = K_{n} \quad \text{and} \quad \F| _{\mor_{O^{+}_{F}}(k, l)} = \varphi.
\end{equation*}
Moreover, let $B$ be the universal unital $C^{*}$-algebra generated by the matrix coefficients of
\[
X^{(n)}\in\B((\C^{N})^{\otimes n}, K_{n})\otimes B
\]
for $n\in\mathbb{N}$ such that for any $k, l\in \N$,
\begin{enumerate}[label=\textup{(\alph*)}]
\item\label{con:intertwiners} $X^{(l)}(T \otimes 1) = (\varphi(T) \otimes 1)X^{(k)}$ for any $T\in\mor_{O^{+}_{F}}(k,l)$;

\item\label{con:tensor} $X^{(k)} \boxtimes X^{(l)} = (\iota^{*}_{k,l} \otimes 1)X^{(k+l)}$, where $X^{(k)} \boxtimes X^{(l)} := X^{(k)}_{13}X^{(l)}_{23}$ and $\iota_{k,l}$ is the isometric embedding $\iota_{u^{\boxtimes k},u^{\boxtimes l}}$;

\item\label{cond:conjugate} $\bar{X}^{(k)}(j_{k} \otimes 1) = (J^{*}_{k} \otimes 1)X^{(k)}$, where $\bar{X}^{(k)} := (\id \otimes *)(X^{(k)})$, $j_{k}: (\C^{N})^{\otimes k}\to(\C^{N})^{\otimes k}$ is the anti-linear involutive map satisfying
\[
\langle j_{k}(\xi),\xi' \rangle = \langle R_{k}(1),\xi \otimes \xi' \rangle
\]
for any $\xi,\xi'\in\C^{N}$, $J_{k}: K_{k}\to K_{k}$ is the anti-linear involutive map satisfying
\begin{equation*}
\langle J_{k}(\eta) | \eta' \rangle = \langle \iota_{k, k}^{*}\varphi(R_{k})(1) | \eta'\otimes\eta \rangle = \langle J^{*}_{k}(\eta') | \eta \rangle
\end{equation*}
for any $\eta,\eta'\in K_{k}$, and $R_{k}$ is the $k$-th iteration of the fundamental intertwier $R_{F}$ given by
\[
R_{k} = %
\begin{cases}
R_{F} & \text{if } k = 1, \\
(\id \otimes R_{F} \otimes \id)R_{k-1} & \text{otherwise}.
\end{cases}
\]
\end{enumerate}
Then, there is an ergodic action $(B,\alpha)$ defined by
\[
(\id \otimes \alpha)(X^{(n)}) = X^{(n)}_{12}u^{\boxtimes n}_{13}
\]
for all $n\in\N$, such that the weak unitary tensor functor $\F$ is naturally equivalent to $\F_{\alpha}$.
\end{thm}

In the theorem above, {\em naturally equivalent} means that there is natural equivalence between them, that we will recall in Definition~\ref{def:natural_morphisms}.


\begin{rem}
Given a basis $(\eta_{p})_{p\in I}$ of $K_{n}$ and writing $b^{(n)}_{p\mathbf{i}} := (\omega_{p\mathbf{i}}\otimes\id)(X^{(n)})$, the ergodic action $\alpha$ of $O^{+}_{F}$ on $B$ is given by
\begin{equation*}
\alpha(b^{(n)}_{p\mathbf{j}}) = \sum_{\mathbf{i}\in \{1, \dots, N\}^{n}} b^{(n)}_{p\mathbf{i}}\otimes u_{\mathbf{i}\mathbf{j}}.
\end{equation*}
\end{rem}

\begin{rem}
If the isometrie maps $\iota$ are unitaries in the assumptions of Theorem~\ref{thm:tkergodic}, then we recover \cite[Thm~3.9]{BDRV06}. In particular, if $K_{k} = \h^{\otimes k}_{u}$ for all $k\in\N$ and the maps $\varphi$ are the identities, it is easy to check that $X^{(k)} = u^{\boxtimes k}_{F}$ for all $k\in\N$ and thus $(B,\alpha) = O^{+}_{F}$.
\end{rem}

\subsection{Yetter--Drinfeld C*-algebras on compact quantum groups}

An important class of actions of a compact quantum group are the actions of Yetter--Drinfeld type. An action $(B,\alpha)$ of $\G$ is called of {\em Yetter--Drinfeld type} if there is a Hopf $*$-algebra action
\[
\lhd: \BB \otimes \pol(\G) \to \BB, \quad b\otimes a \mapsto b\lhd a,
\]
i.e. a linear map satisfying the conditions
\begin{enumerate}
\item $b\lhd (a  a') = (b \lhd a) \lhd a'$ and $b \lhd 1_{\pol(\G)} = b$;
\item $(b b') \lhd a = (b \lhd a_{(1)})(b' \lhd a_{(2)})$ and $1_{\BB} \lhd a = \cou(a)1_{\BB}$;
\item $(b \lhd a)^{*} = b^{*} \lhd S(a)^{*}$,
\end{enumerate}
for all $b, b'\in\BB$ and $a, a' \in \pol(\G)$, such that it holds
\begin{equation}\tag{YD}\label{eq:yetter_drinfeld_condition}
\alpha(b \lhd a) = (b_{[0]} \lhd a_{(2)}) \otimes S(a_{(1)})b_{[1]}a_{(3)},
\end{equation}
for all $b\in\BB$ and $a\in\pol(\G)$, where we are using the Sweedler's notations $\com(a) = a_{(1)} \otimes a_{(2)}$ and $\alpha(b) = b_{[0]} \otimes b_{[1]}$. In this case, the tuple $(B,\lhd,\alpha)$ is called a {\em Yetter--Drinfeld $\G$-C*-algebra}, or {\em Yetter--Drinfeld ergodic $\G$-C*-algebra} when $\alpha$ is ergodic. If additionally, it holds
\begin{equation}\tag{BC}\label{eq:braided_commutative_condition}
bb' = b'_{[0]}(b \lhd b'_{[1]})
\end{equation}
for all $b,b'\in\BB$, we say that the tuple $(B,\lhd,\alpha)$ is a {\em braided commutative Yetter--Drinfeld $\G$-C*-algebra}, or {\em braided commutative Yetter--Drinfeld ergodic $\G$-C*-algebra} when $\alpha$ is ergodic. For simplicity, in this case the action $\alpha$ can be also called of {\em braided commutative Yetter--Drinfeld type}.

Given two actions $(B_{1},\alpha_{1})$ and $(B_{2},\alpha_{2})$ of $\G$, a unital C*-morphism $f:B_{1} \to B_{2}$ is called {\em $\G$-equivariant} if
\[
\alpha_{2}f = (f \otimes \id)\alpha_{1}.
\]
For simplicity, we will say that $f:(B,\alpha_{1}) \to (B,\alpha_{2})$ is a unital $\G$-C*-morphism. In the special case that $(B_{1},\alpha_{1})$ and $(B_{2},\alpha_{2})$ are of Yetter--Drinfeld type with Hopf $*$-algebras actions $\lhd_{1}$ and $\lhd_{2}$, respectively, then $f:B_{1} \to B_{2}$ is called a unital Yetter--Drinfeld $\G$-C*-morphism if additionally
\[
f(b \lhd_{1} a) = f(b) \lhd_{2} a
\]
for all $b\in\BB_{1}$ and $a\in\pol(\G)$. In this case, we will denote $f:(B_{1},\lhd_{1},\alpha_{1}) \to (B_{2},\lhd_{2},\alpha_{2})$.

\begin{nota}
We denote by $\mathcal{YD}_{\mathrm{bc}}(\G)$ the {\em category whose objects are braided commutative Yetter--Drinfeld $\G$-C*-algebras, and whose morphism are unital Yetter--Drinfeld $\G$-C*-morphisms}. We also denote by $\mathcal{YD}^{\mathrm{erg}}_{\mathrm{bc}}(\G)$ the full subcategory of $\mathcal{YD}_{\mathrm{bc}}(\G)$ whose objects are braided commutative Yetter--Drinfeld ergodic $\G$-C*-algebras.
\end{nota}

\medskip

Given a (resp. braided commutative) Yetter--Drinfeld ergodic $\G$-C*-algebra $(B,\lhd,\alpha)$, the collection of linear maps $\{{}^{\lhd}\mathcal{A}^{w}_{v}:\F_{\alpha}(v) \to \F_{\alpha}(\bar{w} \boxtimes v \boxtimes w)\}_{v,w\in\rep(\G)}$, defined by
\[
\overline{{}^{\lhd}\mathcal{A}^{w}_{v}(\bar{T})}(\bar{\xi} \otimes \zeta \otimes \xi') = T(\zeta) \lhd (\omega_{\xi',j^{-1}_{w}(\bar{\xi})} \otimes \id)(w),
\]
yields a (resp. braided) compatible collection for $\F_{\alpha}$ (see \cite[Def~B.1]{FTW23}). Reciprocally, if $(B,\alpha)$ is an ergodic action of $\G$ for which its spectral functor $\F_{\alpha}$ is endowed with a (resp. braided) compatible collection $\{\mathcal{A}^{w}_{v}\}_{v,w\in\rep(\G)}$, then the ergodic action $\alpha$ is of braided commutative Yetter--Drinfeld type with Hopf $*$-algebra action $\lhd: \BB \otimes \pol(\G) \to \BB$ defined as follows: given $x,y\in\irr(\G)$ and any irreducible decomposition $\bar{y} \boxtimes x \boxtimes y \cong \oplus z$ via isometric intertwiners $i_{z}\in\mor_{\G}(z,\bar{y} \boxtimes x \boxtimes y)$, we have
\[
(\bar{\eta} \otimes \xi) \lhd (\bar{\zeta} \otimes \zeta') = \sum_{z \prec \bar{y} \boxtimes x \boxtimes y}\overline{\F_{\alpha}(i^{*}_{z})\mathcal{A}^{y}_{x}(\eta)} \otimes i^{*}_{z}(\overline{j^{*}_{y}(\bar{\zeta})} \otimes \xi \otimes \zeta'),
\]
for all $\eta\in\F(x)$, $\xi\in\h_{x}$ and $\zeta,\zeta'\in\h_{y}$.
In the special case of Yetter--Drinfeld ergodic $O^{+}_{F}$-C*-algebras, the following result is a slightly modified version of the Tannaka–Krein reconstruction for Yetter--Drinfeld C*-algebras over easy quantum groups proved in \cite[Thm~3.8]{FTW23}.  The proof goes through verbatim as in \cite{FTW23}, and we therefore omit it.

\begin{thm}\label{thm:tkergodic_yd}
Keep the notations and assumptions of Theorem~\ref{thm:tkergodic}. Let $\{\mathrm{a}_{n}:K_{n} \to K_{n+2}\}_{n\in \N}$ be a family of linear maps and write for all $k,l \in \N$
\begin{equation}\label{eq:def_a}
\mathrm{a}^{0}_{k} := \id_{K_{k}}, \quad \mathrm{a}^{l+1}_{k} := \mathrm{a}_{k+2l}\mathrm{a}_{k+2(l-1)}\cdots\mathrm{a}_{k}.
\end{equation} 
Assume that $\{\mathrm{a}_{n}\}_{n\in\N}$ and $\{\mathrm{a}^{l}_{k}\}_{k,l\in \N}$ satisfy for all $k, k'\in \N$ the following conditions:
\begin{enumerate}[label=\textup{(a\arabic*)},start=0]
\item\label{cond:na2_new} For any two orthogonal projections $P,Q$ in $\mor_{O^{+}_{F}}(k',k')$, we have
\[
\varphi(P \xbox \id_{k} \xbox Q)\mathrm{a}^{k'}_{k} = 0; 
\]
\item\label{cond:na1} we have
\[
\mathrm{a}_{2k}\varphi(R_{k}) = \varphi(R_{k+1});
\]
	
\item\label{cond:na2} for any $T \in \mor_{O^{+}_{F}}(k,k')$, we have
\[
\varphi(\id \otimes T \otimes \id)\mathrm{a}_{k} = a_{k'}\varphi(T);
\]

\item\label{cond:na4} we have
\[
\varphi(\id_{k+1} \otimes R^{*}_{1} \otimes \id_{k'+1})\iota_{k+2,k'+2}(\mathrm{a}_{k} \otimes \mathrm{a}_{k'}) = \mathrm{a}_{k+k'}\iota_{k,k'};
\]

\item\label{cond:na5} we have
\[
J_{k+2}\mathrm{a}_{k} = \mathrm{a}_{k}J_{k}.
\]
\end{enumerate}
Then, there is a Hopf $*$-algebra action $\lhd: \BB \otimes A_{o}(F) \to \BB$ defined by
\[
b^{(n)}_{p\mathbf{i}} \lhd u_{jj'} = (\langle \;\cdot\;e_{j\mathbf{i}j'},\mathrm{a}_{n}(\xi_{p})\rangle \otimes \id)(X^{(n+2)})
\]
for all $n\in\N$, $e_{\mathbf{i}}\in (\C^{N})^{\otimes n}$ and $e_{j},e_{j'}\in\C^{N}$, such that the tuple $(B,\lhd,\alpha)$ yields a Yetter--Drinfeld $O^{+}_{F}$-C*-algebra. Moreover, if for all $k,l\in\N$, it holds
\begin{equation}\tag{a5}\label{cond:na6}
\varphi(R^{*}_{k} \xbox \id_{k+l})\iota_{k,l+2k}(\mathrm{a}^{0}_{k} \otimes \mathrm{a}^{k}_{l}) = \iota_{l,k}\Sigma_{k,l}.
\end{equation}
Then the Yetter--Drinfeld $O^{+}_{F}$-C*-algebra $(B,\lhd,\alpha)$ is braided commutative.
\end{thm}
\begin{rem}
Frequently the following reinterpretation of condition \ref{cond:na2_new} could be used: for two mutually orthogonal nonzero subrepresentations $v,w \prec u^{\boxtimes n}$ with corresponding isometric intertwiners $i_{v}\in \mor_{O^{+}_{F}}(v,u^{\boxtimes n})$, $i_{w}\in \mor_{O^{+}_{F}}(w,u^{\boxtimes n})$, take $P = i_{v} i^{*}_{v}$, $Q = i_{w} i^{*}_{w}$ and obtain
\begin{equation}\tag{a0'}\label{p:1_2}
\F (i^{*}_{v} \otimes \id_{k} \otimes i^{*}_{w})\mathrm{a}^{n}_{k} = 0.
\end{equation}	
\end{rem}

\subsection{Equivariant morphisms and natural morphisms}

In the present work, we are also interested in the categorical equivalence between morphisms intertwing two ergodic actions of a compact quantum group $\G$ and natural transformations between their respective weak unitary tensor functors on $\rep(\G)$. In order to do that, the following definitions will be used:

\begin{defi}\label{def:natural_morphisms}
Let $\F_{1},\F_{2}$ be two weak unitary tensor functors from $\rep(\G)$ to $\hil_{f}$. A natural tranformation $\Psi: \F_{1} \nt \F_{2}$ is called
\begin{enumerate}
\item a {\em natural morphism of weak unitary tensor functors} if for any $v,w\in\rep(\G)$, it hold
\[
\Psi_{\uu} = \id_{\C}: \F_{1}(\uu) \to \F_{2}(\uu), \qquad \Psi_{v \boxtimes w}\iota^{1}_{v,w} = \iota^{2}_{v,w}(\Psi_{v} \otimes \Psi_{w}),
\]
and 
\[
\Psi_{v} (\rop^{v,w}_{Y})^{*} = (\rop^{v,w}_{\Psi_{w}(Y)})^{*} \Psi_{v \boxtimes w},
\]
for all $Y\in\F(w)$;

\item a {\em natural equivalence of weak unitary tensor functors} if for any $v,w\in\rep(\G)$, it hold
\[
\Psi_{\uu} = \id_{\C}: \F_{1}(\uu) \to \F_{2}(\uu), \qquad \Psi_{v \boxtimes w}\iota^{1}_{v,w} = \iota^{2}_{v,w}(\Psi_{v} \otimes \Psi_{w}),
\]
and each linear map $\Psi_{v}$ is a unitary isomorphism.
\end{enumerate}
\end{defi}

\begin{rem}
Any natural equivalence of weak unitary tensor functors is in particular a natural morphism of weak unitary tensor functors. Moreover, for any natural morphism of weak unitary tensor functors $\Psi$, follows from definition that each $\Psi_{u}$ is an isometry for all $u\in\rep(\G)$.
\end{rem}

The following proposition shows that the above definitions arise naturally from morphism of ergodic actions.

\begin{prop}\label{prop:categorical_intertwiner}
Given a unital $\G$-C*-morphism $f$ from $(B_{1},\alpha_{1})$ to $(B_{2},\alpha_{2})$, then there is a natural transformation $\Psi^{f}: \F_{\alpha_{1}} \nt \F_{\alpha_{2}}$ which is a natural morphism of weak unitary tensor functors. In particular, if $f$ is a unital Yetter--Drinfeld $\G$-C*-morphism from $(B_{1},\lhd_{1},\alpha_{1})$ to $(B_{2},\lhd_{2},\alpha_{2})$, then the natural transformation $\Psi^{f}: \F_{\alpha_{1}} \nt \F_{\alpha_{2}}$ aditionally satisfy
\begin{equation*}
\Psi^{f}_{\bar{w} \boxtimes v \boxtimes w}{}^{\lhd_{1}}\mathcal{A}^{w}_{v} = {}^{\lhd_{2}}\mathcal{A}^{w}_{v}\Psi^{f}_{v},
\end{equation*}
for all $v,w\in\rep(\G)$. Moreover, in any case if $f$ is a C*-isomorphism then $\Psi^{f}$ yields a natural equivalence of weak unitary tensor functors.
\end{prop}
\begin{proof}
Since $f$ intertwines the ergodic actions, consider the collection of well-defined linear maps $\{\Psi^{f}_{v}: \F_{\alpha_{1}}(v) \to \F_{\alpha_{2}}(v)\}_{v\in\rep(\G)}$ given by
\[
\Psi^{f}_{v}(\bar{S}) := \overline{fS}, \quad\text{for all $S \in \F_{\alpha_{1}}(v)$ and all $v\in\rep(\G)$}.
\]
It is straightforward to check this collection yields a natural morphism between the weak unitary tensor functors $\F_{\alpha_{1}}$ and $\F_{\alpha_{2}}$. In case, the ergodic actions $(B_{i},\alpha_{i})$ are of Yetter--Drinfeld type with Hopf $*$-algebra actions $\lhd_{i}$ respectively, each one of the functors $\F_{i}$ is endowed with a compatible collection $\{{}^{\lhd_{i}}\mathcal{A}^{w}_{v}\}_{v,w\in\rep(\G)}$, respectively. Given $v,w\in\rep(\G)$ and $S\in\F_{\alpha_{1}}(v)$, it holds
\begin{align*}
\overline{\Psi^{f}_{\bar{w} \boxtimes v \boxtimes w}({}^{\lhd_{1}}\mathcal{A}^{w}_{v}(\bar{S}))}(\bar{\xi} \otimes \zeta \otimes \xi') & = f(S(\zeta) \lhd_{2} (\omega_{\xi',j^{-1}_{w}(\bar{\xi})} \otimes \id)(w)) \\
& = (fS)(\zeta) \lhd_{2} (\omega_{\xi',j^{-1}_{w}(\bar{\xi})} \otimes \id)(w) \\
& = \overline{{}^{\lhd_{2}}\mathcal{A}^{w}_{v}(\Psi^{f}_{v}(\bar{S}))}(\bar{\xi} \otimes \zeta \otimes \xi'),
\end{align*}
for any $\zeta\in\h_{v}$, $\xi,\xi'\in\h_{w}$.

Finally, if $f$ is a C*-isomorphism then there is a C*-morphism $g:B_{2} \to B_{1}$ such that $fg = \id_{B_{2}}$ and $gf=\id_{B_{1}}$. Considering the natural morphism $\Psi^{g}$, it holds
\[
\Psi^{f}_{v}(\Psi^{g}_{v}(\bar{T})) = \overline{fgT} = \bar{T}, \quad \Psi^{g}_{v}(\Psi^{f}_{v}(\bar{S})) = \overline{gfS} = \bar{S}
\]
for any $T\in\F_{2}(v)$, $S\in\F_{1}(v)$ and $v\in\rep(G)$. This easily implies that $\Psi^{f}$ is a natural equivalence.
\end{proof}

As we can expect natural morphism between weak unitary tensor functors allows to reconstruct morphims between ergodic actions.

\begin{prop}\label{prop:categorical_intertwiner_YD}
Let $\F_{1},\F_{2}:\rep(\G) \to \hil_{f}$ be two weak unitary tensor functors and let $(B_{i},\alpha_{i})$ be their associated ergodic action, respectively. Any natural morphism $\Psi:\F_{1} \nt \F_{2}$ gives a unique unital $\G$-C*-morphism $f$ from $(B_{1},\alpha_{1})$ to $(B_{2},\alpha_{2})$ such that $\Psi$ is equivalent to $\Psi^{f}$. In particular, if each $\F_{i}$ is endowed with a compatible collection $\{{}^{i}\mathcal{A}^{w}_{v}\}_{v,w\in\rep(\G)}$ satisfying
\begin{equation}\tag{YDP}\label{eq:natural_YD_preserving}
\Psi_{\bar{w} \boxtimes v \boxtimes w}{}^{1}\mathcal{A}^{w}_{v} = {}^{2}\mathcal{A}^{w}_{v}\Psi_{v}, \quad \text{for all $v,w\in\rep(\G)$},
\end{equation}
then the C*-morphism $f$ yields a unital Yetter--Drinfeld $\G$-C*-morphism from $(B_{1},\lhd_{1},\alpha_{1})$ to $(B_{2},\lhd_{2},\alpha_{2})$, where $\lhd_{i}$ denotes the associated Hopf $*$-algebra action with the compatible collection $\{{}^{i}\mathcal{A}^{w}_{v}\}_{v,w\in\rep(\G)}$. Moreover, in any case, if $\Psi$ is a natural equivalence then $f_{\Psi}$ yields a C*-isomorphism.
\end{prop}
\begin{proof}
Since $\BB_{i} = \bigoplus_{x\in\irr(\G)} \overline{\F_{i}(x)} \otimes \h_{x}$, consider the linear map $f:\BB_{1} \to \BB_{2}$, given by
\[
f(\bar{\eta} \otimes \xi) = \overline{\Psi_{x}(\eta)} \otimes \xi,
\]
for any $\eta\in\F_{1}(x)$, $\xi\in\h_{x}$ and any $x\in\irr(\G)$. Using the fact that $\Psi$ is a natural morphism, the part of the proof of \cite[Prop~8.4]{PR07} shows that $f$ is a $*$-algebra morphism intertwing the ergodic actions. Since a equivariant morphism between ergodic action preserves the unique invariant states, then passing to the universal C*-completion, there is a unique C*-morphism $f:B_{1} \to B_{2}$ intertwing the respective ergodic actions. In case $\Psi$ is a natural equivalence, \cite[Prop~8.4]{PR07} already shows that $f$ is indeed a C*-isomorphism.

Assume now the existence of the compatible collections $\{{}^{i}\mathcal{A}^{w}_{v}\}_{v,w\in\rep(\G)}$ for each $\F_{i}$, verifying the intertwing condition~\eqref{eq:natural_YD_preserving}. By definition, given $x,y\in\irr(\G)$ and any irreducible decomposition $\bar{y} \boxtimes x \boxtimes y \cong \oplus z$ via isometric intertwiners $i_{z}\in\mor_{\G}(z,\bar{y} \boxtimes x \boxtimes y)$, it holds
\begin{align*}
f((\bar{\eta} \otimes \xi) \lhd_{1} (\bar{\zeta} \otimes \zeta')) 
& = f\left(\sum_{z \prec \bar{y} \boxtimes x \boxtimes y} \overline{\F_{1}(i^{*}_{z}){}^{1}\mathcal{A}^{y}_{x}(\eta)} \otimes i^{*}_{z}(\overline{j^{*}_{y}(\bar{\zeta})} \otimes \xi \otimes \zeta')\right) \\
& = \sum_{z \prec \bar{y} \boxtimes x \boxtimes y} \overline{\Psi_{z}(\F_{1}(i^{*}_{z}){}^{1}\mathcal{A}^{y}_{x}(\eta))} \otimes i^{*}_{z}(\overline{j^{*}_{y}(\bar{\zeta})} \otimes \xi \otimes \zeta') \\
& = \sum_{z \prec \bar{y} \boxtimes x \boxtimes y} \overline{\F_{2}(i^{*}_{z})\Psi_{\bar{y} \boxtimes x \boxtimes y}({}^{1}\mathcal{A}^{y}_{x}(\eta))} \otimes i^{*}_{z}(\overline{j^{*}_{y}(\bar{\zeta})} \otimes \xi \otimes \zeta') \\
& = \sum_{z \prec \bar{y} \boxtimes x \boxtimes y} \overline{\F_{2}(i^{*}_{z}){}^{2}\mathcal{A}^{y}_{x}(\Psi_{x}(\eta))} \otimes i^{*}_{z}(\overline{j^{*}_{y}(\bar{\zeta})} \otimes \xi \otimes \zeta') \\
& = (\overline{\Psi_{x}(\eta)} \otimes \xi) \lhd_{2} (\bar{\zeta} \otimes \zeta') \\
& = f(\bar{\eta} \otimes \xi) \lhd_{2} (\bar{\zeta} \otimes \zeta'),
\end{align*}
for any $\bar{\eta} \otimes \xi \in \overline{\F_{1}(x)} \otimes \h_{x}$ and $\bar{\zeta} \otimes \zeta' \in \bar{\h}_{y} \otimes \h_{y} \cong C(\G)_{y}$. This last equality shows that $f$ intertwines the respective Hopf $*$-algebra actions.
\end{proof}


Moreover, some categorical condition on a natural morphism allows to obtain a modular property on its respective equivariant morphism.

\begin{cor}\label{prop:categorical_intertwiner_preserving}
Let $\Psi:\F_{1} \nt \F_{2}$ be a natural morphism between two weak unitary tensor functors $\F_{1},\F_{2}:\rep(\G) \to \hil_{f}$ and let $f:(B_{1},\alpha_{1}) \to (B_{2},\alpha_{2})$ be its associated unique unital $\G$-C*-morphism such that $\Psi$ is equivalent to $\Psi^{f}$. Denote by $\omega_{i}$ the unique invariant state on $B_{i}$ arising from the ergodic action $\alpha_{i}$. If the natural morphism $\Psi$ verify
\begin{equation}\tag{P}\label{eq:natural_modular_preserving}
\Psi_{w} (\lop^{v,w}_{X})^{*} = (\lop^{v,w}_{\Psi_{v}(X)})^{*} \Psi_{v \boxtimes w}, \quad\text{for all $v,w\in\rep(\G)$ and all $X\in\F(v)$},
\end{equation}
then the C*-morphism $f$ preserves the modular groups of the invariant states, i.e. for every $t\in\R$ it holds
\[
f\sigma^{\omega_{1}}_{t} = \sigma^{\omega_{2}}_{t}f.
\]
\end{cor}

\medskip

In the particular case of $\G = O^{+}_{F}$ the following propositions and remark will be usuful later, we postpone their proofs to Appendix~\ref{appendix:weakfunctors}.

\begin{prop}\label{prop:power_transformation}
Let $\F_{1},\F_{2}: \rep(O^{+}_{F}) \to \hil_{f}$ be two weak unitary tensor functors and let $\psi_{n}:\F_{1}(u^{\boxtimes n}) \to \F_{2}(u^{\boxtimes n})$ be maps for all $n\in\N$. For all $k,l\in\N$, $x \in \F_{i}(u^{\boxtimes k})$ and $y\in\F_{i}(u^{\boxtimes l})$, denote by $\lop^{k,l}_{x}$ and $\rop^{k,l}_{y}$ the linear maps $\lop^{u^{\boxtimes k},u^{\boxtimes l}}_{x}$ and $\rop^{u^{\boxtimes k},u^{\boxtimes l}}_{y}$ associated with the weak unitary tensor functor $\F_{i}$, respectively. Assume that the collection $\{\psi_{n}\}_{n\in\N}$ satisfy
\begin{enumerate}[label=\textup{(N\arabic*)}]
\item\label{item:power1-s} each $\psi_{n}$ is a linear map and $\psi_{0}=\id_{\C}$;
\item\label{item:power2-s} $\psi_{l}\F_{1}(T) = \F_{2}(T)\psi_{k}$, for any $T\in\mor_{O^{+}_{F}}(k,l)$;
\item\label{item:power3-s} $\psi_{k+l}\iota^{1}_{k,l} = \iota^{2}_{k,l}(\psi_{k} \otimes \psi_{l})$, for any pair $k,l\in\N$;
\item\label{item:power4-s} $\psi_{k}(\rop^{k,l}_{b})^{*} = (\rop^{k,l}_{\psi_{l}(b)})^{*}\psi_{k+l}$, for any $k,l \in\N$, $b \in \F_{1}(u^{\boxtimes l})$;
\end{enumerate}
Then, there exits a natural morphism $\Psi:\F_{1}\nt\F_{2}$ verifying $\Psi_{u^{\boxtimes n}} = \psi_{n}$ for all $n\in\N$. In particular, if the collection $\{\psi_{n}\}_{n\in\N}$ satisfy also
\begin{enumerate}[label=\textup{(N5)}]
\item\label{item:power5-s} $\psi_{l}(\lop^{k,l}_{a})^{*} = (\lop^{k,l}_{\psi_{k}(a)})^{*}\psi_{k+l}$, for any $k,l \in\N$, $a \in \F_{1}(u^{\boxtimes k})$,
\end{enumerate}
then the natural morphism $\Psi:\F_{1}\nt\F_{2}$ verify the condition~\eqref{eq:natural_modular_preserving}. Moreover, in any case, $\Psi$ yields a natural equivalence if and only if each $\psi_{n}$ is a unitary isomorphism.
\end{prop}

\begin{rem}\label{rem:compatibility-J-F}
Let $\F:\rep(O^{+}_{F})\to\hil_{f}$ be a weak unitary tensor functor. For each $k\in\N$, the maps $J_{k},J^{*}_{k}:\F(u^{\boxtimes k}) \to \F(u^{\boxtimes k})$ given by
\[
J_{k}(x) = (\rop^{k,k}_{x})^{*}\F(R_{k})(1) \quad\text{and}\quad  J^{*}_{k}(x) = (\lop^{k,k}_{x})^{*}\F(R_{k})(1)
\]
for all $x\in\F(u^{\boxtimes k})$, yield anti-linear involutive maps. Additionally $J_{u^{\boxtimes k}} = \F(T^{\otimes k}_{F})J_{k}$ for any $k\in\N$. In the proposition above, condition \ref{item:power4-s} and \ref{item:power5-s} are equivalent to the conditions
\[
\psi_{k}J_{k} = J_{k}\psi_{k} \quad\text{and}\quad \psi_{k}J^{*}_{k} = J^{*}_{k}\psi_{k},
\]
for all $k\in\N$, respectively. Moreover, if each $\psi_{n}$ is an isomorphism unitary, then it is easy to verify that the condition \ref{item:power3-s} implies automatically the conditions \ref{item:power4-s} and \ref{item:power5-s}.
\end{rem}

\begin{prop}\label{prop:power_transformation_YD}
Let $\F_{i}: \rep(O^{+}_{F}) \to \hil_{f}$ be two weak unitary tensor functors endowed each one with a compatible collection $\{{}^{i}\mathcal{A}^{w}_{v}\}_{v,w\in\rep(O^{+}_{F})}$ and let $\psi_{n}:\F_{1}(u^{\boxtimes n}) \to \F_{2}(u^{\boxtimes n})$ be maps for all $n\in\N$. Set ${}^{i}\mathrm{a}_{k} = \F_{i}(T^{*}_{F} \otimes \id_{k+1}){}^{i}\mathcal{A}^{u}_{u^{\boxtimes k}}$ for any $k\in\N$ and $i=1,2$. Assume that the collection $\{\psi_{n}\}_{n\in\N}$ satisfy conditions \ref{item:power1-s}, \ref{item:power2-s}, \ref{item:power3-s}, \ref{item:power4-s} and the condition
\begin{enumerate}[label=\textup{(N6)}]
\item\label{item:power6} $\psi_{k+2}{}^{1}\mathrm{a}_{k} = {}^{2}\mathrm{a}_{k}\psi_{k}$, for any $k,l\in\N$.
\end{enumerate}
Then, the natural morphism $\Psi:\F_{1}\nt\F_{2}$ verifying $\Psi_{u^{\boxtimes n}} = \psi_{n}$ for all $n\in\N$, found by Proposition~\ref{prop:power_transformation}, satisfy
\[
\Psi_{\bar{w}\boxtimes v \boxtimes w}{}^{1}\mathcal{A}^{w}_{v} = {}^{2}\mathcal{A}^{w}_{v}\Psi_{v},
\]
for all $v,w\in\rep(O^{+}_{F})$.
\end{prop}

\subsection{Subfactor planar algebras}

A \textit{finite index subfactor} is an inclusion of von Neumann algebras $N \subset M$ with trivial center and finite index $[M:N]$. The study of subfactors naturally leads to the concept of \textit{planar algebras}, introduced in \cite{J21}, which provides a diagrammatic framework describing the standard invariant of subfactors.

\begin{defi}
A planar $k_{0}$-tangle is a diagram consisting of a distinguished box $D_{0}$ homeomorphic to the unit disc in the complex plane, called the {\em external box}, together with a finite (possibly empty) set of disjoint subboxes $D_{1},D_{2},\dots,D_{b}$ in the interior of $D_{0}$, called the {\em internal boxes}. Each box $D_{i}$, $i\geq 0$, has an even number $2k_{i}\geq 0$ of marked points on its boundary. Inside $D_{0}$, there is also a finite set of disjoint smootly embedded curves called {\em strings} or {\em strands}, which are either closed curves or whose boundaries are marked points of the boxes $D_{i}$. Each marked point is the boundary point of some string, which meets the boundary of the corresponding box transversally. The strings all lie in the complement of the interiors of the $D_{i}$, $i>0$. The connected components of the complement of the strings in $\overset{\circ}{D_{0}}\setminus\bigcup^{b}_{i=1}D_{i}$ are called {\em regions} and are shaded black and white so that regions whose closure meet have different shadings. The shadings is part of the data of the tangle, as is the choice, at every $D_{i}$, $i\geq 0$, of a white region whose closure meets that box. The case $k_{0}=0$ is exceptional since there are two kinds of $0$-tangle, depending on whether the region near the boundary is shaded white (a $0_{+}$-tangle) or black (a $0_{-}$-tangle).

The {\em (coloured) planar operad} consist of all orientation-preserving diffeomorphism classes of planar $k$-tangles, $k$ being arbitrary, endowed with an associative composition law. The diffeomorphisms preserve the boundary of $D_{0}$ but may move the $D_{i}$'s, $i>1$.
\end{defi}

\begin{ex}\label{exa:tangles}
The next objets are examples of a planar $3$-tangle and of a planar $2$-tangle
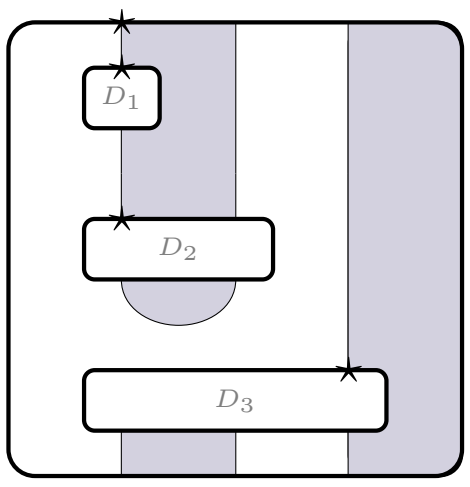
\[
T = 
\begin{tikzpicture}[scale=0.5,baseline=40px]
\def \l {3}                     

\def \y {2}                     
\def \s {1.5}                   
\def \e {0}	                
\def \r {0.5}                   

\def \bh {0.8}                  
\def \bht {\bh}                 
\def \bwt {\r+\r}               
\def \bhm {\bh}                 
\def \bwm {\r+\s+\r}            
\def \bhb {\bh}                 
\def \bwb {\r+2*\s+\r}          
\def \m {0.5*\y-0.5*\bh}        

\def \orw {4*\s}	        
\def \orh {\l*\y+2*\e}	        

\def \i {0.3}	                
\def \d {0}                     

\begin{scope}[shift={(0,\e)}]
\coordinate (t1) at (\s,3*\y-\d);
\coordinate (t2) at (2*\s,3*\y-\d);
\coordinate (t3) at (3*\s,3*\y-\d);
\coordinate (b1) at (\s,2*\y);
\coordinate (b2) at (2*\s,2*\y);
\coordinate (b3) at (3*\s,2*\y);

\draw (t1) to[out=-90,in=90] (b1);
\draw (t2) to[out=-90,in=90] (b2);
\draw (t3) to[out=-90,in=90] (b3);
\end{scope}

\begin{scope}[shift={(0,\e)}]
\coordinate (t1) at (\s,2*\y);
\coordinate (t2) at (2*\s,2*\y);
\coordinate (t3) at (3*\s,2*\y);
\coordinate (i1) at (\s,\y+\m);
\coordinate (i2) at (2*\s,\y+\m);
\coordinate (b1) at (\s,1.5*\y);
\coordinate (b2) at (2*\s,1.5*\y);
\coordinate (b3) at (3*\s,\y);

\draw (t1) to[out=-90,in=90] (b1);
\draw (t2) to[out=-90,in=90] (b2);
\draw (t3) to[out=-90,in=90] (b3);
\draw (i1) to[out=-90,in=180] ++(0.5*\s,-0.2*\m) to[out=0,in=-90] (i2);
\end{scope}

\begin{scope}[shift={(0,\e)}]
\coordinate (t1) at (\s,0.5*\y);
\coordinate (t2) at (2*\s,0.5*\y);
\coordinate (t3) at (3*\s,\y);
\coordinate (b1) at (\s,\d);
\coordinate (b2) at (2*\s,\d);
\coordinate (b3) at (3*\s,\d);

\draw (t1) to[out=-90,in=90] (b1);
\draw (t2) to[out=-90,in=90] (b2);
\draw (t3) to[out=-90,in=90] (b3);
\end{scope}

\draw[shaded,draw=none] (\s,3*\y-\d)--(\s,\y+\m)--(2*\s,\y+\m)--(2*\s,3*\y-\d);
\draw[shaded,draw=none] (\s,\y+\m) to[out=-90,in=180] ++(0.5*\s,-0.2*\m) to[out=0,in=-90] (2*\s,\y+\m) -- (\s,\y+\m);
\draw[shaded,draw=none] (\s,0.5*\y)--(\s,\d)--(2*\s,\d)--(2*\s,0.5*\y);
\draw[shaded,rounded corners=4pt] (3*\s,\d) rectangle ++(\s,3*\y-2*\d);
\draw[shaded,draw=none] (3*\s,3*\y-\d)--(3*\s,\d)--(3.5*\s,\d)--(3.5*\s,3*\y-\d);

\draw[thick,fill=white,rounded corners=2pt] (\s-\r,\e+2*\y+\m) rectangle ++(\bwt,\bht);
\path (\s-\r,\e+2*\y+\m+0.5*\bh) -- ++(\r,0) node[scale=0.8] {\tiny{\textcolor{gray}{$D_{1}$}}};
\node at (\s,2*\y+\m+\bh) {$\star$};

\draw[thick,fill=white,rounded corners=2pt] (\s-\r,\e+\y+\m) rectangle ++(\bwm,\bhm);
\path (\s-\r,\e+\y+\m+0.5*\bh) -- ++(\r+0.5*\s,0) node[scale=0.8] {\tiny{\textcolor{gray}{$D_{2}$}}};
\node at (\s,\y+\m+\bh) {$\star$};

\draw[thick,fill=white,rounded corners=2pt] (\s-\r,\e+\m) rectangle ++(\bwb,\bhb);
\path (\s-\r,\e+\m+0.5*\bh) -- ++(\r+\s,0) node[scale=0.8] {\tiny{\textcolor{gray}{$D_{3}$}}};
\node at (3*\s,\m+\bh) {$\star$};

\draw[thick,rounded corners=5pt] (0,\d) rectangle (\orw,\orh-\d);
\node at (\s,\l*\y) {$\star$};
\end{tikzpicture}
\quad\text{ and }\quad
S = %
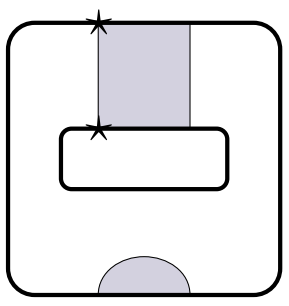
\begin{tikzpicture}[scale=0.5,baseline=22px]
\def \l {1}                     

\def \s {1.2}                   
\def \y {3*\s}                  
\def \e {0}	                
\def \r {0.5}                   

\def \bh {0.8}                  
\def \bhb {\bh}                 
\def \bwb {\r+\s+\r}            
\def \m {0.5*\y-0.5*\bh}        

\def \orw {3*\s}	        
\def \orh {\l*\y+2*\e}	        

\def \i {0.3}	                
\def \d {0}                     

\begin{scope}[shift={(0,\e)}]
\coordinate (t1) at (\s,\y);
\coordinate (t2) at (2*\s,\y);
\coordinate (b1) at (\s,0.5*\y+\d);
\coordinate (b2) at (2*\s,0.5*\y+\d);
\coordinate (i1) at (\s,\d);
\coordinate (i2) at (2*\s,\d);

\draw (t1) to[out=-90,in=90] (b1);
\draw (t2) to[out=-90,in=90] (b2);
\draw (i1) to[out=90,in=180] ++(0.5*\s,0.5*\m) to[out=0,in=90] (i2);

\draw[shaded,draw=none] (t1)--(b1)--(b2)--(t2);
\draw[shaded,draw=none] (i1) to[out=90,in=180] ++(0.5*\s,0.5*\m) to[out=0,in=90] (i2) -- (i1);
\end{scope}

\draw[thick,fill=white,rounded corners=2pt] (\s-\r,\e+\m) rectangle ++(\bwb,\bhb);
\node at (\s,\m+\bh) {$\star$};

\draw[thick,rounded corners=5pt] (0,\d) rectangle (\orw,\orh-\d);
\node at (\s,\l*\y) {$\star$};
\end{tikzpicture}\,,
\]
respectively. The composition of $T$ and $S$ through the $2$-box $D_{2}$ of $T$ is given by substituting $D_{2}$ with $S$, such that the boundary points of $D_{2}$ and $S$ are identified via their marked points on their repective boundaries. The strands of $T$ incident to $D_{2}$ are then connected to the strands of $S$ incident to its external box. Upong erasing the boundery of $D_{2}$, and performing an appopriate relabeling of the internal boxes to ensure label distinctness, one obtains the composed tangle denoted by $T\circ_{2} S$.
\[
T\circ_{2} S = %
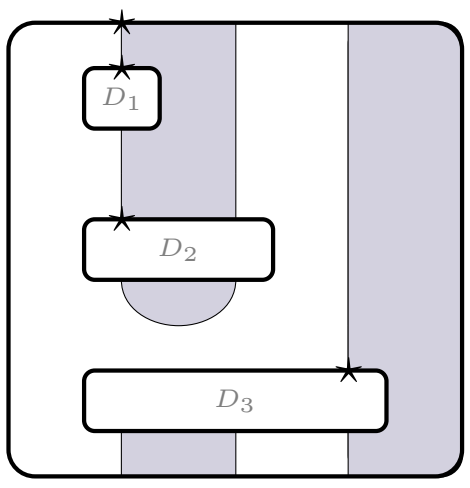
\begin{tikzpicture}[scale=0.5,baseline=40px]
\def \l {3}                     

\def \y {2}                     
\def \s {1.5}                   
\def \e {0}	                
\def \r {0.5}                   

\def \bh {0.8}                  
\def \bht {\bh}                 
\def \bwt {\r+\r}               
\def \bhm {\bh}                 
\def \bwm {\r+\s+\r}            
\def \bhb {\bh}                 
\def \bwb {\r+2*\s+\r}          
\def \m {0.5*\y-0.5*\bh}        

\def \orw {4*\s}	        
\def \orh {\l*\y+2*\e}	        

\def \i {0.3}	                
\def \d {0}                     

\begin{scope}[shift={(0,\e)}]
\coordinate (t1) at (\s,3*\y-\d);
\coordinate (t2) at (2*\s,3*\y-\d);
\coordinate (t3) at (3*\s,3*\y-\d);
\coordinate (b1) at (\s,2*\y);
\coordinate (b2) at (2*\s,2*\y);
\coordinate (b3) at (3*\s,2*\y);

\draw (t1) to[out=-90,in=90] (b1);
\draw (t2) to[out=-90,in=90] (b2);
\draw (t3) to[out=-90,in=90] (b3);
\end{scope}

\begin{scope}[shift={(0,\e)}]
\coordinate (t1) at (\s,2*\y);
\coordinate (t2) at (2*\s,2*\y);
\coordinate (t3) at (3*\s,2*\y);
\coordinate (i1) at (\s,\y+\m);
\coordinate (i2) at (2*\s,\y+\m);
\coordinate (b1) at (\s,1.5*\y);
\coordinate (b2) at (2*\s,1.5*\y);
\coordinate (b3) at (3*\s,\y);

\draw (t1) to[out=-90,in=90] (b1);
\draw (t2) to[out=-90,in=90] (b2);
\draw (t3) to[out=-90,in=90] (b3);
\draw (i1) to[out=-90,in=180] ++(0.5*\s,-0.2*\m) to[out=0,in=-90] (i2);
\end{scope}

\begin{scope}[shift={(0,\e)}]
\coordinate (t1) at (\s,0.5*\y);
\coordinate (t2) at (2*\s,0.5*\y);
\coordinate (t3) at (3*\s,\y);
\coordinate (b1) at (\s,\d);
\coordinate (b2) at (2*\s,\d);
\coordinate (b3) at (3*\s,\d);

\draw (t1) to[out=-90,in=90] (b1);
\draw (t2) to[out=-90,in=90] (b2);
\draw (t3) to[out=-90,in=90] (b3);
\end{scope}

\draw[shaded,draw=none] (\s,3*\y-\d)--(\s,\y+\m)--(2*\s,\y+\m)--(2*\s,3*\y-\d);
\draw[shaded,draw=none] (\s,\y+\m) to[out=-90,in=180] ++(0.5*\s,-0.2*\m) to[out=0,in=-90] (2*\s,\y+\m) -- (\s,\y+\m);
\draw[shaded,draw=none] (\s,0.5*\y)--(\s,\d)--(2*\s,\d)--(2*\s,0.5*\y);
\draw[shaded,rounded corners=4pt] (3*\s,\d) rectangle ++(\s,3*\y-2*\d);
\draw[shaded,draw=none] (3*\s,3*\y-\d)--(3*\s,\d)--(3.5*\s,\d)--(3.5*\s,3*\y-\d);

\draw[thick,fill=white,rounded corners=2pt] (\s-\r,\e+2*\y+\m) rectangle ++(\bwt,\bht);
\path (\s-\r,\e+2*\y+\m+0.5*\bh) -- ++(\r,0) node[scale=0.8] {\tiny{\textcolor{gray}{$D_{1}$}}};
\node at (\s,2*\y+\m+\bh) {$\star$};

\draw[thick,fill=white,rounded corners=2pt] (\s-\r,\e+\y+\m) rectangle ++(\bwm,\bhm);
\path (\s-\r,\e+\y+\m+0.5*\bh) -- ++(\r+0.5*\s,0) node[scale=0.8] {\tiny{\textcolor{gray}{$D_{2}$}}};
\node at (\s,\y+\m+\bh) {$\star$};

\draw[thick,fill=white,rounded corners=2pt] (\s-\r,\e+\m) rectangle ++(\bwb,\bhb);
\path (\s-\r,\e+\m+0.5*\bh) -- ++(\r+\s,0) node[scale=0.8] {\tiny{\textcolor{gray}{$D_{3}$}}};
\node at (3*\s,\m+\bh) {$\star$};

\draw[thick,rounded corners=5pt] (0,\d) rectangle (\orw,\orh-\d);
\node at (\s,\l*\y) {$\star$};
\end{tikzpicture}
\,
\circ_{2}
\,
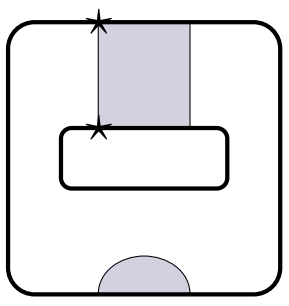
\begin{tikzpicture}[scale=0.5,baseline=22px]
\def \l {1}                     

\def \s {1.2}                   
\def \y {3*\s}                  
\def \e {0}	                
\def \r {0.5}                   

\def \bh {0.8}                  
\def \bhb {\bh}                 
\def \bwb {\r+\s+\r}            
\def \m {0.5*\y-0.5*\bh}        

\def \orw {3*\s}	        
\def \orh {\l*\y+2*\e}	        

\def \i {0.3}	                
\def \d {0}                     

\begin{scope}[shift={(0,\e)}]
\coordinate (t1) at (\s,\y);
\coordinate (t2) at (2*\s,\y);
\coordinate (b1) at (\s,0.5*\y+\d);
\coordinate (b2) at (2*\s,0.5*\y+\d);
\coordinate (i1) at (\s,\d);
\coordinate (i2) at (2*\s,\d);

\draw (t1) to[out=-90,in=90] (b1);
\draw (t2) to[out=-90,in=90] (b2);
\draw (i1) to[out=90,in=180] ++(0.5*\s,0.5*\m) to[out=0,in=90] (i2);

\draw[shaded,draw=none] (t1)--(b1)--(b2)--(t2);
\draw[shaded,draw=none] (i1) to[out=90,in=180] ++(0.5*\s,0.5*\m) to[out=0,in=90] (i2) -- (i1);
\end{scope}

\draw[thick,fill=white,rounded corners=2pt] (\s-\r,\e+\m) rectangle ++(\bwb,\bhb);
\node at (\s,\m+\bh) {$\star$};

\draw[thick,rounded corners=5pt] (0,\d) rectangle (\orw,\orh-\d);
\node at (\s,\l*\y) {$\star$};
\end{tikzpicture}
\,
=
\,
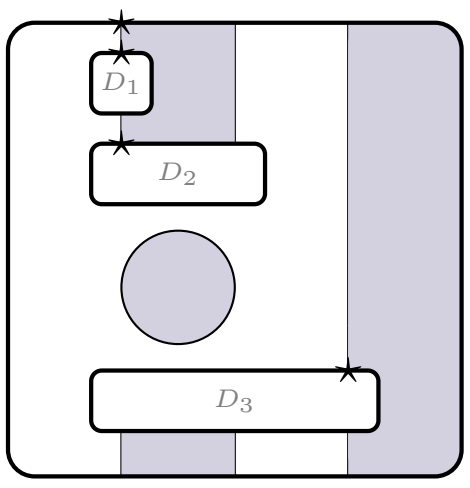
\begin{tikzpicture}[scale=0.5,baseline=40px]
\def \l {3}                     

\def \y {2}                     
\def \s {1.5}                   
\def \e {0}	                
\def \r {0.5}                   

\def \bh {0.8}                  
\def \bht {\bh}                 
\def \bwt {\r+\r}               
\def \bhm {\bh}                 
\def \bwm {\r+\s+\r}            
\def \bhb {\bh}                 
\def \bwb {\r+2*\s+\r}          
\def \m {0.5*\y-0.5*\bh}        

\def \orw {4*\s}	        
\def \orh {\l*\y+2*\e}	        

\def \i {0.3}	                
\def \d {0}                     
\def \r {0.4}                   

\begin{scope}[shift={(0,\e)}]
\coordinate (t1) at (\s,3*\y-\d);
\coordinate (t2) at (2*\s,3*\y-\d);
\coordinate (t3) at (3*\s,3*\y-\d);
\coordinate (b1) at (\s,2*\y);
\coordinate (b2) at (2*\s,2*\y);
\coordinate (b3) at (3*\s,2*\y);

\draw (t1) to[out=-90,in=90] (b1);
\draw (t2) to[out=-90,in=90] (b2);
\draw (t3) to[out=-90,in=90] (b3);
\end{scope}

\begin{scope}[shift={(0,\e)}]
\coordinate (t1) at (\s,2*\y);
\coordinate (t2) at (2*\s,2*\y);
\coordinate (t3) at (3*\s,2*\y);
\coordinate (i1) at (\s,\y+\m);
\coordinate (i2) at (2*\s,\y+\m);
\coordinate (b1) at (\s,1.5*\y);
\coordinate (b2) at (2*\s,1.5*\y);
\coordinate (b3) at (3*\s,\y);

\draw (t3) to[out=-90,in=90] (b3);
\end{scope}

\begin{scope}[shift={(0,\e)}]
\coordinate (t1) at (\s,0.5*\y);
\coordinate (t2) at (2*\s,0.5*\y);
\coordinate (t3) at (3*\s,\y);
\coordinate (b1) at (\s,\d);
\coordinate (b2) at (2*\s,\d);
\coordinate (b3) at (3*\s,\d);

\draw (t1) to[out=-90,in=90] (b1);
\draw (t2) to[out=-90,in=90] (b2);
\draw (t3) to[out=-90,in=90] (b3);
\end{scope}

\draw[shaded,draw=none] (\s,3*\y-\d)--(\s,2*\y)--(2*\s,2*\y)--(2*\s,3*\y-\d);
\draw[shaded] (\s,\y+\m-0.1) to[out=90,in=180] ++(0.5*\s,0.5*\s) to[out=0,in=90] ++(0.5*\s,-0.5*\s) to[out=-90,in=0] ++(-0.5*\s,-0.5*\s) to[out=180,in=-90] (\s,\y+\m-0.1);
\draw[shaded,draw=none] (\s,0.5*\y)--(\s,\d)--(2*\s,\d)--(2*\s,0.5*\y);
\draw[shaded,rounded corners=4pt,draw=none] (3*\s,\d) rectangle ++(\s,3*\y-2*\d);
\draw[shaded,draw=none] (3*\s,3*\y-\d)--(3*\s,\d)--(3.5*\s,\d)--(3.5*\s,3*\y-\d);

\draw[thick,fill=white,rounded corners=2pt] (\s-\r,\e+2*\y+\m+0.2) rectangle ++(\bwt,\bht);
\path (\s-\r,\e+2*\y+\m+0.2+0.5*\bh) -- ++(\r,0) node[scale=0.8] {\tiny{\textcolor{gray}{$D_{1}$}}};
\node at (\s,2*\y+\m+0.2+\bh) {$\star$};

\draw[thick,fill=white,rounded corners=2pt] (\s-\r,\e+\y+2*\m) rectangle ++(\bwm,\bhm);
\path (\s-\r,\e+\y+2*\m+0.5*\bh) -- ++(\r+0.5*\s,0) node[scale=0.8] {\tiny{\textcolor{gray}{$D_{2}$}}};
\node at (\s,\y+2*\m+\bh) {$\star$};

\draw[thick,fill=white,rounded corners=2pt] (\s-\r,\e+\m) rectangle ++(\bwb,\bhb);
\path (\s-\r,\e+\m+0.5*\bh) -- ++(\r+\s,0) node[scale=0.8] {\tiny{\textcolor{gray}{$D_{3}$}}};
\node at (3*\s,\m+\bh) {$\star$};

\draw[thick,rounded corners=5pt] (0,\d) rectangle (\orw,\orh-\d);
\node at (\s,\l*\y) {$\star$};
\end{tikzpicture}\,
\]
\end{ex}

\begin{nota}
Throughout this work, certain tangles will play a key role. Here, we fix the notation that will be used:
\begin{itemize}
\item the multiplication tangles $M^{k}:= M^{k}_{k,k}$ for all $k\geq 1$ and $k=0_{\pm}$;
\item the unit tangles $\uu^{k}$ for all $k\geq 1$ and $k=0_{\pm}$;
\item the identity tangles $I^{k}_{k}$ and the inclusion tangles $I^{k+1}_{k}$ for all $k\geq 1$ and $k=0_{\pm}$;
\item the Jones tangles $\e^{k}$ for all $k\geq 2$;
\item the left conditional expectaction tangles $(E')^{k}_{k}$ for all for $k\geq 1$;
\item the right conditional expectaction tangles $E^{k}_{k+1}$ for all $k\geq 1$ and $k=0_{\pm}$.
\end{itemize}
Moreover,
\[
M^{k}_{(l)} := \begin{cases} M^{k} &, l = 2 \\ M^{k}\circ_{1}M^{k}_{(l-1)} = M^{k}\circ_{2}M^{k}_{(l-1)} &, l > 2 \end{cases};
\]
and
\[
I^{k'}_{k} := I^{k'}_{k'-1}\circ\cdots\circ I^{k+1}_{k}, \qquad E^{k}_{k'}:=E^{k}_{k+1}\circ\cdots\circ E^{k'-1}_{k'},
\]
for any $k' > k \geq 0_{\pm}$.
\end{nota}

\begin{defi}
A {\em planar algebra} $\P = (\P_{n})_{n\in\N}$ consists of a collection of complex vector spaces indexed by the non-negative integers, equipped with a multilinear operadic action of the (coloured) planar operad: for each $k$-tangle $T$ with $b$ internal boxes of colors $k_{1},\dots,k_{b}$, a multilinear map
\[
Z^{\P}_{T}: \P_{k_{1}} \otimes \cdots \otimes \P_{k_{b}} \longrightarrow \P_{k},
\]
satisfying
\begin{enumerate}[label=(\roman*)]
\item {\em isotopy invariance}: $Z^{\P}_{T}$ depends only on the isotopy class of $T$;
\item {\em compatibility with composition}:
\[
Z^{\P}_{T\circ_{i} S} = Z^{\P}_{T}\left(\bigotimes^{i-1}_{j=1} \id_{\P_{k_{j}(T)}} \otimes Z^{\P}_{S} \otimes \bigotimes^{b}_{j=i+1} \id_{\P_{k_{j}(T)}}\right)
\]
whenever $T$ and $S$ are tangles such that $k_{i}(T) = k_{0}(S)$.
\end{enumerate}

A {\em planar $*$-algebra} is a planar algebra $\P = (\P_{n})_{n\in\N}$ equipped with a conjugate-linear involution $*:\P_{n} \to \P_{n}$ for each $n$, called the {\em adjoint map} on $\P_{n}$, such that for each tangle $T$, the following compatibility holds:
\[
\left(Z^{\P}_{T}(x_{1} \otimes \dots \otimes x_{b})\right)^{*} = Z^{\P}_{T^{\dagger}}(x^{*}_{1} \otimes \dots \otimes x^{*}_{b}),
\]
where $T^{\dagger}$ denotes the {\em adjoint} of the tangle $T$, i.e. $T^{\dagger}$ is given as the reflection of $T$ across a horizontal axis, with reversal of orientations and preservation of the shading pattern (shaded/unshaded regions are reflected accordingly).
\end{defi}


\begin{figure}[H]\centering
\begin{subfigure}[b]{0.45\textwidth}
\centering
\begin{tikzpicture}[scale=0.5]
\def \l {3}                     

\def \y {2}                     
\def \s {1.5}                   
\def \e {0}	                
\def \r {0.5}                   

\def \bh {0.8}                  
\def \bht {\bh}                 
\def \bwt {\r+\r}               
\def \bhm {\bh}                 
\def \bwm {\r+\s+\r}            
\def \bhb {\bh}                 
\def \bwb {\r+2*\s+\r}          
\def \m {0.5*\y-0.5*\bh}        

\def \orw {4*\s}	        
\def \orh {\l*\y+2*\e}	        

\def \i {0.3}	                
\def \d {0}                     

\begin{scope}[shift={(0,\e)}]
\coordinate (t1) at (\s,3*\y-\d);
\coordinate (t2) at (2*\s,3*\y-\d);
\coordinate (t3) at (3*\s,3*\y-\d);
\coordinate (b1) at (\s,2*\y);
\coordinate (b2) at (2*\s,2*\y);
\coordinate (b3) at (3*\s,2*\y);

\draw (t1) to[out=-90,in=90] (b1);
\draw (t2) to[out=-90,in=90] (b2);
\draw (t3) to[out=-90,in=90] (b3);
\end{scope}

\begin{scope}[shift={(0,\e)}]
\coordinate (t1) at (\s,2*\y);
\coordinate (t2) at (2*\s,2*\y);
\coordinate (t3) at (3*\s,2*\y);
\coordinate (i1) at (\s,\y+\m);
\coordinate (i2) at (2*\s,\y+\m);
\coordinate (b1) at (\s,1.5*\y);
\coordinate (b2) at (2*\s,1.5*\y);
\coordinate (b3) at (3*\s,\y);

\draw (t1) to[out=-90,in=90] (b1);
\draw (t2) to[out=-90,in=90] (b2);
\draw (t3) to[out=-90,in=90] (b3);
\draw (i1) to[out=-90,in=180] ++(0.5*\s,-0.2*\m) to[out=0,in=-90] (i2);
\end{scope}

\begin{scope}[shift={(0,\e)}]
\coordinate (t1) at (\s,0.5*\y);
\coordinate (t2) at (2*\s,0.5*\y);
\coordinate (t3) at (3*\s,\y);
\coordinate (b1) at (\s,\d);
\coordinate (b2) at (2*\s,\d);
\coordinate (b3) at (3*\s,\d);

\draw (t1) to[out=-90,in=90] (b1);
\draw (t2) to[out=-90,in=90] (b2);
\draw (t3) to[out=-90,in=90] (b3);
\end{scope}

\draw[shaded,draw=none] (\s,3*\y-\d)--(\s,\y+\m)--(2*\s,\y+\m)--(2*\s,3*\y-\d);
\draw[shaded,draw=none] (\s,\y+\m) to[out=-90,in=180] ++(0.5*\s,-0.2*\m) to[out=0,in=-90] (2*\s,\y+\m) -- (\s,\y+\m);
\draw[shaded,draw=none] (\s,0.5*\y)--(\s,\d)--(2*\s,\d)--(2*\s,0.5*\y);
\draw[shaded,rounded corners=4pt] (3*\s,\d) rectangle ++(\s,3*\y-2*\d);
\draw[shaded,draw=none] (3*\s,3*\y-\d)--(3*\s,\d)--(3.5*\s,\d)--(3.5*\s,3*\y-\d);

\draw[thick,fill=white,rounded corners=2pt] (\s-\r,\e+2*\y+\m) rectangle ++(\bwt,\bht);
\path (\s-\r,\e+2*\y+\m+0.5*\bh) -- ++(\r,0) node[scale=0.8] {\tiny{\textcolor{gray}{$D_{1}$}}};
\node at (\s,2*\y+\m+\bh) {$\star$};

\draw[thick,fill=white,rounded corners=2pt] (\s-\r,\e+\y+\m) rectangle ++(\bwm,\bhm);
\path (\s-\r,\e+\y+\m+0.5*\bh) -- ++(\r+0.5*\s,0) node[scale=0.8] {\tiny{\textcolor{gray}{$D_{2}$}}};
\node at (\s,\y+\m+\bh) {$\star$};

\draw[thick,fill=white,rounded corners=2pt] (\s-\r,\e+\m) rectangle ++(\bwb,\bhb);
\path (\s-\r,\e+\m+0.5*\bh) -- ++(\r+\s,0) node[scale=0.8] {\tiny{\textcolor{gray}{$D_{3}$}}};
\node at (3*\s,\m+\bh) {$\star$};

\draw[thick,rounded corners=5pt] (0,\d) rectangle (\orw,\orh-\d);
\node at (\s,\l*\y) {$\star$};
\end{tikzpicture}
\caption{$T$}
\end{subfigure}
\begin{subfigure}[b]{0.45\textwidth}
\centering
\begin{tikzpicture}[scale=0.5]
\def \l {3}                     

\def \y {2}                     
\def \s {1.5}                   
\def \e {0}	                
\def \r {0.5}                   

\def \bh {0.8}                  
\def \bht {\bh}                 
\def \bwt {\r+2*\s+\r}          
\def \bhm {\bh}                 
\def \bwm {\r+\s+\r}            
\def \bhb {\bh}                 
\def \bwb {\r+\r}               
\def \m {0.5*\y-0.5*\bh}        

\def \orw {4*\s}	        
\def \orh {\l*\y+2*\e}	        

\def \i {0.3}	                
\def \d {0}                     

\begin{scope}[shift={(0,\e)}]
\coordinate (t1) at (\s,3*\y-\d);
\coordinate (t2) at (2*\s,3*\y-\d);
\coordinate (t3) at (3*\s,3*\y-\d);
\coordinate (b1) at (\s,2.5*\y);
\coordinate (b2) at (2*\s,2.5*\y);
\coordinate (b3) at (3*\s,2*\y);

\draw (t1) to[out=-90,in=90] (b1);
\draw (t2) to[out=-90,in=90] (b2);
\draw (t3) to[out=-90,in=90] (b3);
\end{scope}

\begin{scope}[shift={(0,\e)}]
\coordinate (t1) at (\s,1.5*\y);
\coordinate (t2) at (2*\s,1.5*\y);
\coordinate (t3) at (3*\s,2*\y);
\coordinate (i1) at (\s,\y+\m+\bh);
\coordinate (i2) at (2*\s,\y+\m+\bh);
\coordinate (b1) at (\s,\y);
\coordinate (b2) at (2*\s,\y);
\coordinate (b3) at (3*\s,\y);

\draw (t1) to[out=-90,in=90] (b1);
\draw (t2) to[out=-90,in=90] (b2);
\draw (t3) to[out=-90,in=90] (b3);
\draw (i1) to[out=+90,in=180] ++(0.5*\s,\m) to[out=0,in=90] (i2);
\end{scope}

\begin{scope}[shift={(0,\e)}]
\coordinate (t1) at (\s,\y);
\coordinate (t2) at (2*\s,\y);
\coordinate (t3) at (3*\s,\y);
\coordinate (b1) at (\s,\d);
\coordinate (b2) at (2*\s,\d);
\coordinate (b3) at (3*\s,\d);

\draw (t1) to[out=-90,in=90] (b1);
\draw (t2) to[out=-90,in=90] (b2);
\draw (t3) to[out=-90,in=90] (b3);
\end{scope}

\draw[shaded,draw=none] (\s,3*\y-\d)--(\s,2.5*\y)--(2*\s,2.5*\y)--(2*\s,3*\y-\d);
\draw[shaded,draw=none] (\s,\y+\m+\bh) to[out=90,in=180] ++(0.5*\s,\m) to[out=0,in=90] (2*\s,\y+\m+\bh) -- (\s,\y+\m+\bh);
\draw[shaded,draw=none] (\s,\y+\m+\bh)--(\s,\d)--(2*\s,\d)--(2*\s,\y+\m+\bh);
\draw[shaded,rounded corners=4pt] (3*\s,\d) rectangle ++(\s,3*\y-2*\d);
\draw[shaded,draw=none] (3*\s,3*\y-\d)--(3*\s,\d)--(3.5*\s,\d)--(3.5*\s,3*\y-\d);

\draw[thick,fill=white,rounded corners=2pt] (\s-\r,\e+2*\y+\m) rectangle ++(\bwt,\bht);
\path (\s-\r,\e+2*\y+\m+0.5*\bh) -- ++(\r+\s,0) node[scale=0.8] {\tiny{\textcolor{gray}{$D_{3}$}}};
\node at (\s,2*\y+\m+\bh) {$\star$};

\draw[thick,fill=white,rounded corners=2pt] (\s-\r,\e+\y+\m) rectangle ++(\bwm,\bhm);
\path (\s-\r,\e+\y+\m+0.5*\bh) -- ++(\r+0.5*\s,0) node[scale=0.8] {\tiny{\textcolor{gray}{$D_{2}$}}};
\node at (\s,\y+\m+\bh) {$\star$};

\draw[thick,fill=white,rounded corners=2pt] (\s-\r,\e+\m) rectangle ++(\bwb,\bhb);
\path (\s-\r,\e+\m+0.5*\bh) -- ++(\r,0) node[scale=0.8] {\tiny{\textcolor{gray}{$D_{1}$}}};
\node at (\s,\m+\bh) {$\star$};

\draw[thick,rounded corners=5pt] (0,\d) rectangle (\orw,\orh-\d);
\node at (\s,\l*\y) {$\star$};
\end{tikzpicture}
\caption{$T^{\dagger}$}
\end{subfigure}

\caption{A tangle $T$ and its adjoint $T^{\dagger}$.}
\label{fig:tangle-involution}
\end{figure}
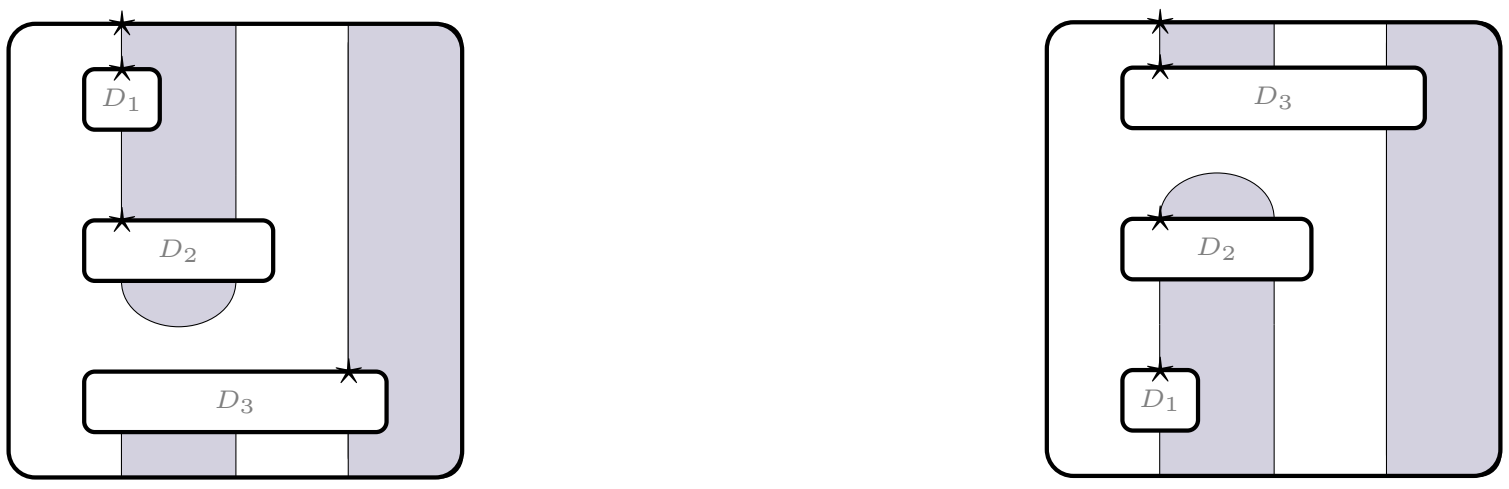

\begin{defi}
A {\em subfactor planar algebra} is a planar $*$-algebra $\P = (\P_{n})_{n\in\N}$ satisfying the following additional properties:
\begin{enumerate}[label=\textup{(\roman*)}]
\item there exists a positive scalar $\delta>0$, called the {\em modulus} of $\P$, such that any contractible closed loop in a tangle evaluates to multiplication by $\delta$;
\item the planar $*$-algebra is {\em connected}: the 0-box spaces $\P_{0_{+}}$ and $\mathcal{P}_{0_{-}}$ are $1$-dimensional;
\item each $\P_{n}$ is a finite-dimensional Hilbert space with positive-definite inner product given by
\[
\langle x|y \rangle_{\P_{n}} = \delta^{-n}Z^{\P}_{E^{0_{+}}_{n}}(y^{*}x);
\]
\item the planar $*$-algebra is {\em spherical}: closed diagrams are invariant under isotopy of the entire diagram, including rotation.
\end{enumerate}
\end{defi}

\begin{rem}
Given a subfactor planar algebra $\P = (\P_{n})_{n\in\N}$, follows from the definition that each Hilbert space $\P_{n}$ yields a finite-dimensional C*-algebra with unit map given by $Z^{\P}_{\uu^{n}}: \C \to \P_{n}$ and multiplication map given by $Z^{\P}_{M^{n}}: \P_{n} \otimes \P_{n} \to \P_{n}$. Moreover, the linear map $Z^{\P}_{I^{n}_{n}} = \id_{\P_{n}}$ and the linear map $Z^{\P}_{I^{n+1}_{n}}: \P_{n} \to \P_{n+1}$ yields an injective morphism of finite-dimensional C*-algebras.
\end{rem}

\begin{ex}
The more simplest example of subfactor planar algebra is the \textit{Temperley--Lieb--Jones planar algebra} $\TLJ(\delta)$ with $\delta>0$. 
\end{ex}

The theorem below shows that the pictorial framework of planar algebras serves as an important tool for establishing results in subfactor theory.

\begin{thm}[{\cite[Thm 4.2.1]{J21}}]\label{thm:jones}
Let $\mathcal{M}_{-1}:=\mathcal{N} \subset \mathcal{M}_{0}:=\mathcal{M} \overset{e_{1}}{\subset} \mathcal{M}_{1} \overset{e_{2}}{\subset} \mathcal{M}_{2} \overset{e_{3}}{\subset} \cdots$ be the Jones tower associated with a finite index extremal subfactor $\mathcal{N}\subset \mathcal{M}$. Then there exists a unique subfactor planar algebra $\P^{\mathcal{N}\subset \mathcal{M}}$ of modulus $\delta=[\mathcal{M}:\mathcal{N}]^{1/2}$ verifying the following conditions:
\begin{enumerate}[label=\textup{(J\arabic*)}]
\item $\P^{\mathcal{N}\subset \mathcal{M}}_{k} = \mathcal{N}'\cap \mathcal{M}_{k-1}$ for all $k\geq 1$;
\item $Z^{\P^{\mathcal{N}\subset \mathcal{M}}}_{\e^{k+1}}(1) = \delta e_{k}$ for all $k\geq 1$;
\item $Z^{\P^{\mathcal{N}\subset \mathcal{M}}}_{(E')^{k}_{k}}(x) = \delta \E^{\mathcal{N}'\cap \mathcal{M}_{k-1}}_{\mathcal{M}'\cap \mathcal{M}_{k-1}}(x)$ for all $x\in \mathcal{N}'\cap \mathcal{M}_{k-1}$ and $k\geq 1$;
\item $Z^{\P^{\mathcal{N}\subset \mathcal{M}}}_{E^{k}_{k+1}}(x) = \delta \E^{\mathcal{N}'\cap \mathcal{M}_{k}}_{\mathcal{N}'\cap \mathcal{M}_{k-1}}(x)$ for all $x\in \mathcal{N}'\cap \mathcal{M}_{k-1}$ and $k\geq 1$, and $Z^{\P^{\mathcal{N}\subset \mathcal{M}}}_{E^{0_{+}}_{1}}(x) = \delta\mathrm{tr}_{\mathcal{M}}(x)$ for all $x\in \mathcal{N}'\cap \mathcal{M}$.
\end{enumerate}
\end{thm}

In order to see when two planar algebras are the same, we recall the definition of a morphism of planar algebras, as introduced by Jones in \cite{J21}.

\begin{defi}
\label{def:planar_morphism}
A {\em morphism of planar algebras} $\psi:\P^{1}\to\P^{2}$ consists of a collection of linear maps $\{\psi_{n}:\P^{1}_{n}\to\P^{2}_{n}\}_{n\in\N}$, indexed by non-negative integers, compatibles with the action of the (coloured) planar operad: for each planar $k_{0}$-tangle $T$ with $b$ internal boxes, it holds
\[
Z^{\P^{2}}_{T}(\bigotimes^{b}_{i=1}\psi_{k_{i}}) = \psi_{k_{0}}Z^{\P^{1}}_{T}.
\]
If every linear map $\psi_{n}$ yields an isomorphism, the morphism $\psi$ is called an {\em isomorphism of planar algebras}. In this case, we say that $\P^{1}$ and $\P^{2}$ are {\em isomorphic planar algebras}.
\end{defi}

\begin{rem}
Let $\psi:\P^{1}\to\P^{2}$ be a non-zero morphism of planar algebras,
\begin{itemize}
\item in case $T$ is a $k_{0}$-tangle with no internal boxes, we have $Z^{\P^{2}}_{T} = \psi_{k_{0}}Z^{\P^{1}}_{T}$;

\item using the $0$-tangles $\uu^{0_{\pm}}$, necessarily $\P^{1}$ and $\P^{2}$ share the same modulus;

\item if each $\P^{i}$ is a subfactor planar algebra, then necessarily each $\psi_{n}$ yields an injective morphism of finite-dimensional C*-algebras.
\end{itemize}
\end{rem}

\begin{nota}
We denote by $\mathrm{SPA}_{\delta}$ the category whose objects are subfactor planar algebras of modulus $\delta$, and whose morphims are morphism of subfactor planar algebras.
\end{nota}

\medskip

The following theorem, called the {\em Guionnet--Jones--Shyakhtenko construction} or simply the {\em GJS construction}, together with Theorem~\ref{thm:jones} show that there is a correspondence between finite index extremal subfactors and subfactor planar algebras.

\begin{thm}[{\cite[Thm~8]{GJS10}}]
Any subfactor planar algebra $\P$ of modulus $\delta$ is isomorphic to the subfactor planar algebra $\P^{\mathcal{N}\subset \mathcal{M}}$ associated with an extremal subfactor $\mathcal{N}\subset \mathcal{M}$ of Jones index $\delta^{2}$.
\end{thm}

\begin{defi}
A subfactor planar algebra $\P$ is called {\em amenable} if the principal graph $\Gamma_{\P}$ associated with the canonical tower of finite-dimesional C*-algebra inclusions satisfy $\|\Gamma_{\P}\| = \delta$. We say that $\P$ is of {\em finite depth} if $\{n \in \N_{\geq 2} \mid \P_{n+1} = \spa\{\P_{n}Z^{\P}_{\e^{n+1}}(1_{\C})\P_{n}\}\}$ is a not empty set, in which case its mininum valued is called {\em the depth of $\P$}, otherwise $\P$ is called of {\em infinite depth}.
\end{defi}

\begin{rem}
It can be shown that any finite depth subfactor planar algebra is necessary amenable. On the other hand, any $\TLJ(\delta)$ is of infinite depth, it is amenable if $\delta=2$ and non amenable otherwise.
\end{rem}

\section{Ergodic actions associated with a subfactor planar algebra}\label{sec:ergodic_from_planar}

\subsection{Isometric embeddings associated with a subfactor planar algebra}

Given $k,l \in \N$, consider the following $(k+l)$-tangle with no internal boxes
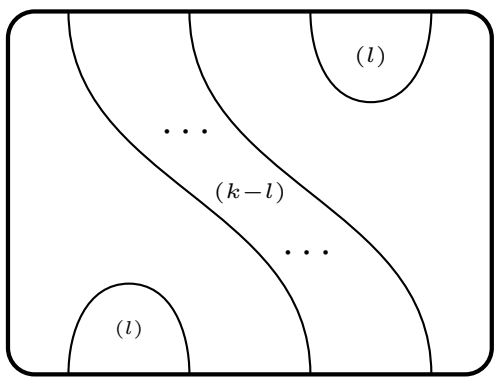
\[
A(k,l) = %
\left\{
\begin{array}{cl}
\vcenter{\hbox{
\begin{tikzpicture}[scale=0.8,baseline=7ex]
\def \rw {3}	
\def \rh {3}	
\def \s {\rw/3}	
\def \p {\s/3}	
\def \e {0.2}	
\def \l {0.5}	
\def \ch {\rh/4}

\begin{scope}[shift={(\l,0)}]
\coordinate (t1) at (0,\rh);
\coordinate (t2) at (\s,\rh);
\coordinate (t3) at (2*\s,\rh);
\coordinate (t4) at (\rw,\rh);
\coordinate (b1) at (0,0);
\coordinate (b2) at (\s,0);
\coordinate (b3) at (2*\s,0);
\coordinate (b4) at (\rw,0);

\draw (t1) to[out=-90,in=90] (b3);
\path (\s-\p,2*\rh/3) -- ++(2*\p,0) node[scale=0.8, midway] {$\cdots$};
\path (\s+\p,\rh/2) -- ++(\p,0) node[scale=0.8, midway] {$\scriptscriptstyle(k-l)$};
\path (2*\s-\p,\rh/3) -- ++(2*\p,0) node[scale=0.8, midway] {$\cdots$};
\draw (t2) to[out=-90,in=90] (b4);

\draw (b1) to[out=90,in=180] ++(\s/2,\ch) to[out=0,in=90] (b2);
\path (\p,\rh/8) -- ++(\p,0) node[scale=0.7, midway] {$\scriptscriptstyle(l)$};
\draw (t3) to[out=-90,in=180] ++(\s/2,-\ch) to[out=0,in=-90] (t4);
\path (2*\s+\p,7*\rh/8) -- ++(\p,0) node[scale=0.8, midway] {$\scriptscriptstyle(l)$};
\end{scope}

\draw[thick,rounded corners=5pt] (0,0) rectangle (\rw+2*\l,\rh);
\end{tikzpicture}}} %
& \text{if } k \geq l, \\ \\
\vcenter
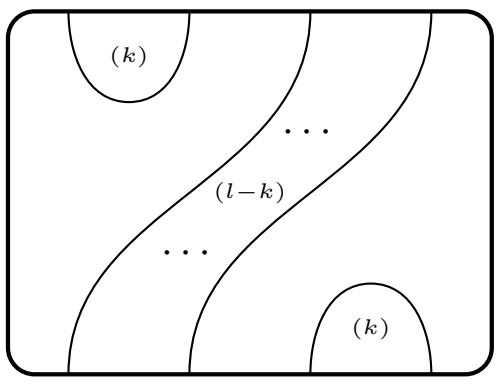
{\hbox{
\begin{tikzpicture}[scale=0.8,baseline=7ex]
\def \rw {3}	
\def \rh {3}	
\def \s {\rw/3}	
\def \p {\s/3}	
\def \e {0.2}	
\def \l {0.5}	
\def \ch {\rh/4}

\begin{scope}[shift={(\l,0)}]
\coordinate (t1) at (0,\rh);
\coordinate (t2) at (\s,\rh);
\coordinate (t3) at (2*\s,\rh);
\coordinate (t4) at (\rw,\rh);
\coordinate (b1) at (0,0);
\coordinate (b2) at (\s,0);
\coordinate (b3) at (2*\s,0);
\coordinate (b4) at (\rw,0);

\draw (t3) to[out=-90,in=90] (b1);
\path (2*\s-\p,2*\rh/3) -- ++(2*\p,0) node[scale=0.8, midway] {$\cdots$};
\path (\s+\p,\rh/2) -- ++(\p,0) node[scale=0.8, midway] {$\scriptscriptstyle(l-k)$};
\path (\s-\p,\rh/3) -- ++(2*\p,0) node[scale=0.8, midway] {$\cdots$};
\draw (t4) to[out=-90,in=90] (b2);

\draw (t1) to[out=-90,in=180] ++(\s/2,-\ch) to[out=0,in=-90] (t2);
\path (\p,7*\rh/8) -- ++(\p,0) node[scale=0.8, midway] {$\scriptscriptstyle(k)$};
\draw (b3) to[out=90,in=180] ++(\s/2,\ch) to[out=0,in=90] (b4);
\path (2*\s+\p,\rh/8) -- ++(\p,0) node[scale=0.8, midway] {$\scriptscriptstyle(k)$};
\end{scope}

\draw[thick,rounded corners=5pt] (0,0) rectangle (\rw+2*\l,\rh);
\end{tikzpicture}}} %
& \text{if } k \leq l.
\end{array}
\right.
\]

The tangles defined above are going to play an important rol in the construction of ergodic actions. In particular the next proposition will be necessary for the contruction of weak unitary tensor functors. Since its proof is mainly of a combinatorial nature, we postpone its proof to Appendix~\ref{appendix:A-tangles}.

\begin{prop}\label{prop:properties_A}
For any $n,k,l\in\N$, we have
\small
\begin{equation*}
M^{n+k+l}_{(3)}\circ(I^{n+k+l}_{n+k}\circ A(n,k),I^{n+k+l}_{k},A(n+k,l)) = M^{n+k+l}_{(3)}\circ(A(n,k+l),I^{n+k+l}_{k},I^{n+k+l}_{k+l}\circ A(k,l))
\end{equation*}
\normalsize
and
\begin{equation*}
A(k,l)^{\dagger} = A(l,k).
\end{equation*}
\end{prop}

Now, consider the $(k+l)$-tangle
\begin{equation}\tag{H}\label{eq:tangle_H}
H_{k,l} := M^{k+l}_{(3)}\circ(I^{k+l}_{k},A(k,l),I^{k+l}_{l}) = %
\left\{
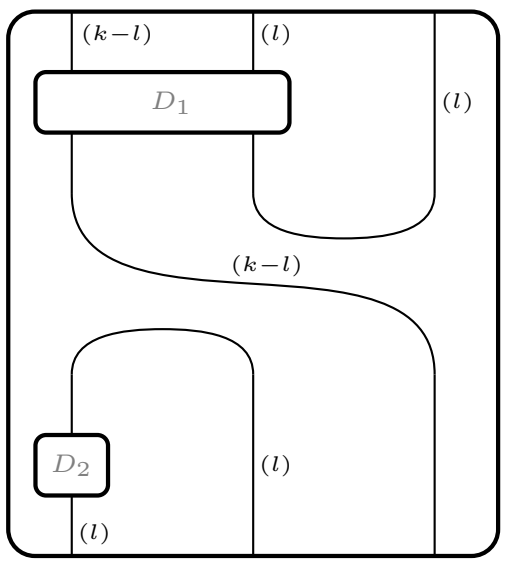
\begin{array}{cl}
\vcenter{\hbox{
\begin{tikzpicture}[PAdefn:iota]
\def \rw {4}	           
\def \rh {2}	           
\def \s {\rw/2}	           
\def \b {\rh/3}            
\def \p {\s/3}	           
\def \e {0.4}	           
\def \l {0.3}	           
\def \i {0.3}
\def \h {0.3}	           
\def \ch {\rh/4}
\def \n {3}                
\def \t {\rh/6}
\def \bh {2*\t}            
\def \bwt {\e+\s+\e}       
\def \bwb {\e+\e}          

\def \orw {\rw+2*\l+2*\e}  
\def \orh {\n*\rh}	   

\begin{scope}[shift={(\l+\e,0)}]
\coordinate (t1) at (0,3*\rh);
\coordinate (t2) at (\s,3*\rh);
\coordinate (t3) at (\rw,3*\rh);
\coordinate (b1) at (0,2*\rh);
\coordinate (b2) at (\s,2*\rh);
\coordinate (b3) at (\rw,2*\rh);

\draw (t1) -- (b1);
\path (\i,2*\rh+7*\rh/8) -- ++(\i+0.1,0) node[scale=0.8, midway] {$\scriptscriptstyle(k-l)$};
\draw (t2) -- (b2);
\path (\i/3+\s,2*\rh+7*\rh/8) -- ++(\i,0) node[scale=0.8, midway] {$\scriptscriptstyle(l)$};
\draw (t3) -- (b3);
\path (\i/3+2*\s,2*\rh+\rh/2) -- ++(\i,0) node[scale=0.8, midway] {$\scriptscriptstyle(l)$};

\draw[thick,fill=white,rounded corners=2pt] (-\e,2*\rh+2*\t) rectangle ++(\bwt,\bh);
\path (\e/4+\s/2,2*\rh+2*\t+\bh/2) -- ++(0,0) node[scale=0.8] {\tiny{\textcolor{gray}{$D_{1}$}}};
\end{scope}

\begin{scope}[shift={(\l+\e,0)}]
\coordinate (t1) at (0,\rh+\rh);
\coordinate (t2) at (\s,\rh+\rh);
\coordinate (t3) at (\rw,\rh+\rh);
\coordinate (b1) at (0,\rh);
\coordinate (b2) at (\s,\rh);
\coordinate (b3) at (\rw,\rh);

\draw (t1) to[out=-90,in=90] (b3);
\path (\s,\rh+\rh/2+0.2) -- ++(\i,0) node[scale=0.8, midway] {$\scriptscriptstyle(k-l)$};
\draw (b1) to[out=90,in=180] ++(\s/2,\ch) to[out=0,in=90] (b2);
\draw (t2) to[out=-90,in=180] ++(\s/2,-\ch) to[out=0,in=-90] (t3);
\end{scope}

\begin{scope}[shift={(\l+\e,0)}]
\coordinate (t1) at (0,\rh);
\coordinate (t2) at (\s,\rh);
\coordinate (t3) at (\rw,\rh);
\coordinate (b1) at (0,0);
\coordinate (b2) at (\s,0);
\coordinate (b3) at (\rw,0);

\draw (t1) -- (b1);
\path (\i/3,\rh/8) -- ++(\i,0) node[scale=0.8, midway] {$\scriptscriptstyle(l)$};
\draw (t2) -- (b2);
\path (\i/3+\s,\rh/2) -- ++(\i,0) node[scale=0.8, midway] {$\scriptscriptstyle(l)$};
\draw (t3) -- (b3);

\draw[thick,fill=white,rounded corners=2pt] (-\e,2*\t) rectangle ++(\bwb,\bh);
\path (0,2*\t+\bh/2) -- ++(0,0) node[scale=0.8] {\tiny{\textcolor{gray}{$D_{2}$}}};
\end{scope}

\draw[thick,rounded corners=5pt] (0,0) rectangle (\orw,\orh);
\end{tikzpicture}}} %
& \text{if } k \geq l, \\ \\
\vcenter
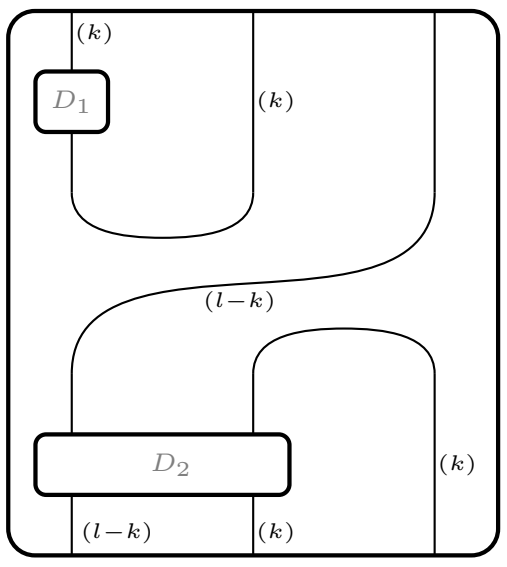
{\hbox{
\begin{tikzpicture}[PAdefn:iota]
\def \rw {4}	           
\def \rh {2}	           
\def \s {\rw/2}	           
\def \b {\rh/3}            
\def \p {\s/3}	           
\def \e {0.4}	           
\def \l {0.3}	           
\def \i {0.3}
\def \h {0.3}	           
\def \ch {\rh/4}
\def \n {3}                
\def \t {\rh/6}
\def \bh {2*\t}            
\def \bwt {\e+\e}          
\def \bwb {\e+\s+\e}       

\def \orw {\rw+2*\l+2*\e}  
\def \orh {\n*\rh}	   

\begin{scope}[shift={(\l+\e,0)}]
\coordinate (t1) at (0,3*\rh);
\coordinate (t2) at (\s,3*\rh);
\coordinate (t3) at (\rw,3*\rh);
\coordinate (b1) at (0,2*\rh);
\coordinate (b2) at (\s,2*\rh);
\coordinate (b3) at (\rw,2*\rh);

\draw (t1) -- (b1);
\path (\i/3,2*\rh+7*\rh/8) -- ++(\i,0) node[scale=0.8, midway] {$\scriptscriptstyle(k)$};
\draw (t2) -- (b2);
\path (\i/3+\s,2*\rh+\rh/2) -- ++(\i,0) node[scale=0.8, midway] {$\scriptscriptstyle(k)$};
\draw (t3) -- (b3);

\draw[thick,fill=white,rounded corners=2pt] (-\e,2*\rh+2*\t) rectangle ++(\bwt,\bh);
\path (0,2*\rh+2*\t+\bh/2) -- ++(0,0) node[scale=0.8] {\tiny{\textcolor{gray}{$D_{1}$}}};
\end{scope}

\begin{scope}[shift={(\l+\e,0)}]
\coordinate (t1) at (0,\rh+\rh);
\coordinate (t2) at (\s,\rh+\rh);
\coordinate (t3) at (2*\s,\rh+\rh);
\coordinate (t4) at (\rw,\rh+\rh);
\coordinate (b1) at (0,\rh);
\coordinate (b2) at (\s,\rh);
\coordinate (b3) at (2*\s,\rh);
\coordinate (b4) at (\rw,\rh);

\draw (t3) to[out=-90,in=90] (b1);
\path (\s,\rh+\rh/2-0.2) -- ++(-\i,0) node[scale=0.8, midway] {$\scriptscriptstyle(l-k)$};
\draw (b2) to[out=90,in=180] ++(\s/2,\ch) to[out=0,in=90] (b3);
\draw (t1) to[out=-90,in=180] ++(\s/2,-\ch) to[out=0,in=-90] (t2);
\end{scope}

\begin{scope}[shift={(\l+\e,0)}]
\coordinate (t1) at (0,\rh);
\coordinate (t2) at (\s,\rh);
\coordinate (t3) at (\rw,\rh);
\coordinate (b1) at (0,0);
\coordinate (b2) at (\s,0);
\coordinate (b3) at (\rw,0);

\draw (t1) -- (b1);
\path (\i,\rh/8) -- ++(\i+0.1,0) node[scale=0.8, midway] {$\scriptscriptstyle(l-k)$};
\draw (t2) -- (b2);
\path (\i/3+\s,\rh/8) -- ++(\i,0) node[scale=0.8, midway] {$\scriptscriptstyle(k)$};
\draw (t3) -- (b3);
\path (\i/3+2*\s,\rh/2) -- ++(\i,0) node[scale=0.8, midway] {$\scriptscriptstyle(k)$};

\draw[thick,fill=white,rounded corners=2pt] (-\e,2*\t) rectangle ++(\bwb,\bh);
\path (\e/4+\s/2,2*\t+\bh/2) -- ++(0,0) node[scale=0.8] {\tiny{\textcolor{gray}{$D_{2}$}}};
\end{scope}

\draw[thick,rounded corners=5pt] (0,0) rectangle (\orw,\orh);
\end{tikzpicture}}} %
& \text{if } k \leq l. 
\end{array}
\right.
\end{equation}

The next lemmas give some useful equalities about the tangles $H$ defined above.

\begin{lem}\label{lem:associative_H}
For any $n,k,l\in\N$, we have
\[
H_{n+k,l}\circ_{1} H_{n,k} = H_{n,k+l}\circ_{2} H_{k,l}, \qquad H^{\dagger}_{k,l} = (12)(H_{l,k}).
\]
\end{lem}
\begin{proof}
Fix $n,k,l\in\N$. By Proposition~\ref{prop:properties_A}, we have
\begin{align*}
H_{n+k,l}\circ_{1} H_{n,k} & = M^{n+k+l}_{(3)}\circ(I^{n+k+l}_{n+k},A(n+k,l),I^{n+k+l}_{l})\circ_{1} M^{n+k}_{(3)}\circ(I^{n+k}_{n},A(n,k),I^{n+k}_{k}) \\
& = M^{n+k+l}_{(5)}\circ(I^{n+k+l}_{n},I^{n+k+l}_{n+k}\circ A(n,k),I^{n+k+l}_{k},A(n+k,l),I^{n+k+l}_{l}) \\
& = M^{n+k+l}_{(5)}\circ(I^{n+k+l}_{n},A(n,k+l),I^{n+k+l}_{k},I^{n+k+l}_{k+l}\circ A(k,l),I^{n+k+l}_{l}) \\
& = M^{n+k+l}_{(3)}\circ(I^{n+k+l}_{k+l},A(n,k+l),I^{n+k+l}_{k+l})\circ_{2} M^{k+l}_{(3)}\circ(I^{k+l}_{k},A(k,l),I^{k+l}_{k}) \\
& = H_{n,k+l}\circ_{2} H_{k,l}.
\end{align*}
Finally, the second statement follows directly from the definition of the tangles $H$.
\end{proof}

\begin{lem}\label{lem:isometry_H}
For any $k,l\in\N$, we have
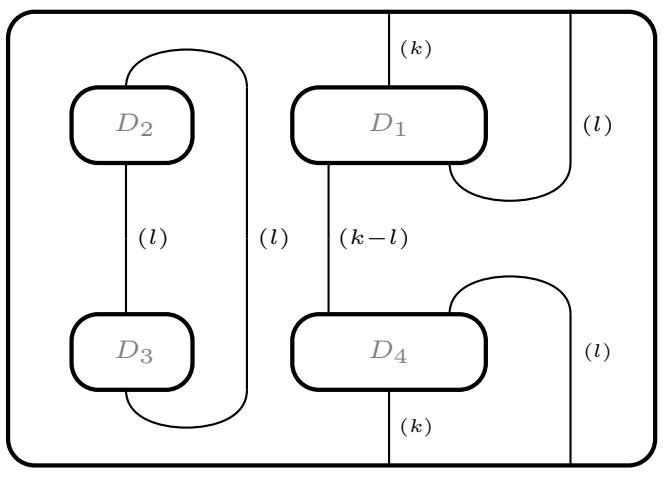
\[
M^{k+l}\circ (H_{k,l},H_{l,k}) = %
\left\{
\begin{array}{cl}
\vcenter{\hbox{
\begin{tikzpicture}[PAdefn:iota]
\def \rw {4}	           
\def \rh {2.5}	           
\def \s {\rw/3}	           

\def \p {\s/3}	           
\def \e {0.4}	           
\def \i {0.3}	           
\def \l {0.3}	           
\def \c {3*\t/6}           

\def \n {2}                
\def \t {\rh/3}
\def \bh {2*\t}            
\def \bwl {\p+\s+\p}       
\def \bwr {\p+2*\s\p}      

\def \orw {4*\s+2*\l+3*\e} 
\def \orh {\n*\rh}	   

\begin{scope}[shift={(2*\l,0)}]
\begin{scope}[shift={(\l+\e,0)}]
\coordinate (t1) at (0,2*\rh);
\coordinate (t2) at (\s,2*\rh);
\coordinate (i1) at (0,\rh+2*\t);
\coordinate (i2) at (\s,\rh+2*\t);
\coordinate (j1) at (0,\rh+\t);
\coordinate (j2) at (\s,\rh+\t);
\coordinate (b1) at (0,\rh);
\coordinate (b2) at (\s,\rh);

\draw (i1) to[out=90,in=180] ++(\s/2,\c) to[out=0,in=90] (i2);
\draw (j1) -- (b1);
\draw (i2) -- (j2) -- (b2);

\draw[thick,rounded corners=5pt] (-\e-0.2,\rh+\t) rectangle ++(\s,\t);
\path (0.1,\rh+3*\t/2) -- ++(0,0) node[scale=0.8] {\tiny{\textcolor{gray}{$D_{2}$}}};
\end{scope}

\begin{scope}[shift={(\l+\e,0)}]
\coordinate (t1) at (0,\rh);
\coordinate (t2) at (\s,\rh);
\coordinate (i1) at (0,2*\t);
\coordinate (i2) at (\s,2*\t);
\coordinate (j1) at (0,\t);
\coordinate (j2) at (\s,\t);
\coordinate (b1) at (0,0);
\coordinate (b2) at (\s,0);

\draw (t1) -- (i1);
\draw (t2) -- (i2) -- (j2);
\draw (j1) to[out=-90,in=180] ++(\s/2,-\c) to[out=0,in=-90] (j2);

\draw[thick,rounded corners=5pt] (-\e-0.2,\t) rectangle ++(\s,\t);
\path (0.1,3*\t/2) -- ++(0,0) node[scale=0.8] {\tiny{\textcolor{gray}{$D_{3}$}}};
\end{scope}

\path (2*\l,\rh) -- ++(\i+0.1,0) node[scale=0.8] {$\scriptscriptstyle(l)$};
\path (2*\l+\s,\rh) -- ++(\i+0.1,0) node[scale=0.8] {$\scriptscriptstyle(l)$};
\end{scope}

\begin{scope}[shift={(\l+\s+3*\e,0)}]
\begin{scope}[shift={(\l+\e,0)}]
\coordinate (t1) at (0,2*\rh);
\coordinate (t2) at (\s,2*\rh);
\coordinate (t3) at (2*\s,2*\rh);
\coordinate (i1) at (0,\rh+2*\t);
\coordinate (i2) at (\s,\rh+2*\t);
\coordinate (i3) at (2*\s,\rh+2*\t);
\coordinate (j1) at (0,\rh+\t);
\coordinate (j2) at (\s,\rh+\t);
\coordinate (j3) at (2*\s,\rh+\t);
\coordinate (b1) at (0,\rh);
\coordinate (b2) at (\s,\rh);
\coordinate (b3) at (2*\s,\rh);

\draw (\s/2,2*\rh) -- (\s/2,\rh+2*\t);
\path (\s/2,\rh+5*\t/2) -- ++(\i,0) node[scale=0.7] {$\scriptscriptstyle(k)$};
\draw (j1) -- (b1);
\draw (j2) to[out=-90,in=180] ++(\s/2,-\c) to[out=0,in=-90] (j3);
\draw (t3) -- (i3) -- (j3);
\path (2*\s,\rh+3*\t/2) -- ++(\i,0) node[scale=0.8] {$\scriptscriptstyle(l)$};

\draw[thick,rounded corners=5pt] (-\e,\rh+\t) rectangle ++(\s+2*\e,\t);
\path (0,\rh+3*\t/2) -- ++(\s/2,0) node[scale=0.8] {\tiny{\textcolor{gray}{$D_{1}$}}};
\end{scope}

\begin{scope}[shift={(\l+\e,0)}]
\coordinate (t1) at (0,\rh);
\coordinate (t2) at (\s,\rh);
\coordinate (t3) at (2*\s,\rh);
\coordinate (i1) at (0,2*\t);
\coordinate (i2) at (\s,2*\t);
\coordinate (i3) at (2*\s,2*\t);
\coordinate (j1) at (0,\t);
\coordinate (j2) at (\s,\t);
\coordinate (j3) at (2*\s,\t);
\coordinate (b1) at (0,0);
\coordinate (b2) at (\s,0);
\coordinate (b3) at (2*\s,0);

\draw (t1) -- (i1);
\draw (\s/2,\t) -- (\s/2,0);
\path (\s/2,\t/2) -- ++(\i,0) node[scale=0.7] {$\scriptscriptstyle(k)$};
\draw (i2) to[out=90,in=180] ++(\s/2,\c) to[out=0,in=90] (i3);
\draw (i3) -- (j3) -- (b3);
\path (2*\s,3*\t/2) -- ++(\i,0) node[scale=0.7] {$\scriptscriptstyle(l)$};

\draw[thick,rounded corners=5pt] (-\e,\t) rectangle ++(\s+2*\e,\t);
\path (0,3*\t/2) -- ++(\s/2,0) node[scale=0.8] {\tiny{\textcolor{gray}{$D_{4}$}}};
\end{scope}

\path (\l+\e,\rh) -- ++(\i+0.2,0) node[scale=0.8] {$\scriptscriptstyle(k-l)$};
\end{scope}

\draw[thick,rounded corners=5pt] (0,0) rectangle (\orw,\orh);
\end{tikzpicture}}} %
& \text{if } k \geq l, \\ \\
\vcenter
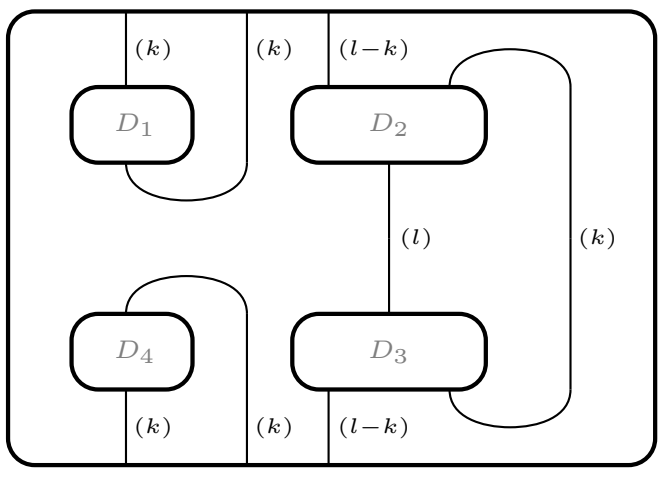
{\hbox{
\begin{tikzpicture}[PAdefn:iota]
\def \rw {4}	           
\def \rh {2.5}	           
\def \s {\rw/3}	           

\def \p {\s/3}	           
\def \e {0.4}	           
\def \i {0.3}	           
\def \l {0.3}	           
\def \ch {3*\t/6}

\def \n {2}                
\def \t {\rh/3}
\def \bh {2*\t}            
\def \bwl {\p+\s+\p}       
\def \bwr {\p+2*\s\p}      

\def \orw {4*\s+2*\l+3*\e} 
\def \orh {\n*\rh}	   

\begin{scope}[shift={(2*\l,0)}]
\begin{scope}[shift={(\l+\e,0)}]
\coordinate (t1) at (0,2*\rh);
\coordinate (t2) at (\s,2*\rh);
\coordinate (i1) at (0,\rh+2*\t);
\coordinate (i2) at (\s,\rh+2*\t);
\coordinate (j1) at (0,\rh+\t);
\coordinate (j2) at (\s,\rh+\t);
\coordinate (b1) at (0,\rh);
\coordinate (b2) at (\s,\rh);

\draw (t1) -- (i1);
\path (0,\rh+5*\t/2) -- ++(\i,0) node[scale=0.8] {$\scriptscriptstyle(k)$};
\draw (t2) -- (i2) -- (j2);
\path (\s,\rh+5*\t/2) -- ++(\i,0) node[scale=0.8] {$\scriptscriptstyle(k)$};
\draw (j1) to[out=-90,in=180] ++(\s/2,-\ch) to[out=0,in=-90] (j2);

\draw[thick,rounded corners=5pt] (-\e-0.2,\rh+\t) rectangle ++(\s,\t);
\path (0.1,\rh+3*\t/2) -- ++(0,0) node[scale=0.8] {\tiny{\textcolor{gray}{$D_{1}$}}};
\end{scope}

\begin{scope}[shift={(\l+\e,0)}]
\coordinate (t1) at (0,\rh);
\coordinate (t2) at (\s,\rh);
\coordinate (i1) at (0,2*\t);
\coordinate (i2) at (\s,2*\t);
\coordinate (j1) at (0,\t);
\coordinate (j2) at (\s,\t);
\coordinate (b1) at (0,0);
\coordinate (b2) at (\s,0);

\draw (i1) to[out=90,in=180] ++(\s/2,\ch) to[out=0,in=90] (i2);
\draw (i2) -- (j2) -- (b2);
\path (\s,\t/2) -- ++(\i,0) node[scale=0.8] {$\scriptscriptstyle(k)$};
\draw (j1) -- (b1);
\path (0,\t/2) -- ++(\i,0) node[scale=0.8] {$\scriptscriptstyle(k)$};

\draw[thick,rounded corners=5pt] (-\e-0.2,\t) rectangle ++(\s,\t);
\path (0.1,3*\t/2) -- ++(0,0) node[scale=0.8] {\tiny{\textcolor{gray}{$D_{4}$}}};
\end{scope}
\end{scope}

\begin{scope}[shift={(\l+\s+3*\e,0)}]
\begin{scope}[shift={(\l+\e,0)}]
\coordinate (t1) at (0,2*\rh);
\coordinate (t2) at (\s,2*\rh);
\coordinate (t3) at (2*\s,2*\rh);
\coordinate (i1) at (0,\rh+2*\t);
\coordinate (i2) at (\s,\rh+2*\t);
\coordinate (i3) at (2*\s,\rh+2*\t);
\coordinate (j1) at (0,\rh+\t);
\coordinate (j2) at (\s,\rh+\t);
\coordinate (j3) at (2*\s,\rh+\t);
\coordinate (b1) at (0,\rh);
\coordinate (b2) at (\s,\rh);
\coordinate (b3) at (2*\s,\rh);

\draw (t1) -- (i1);
\path (0,\rh+5*\t/2) -- ++(\i+0.2,0) node[scale=0.8] {$\scriptscriptstyle(l-k)$};
\draw (i2) to[out=90,in=180] ++(\s/2,\ch) to[out=0,in=90] (i3);
\draw (i3) -- (j3) -- (b3);
\draw (\s/2,\rh+\t) -- (\s/2,\rh);

\draw[thick,rounded corners=5pt] (-\e,\rh+\t) rectangle ++(\s+2*\e,\t);
\path (0,\rh+3*\t/2) -- ++(\s/2,0) node[scale=0.8] {\tiny{\textcolor{gray}{$D_{2}$}}};
\end{scope}

\begin{scope}[shift={(\l+\e,0)}]
\coordinate (t1) at (0,\rh);
\coordinate (t2) at (\s,\rh);
\coordinate (t3) at (2*\s,\rh);
\coordinate (i1) at (0,2*\t);
\coordinate (i2) at (\s,2*\t);
\coordinate (i3) at (2*\s,2*\t);
\coordinate (j1) at (0,\t);
\coordinate (j2) at (\s,\t);
\coordinate (j3) at (2*\s,\t);
\coordinate (b1) at (0,0);
\coordinate (b2) at (\s,0);
\coordinate (b3) at (2*\s,0);

\draw (\s/2,\rh) -- (\s/2,2*\t);
\draw (t3) -- (i3) -- (j3);
\draw (j1) -- (b1);
\path (0,\t/2) -- ++(\i+0.2,0) node[scale=0.8] {$\scriptscriptstyle(l-k)$};
\draw (j2) to[out=-90,in=180] ++(\s/2,-\ch) to[out=0,in=-90] (j3);

\draw[thick,rounded corners=5pt] (-\e,\t) rectangle ++(\s+2*\e,\t);
\path (0,3*\t/2) -- ++(\s/2,0) node[scale=0.8] {\tiny{\textcolor{gray}{$D_{3}$}}};
\end{scope}

 \path (\l+\e+\s/2,\rh) -- ++(\i,0) node[scale=0.8] {$\scriptscriptstyle(l)$};
\path (\l+\e+2*\s,\rh) -- ++(\i,0) node[scale=0.8] {$\scriptscriptstyle(k)$};
\end{scope}

\draw[thick,rounded corners=5pt] (0,0) rectangle (\orw,\orh);
\end{tikzpicture}}} %
& \text{if } k \leq l. 
\end{array}
\right.
\]
Moreover, the following equality holds
\[
\sigma(E^{+}_{k+l}\circ M^{k+l}\circ (H_{k,l},H_{l,k})) = \left\{
\begin{array}{cl}
M^{+}\circ (E^{+}_{k}\circ M^{k},E^{+}_{l}\circ M^{l}) & \text{if } \sigma = (2,3,4) \in S_{4}, \\
M^{+}\circ (E^{+}_{l}\circ M^{l},E^{+}_{k}\circ M^{k}) & \text{if } \sigma = (1,3,2) \in S_{4}. \\
\end{array}
\right.
\] 
\end{lem}
\begin{proof}
It follows from a straightforward graphical calculus verification.
\end{proof}

Given $k,l\in\N$, consider the $l$-tangle
\[
Q^{l}_{2k+l} := %
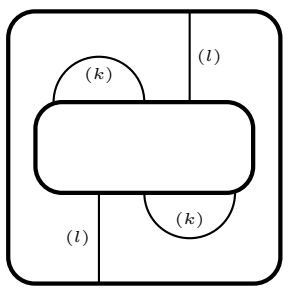
\begin{tikzpicture}[scale=0.6,baseline=5ex]
\def \rw {2}	
\def \rh {3}	
\def \s {\rw/2}	

\def \p {\s/3}	
\def \e {0.2}	
\def \i {0.2}	
\def \l {0.5}	

\def \t {\rh/3}
\def \ch {3*\t/6}

\begin{scope}[shift={(\l,0)}]
\coordinate (t1) at (0,\rh);
\coordinate (t2) at (\s,\rh);
\coordinate (t3) at (1.5*\s,\rh);
\coordinate (i1) at (0,2*\t);
\coordinate (i2) at (\s,2*\t);
\coordinate (i3) at (1.5*\s,2*\t);
\coordinate (j1) at (0.5*\s,\t);
\coordinate (j2) at (\s,\t);
\coordinate (j3) at (\rw,\t);
\coordinate (b1) at (0.5*\s,0);
\coordinate (b2) at (\s,0);
\coordinate (b3) at (\rw,0);

\draw (t3) to[out=-90,in=90] (i3);
\path (1.5*\s,\rh-0.5*\t) -- ++(\p+0.1,0) node[scale=0.6, midway] {$\scriptscriptstyle(l)$};

\draw (i1) to[out=90,in=180] ++(\s/2,\ch) to[out=0,in=90] (i2);
\path (\s/2-0.1,5*\rh/6-0.2) -- ++(\i,0) node[scale=0.6, midway] {$\scriptscriptstyle(k)$};

\draw (j1) to[out=-90,in=90] (b1);
\path (0.5*\s-0.4,0.5*\t) -- ++(\p,0) node[scale=0.6, midway] {$\scriptscriptstyle(l)$};

\draw (j2) to[out=-90,in=180] ++(\s/2,-\ch) to[out=0,in=-90] (j3);
\path (\s+\s/2-0.1,\rh/6+0.2) -- ++(\i,0) node[scale=0.6, midway] {$\scriptscriptstyle(k)$};

\draw[thick,rounded corners=5pt] (-\e,\t) rectangle ++(2*\s+2*\e,\t);
\end{scope}

\draw[thick,rounded corners=5pt] (0,0) rectangle (\rw+2*\l,\rh);
\end{tikzpicture}\,,
\]
then set
\[
\lop^{l}_{k,k+l} := Q^{l}_{2k+l}\circ I^{2k+l}_{k+l}\circ M^{k+l}\circ_{1} I^{k+l}_{k} \qquad\text{and}\qquad \rop^{k}_{k+l,l} := (1,2)(\lop^{k}_{l,k+l})^{\dagger},
\]
for any $k,l\in\N$. The next lemma give some useful equalities about the planar tangles $\lop$ and $\rop$.

\begin{lem}\label{lem:adjoint_iota_tangles}
For any $k,l\in\N$, we have
\begin{equation*}
\lop^{l}_{k,k+l} = %
\left\{
\begin{array}{cl}
\vcenter{\hbox{
\begin{tikzpicture}[scale=0.4,baseline=13ex]
\def \l {4}                     

\def \y {2.8}                   
\def \s {1.5}                   
\def \e {0}	                
\def \r {0.4}                   

\def \bh {1.4}                  
\def \bht {\bh}                 
\def \bwt {\r+\s+\r}            
\def \bhb {\bh}                 
\def \bwb {\r+2*\s+\r}          
\def \m {0.5*\y-0.5*\bh}        

\def \orw {6*\s}	        
\def \orh {\l*\y+2*\e}	        

\def \i {0.3}	                
\def \d {0.6}                   

\begin{scope}[shift={(0,\e)}]
\coordinate (t1) at (\s,4*\y);
\coordinate (t2) at (2*\s,4*\y);
\coordinate (t3) at (3*\s,4*\y);
\coordinate (t4) at (4*\s,4*\y);
\coordinate (t5) at (5*\s,4*\y+\e-\d);
\coordinate (b1) at (\s,3*\y);
\coordinate (b2) at (2*\s,3*\y);
\coordinate (b3) at (3*\s,3*\y);
\coordinate (b4) at (4*\s,3*\y);
\coordinate (b5) at (5*\s,3*\y);

\draw (t5) to[out=-90,in=90] (b5);
\draw (b1) to[out=90,in=90] (b4);
\path (2.5*\s,3.5*\y+0.2) -- ++(\i-0.2,0) node[scale=0.6, midway] {$\scriptscriptstyle(k-l)$};
\draw (b2) to[out=90,in=90] (b3);
\path (2.5*\s,3*\y+0.1) -- ++(\i-0.2,0) node[scale=0.6, midway] {$\scriptscriptstyle(l)$};
\end{scope}

\begin{scope}[shift={(0,\e)}]
\coordinate (t1) at (\s,3*\y);
\coordinate (t2) at (2*\s,3*\y);
\coordinate (t3) at (3*\s,3*\y);
\coordinate (t4) at (4*\s,3*\y);
\coordinate (t5) at (5*\s,3*\y);
\coordinate (b1) at (\s,2*\y);
\coordinate (b2) at (2*\s,2*\y);
\coordinate (b3) at (3*\s,2*\y);
\coordinate (b4) at (4*\s,2*\y);
\coordinate (b5) at (5*\s,2*\y);

\draw (t1) to[out=-90,in=90] (b1);
\draw (t2) to[out=-90,in=90] (b2);
\draw (t3) to[out=-90,in=90] (b3);
\draw (t4) to[out=-90,in=90] (b4);
\draw (t5) to[out=-90,in=90] (b5);
\end{scope}

\begin{scope}[shift={(0,\e)}]
\coordinate (t1) at (\s,2*\y);
\coordinate (t2) at (2*\s,2*\y);
\coordinate (t3) at (3*\s,2*\y);
\coordinate (t4) at (4*\s,2*\y);
\coordinate (t5) at (5*\s,2*\y);
\coordinate (b1) at (\s,\y);
\coordinate (b2) at (2*\s,\y);
\coordinate (b3) at (3*\s,\y);
\coordinate (b4) at (4*\s,\y);
\coordinate (b5) at (5*\s,\y);

\draw (t1) to[out=-90,in=90] (b1);
\draw (t2) to[out=-90,in=90] (b2);
\draw (t3) to[out=-90,in=90] (b3);
\draw (t4) to[out=-90,in=90] (b4);
\draw (t5) to[out=-90,in=90] (b5);
\end{scope}

\begin{scope}[shift={(0,\e)}]
\coordinate (t1) at (\s,\y);
\coordinate (t2) at (2*\s,\y);
\coordinate (t3) at (3*\s,\y);
\coordinate (t4) at (4*\s,\y);
\coordinate (t5) at (5*\s,\y);
\coordinate (b1) at (\s,0-\e+\d);
\coordinate (b2) at (2*\s,0);
\coordinate (b3) at (3*\s,0);
\coordinate (b4) at (4*\s,0);
\coordinate (b5) at (5*\s,0);

\draw (t1) to[out=-90,in=90] (b1);
\path (\s+0.2,\m+0.4) -- ++(\i,0) node[scale=0.6, midway] {$\scriptscriptstyle(l)$};
\draw (t2) to[out=-90,in=-90] (t5);
\path (3.5*\s,\m+0.4) -- ++(\i-0.2,0) node[scale=0.6, midway] {$\scriptscriptstyle(l)$};
\draw (t3) to[out=-90,in=-90] (t4);
\end{scope}

\fill[white] (\s-\r,\e+\y+\m+\bh) rectangle ++(\r+\s+\r,2*\m);
\draw (\s+0.5*\s,\e+2*\y+\m) to[out=-90,in=90] (\s+0.5*\s,\e+2*\y-\m);
\path (\s+0.5*\s+0.2,\e+2*\y) -- ++(\i,0) node[scale=0.6, midway] {$\scriptscriptstyle(k)$};

\draw[thick,fill=white,rounded corners=2pt] (\s-\r,\e+2*\y+\m) rectangle ++(\bwt,\bht);
\path (\s-\r,\e+2*\y+\m+0.5*\bh) -- ++(\r+0.5*\s,0) node[scale=0.8] {\tiny{\textcolor{gray}{$D_{1}$}}};

\draw[thick,fill=white,rounded corners=2pt] (\s-\r,\e+\y+\m) rectangle ++(\bwb,\bhb);
\path (\s-\r,\e+\y+\m+0.5*\bh) -- ++(\r+\s,0) node[scale=0.8] {\tiny{\textcolor{gray}{$D_{2}$}}};

\draw[thick,rounded corners=5pt] (0,\d) rectangle (\orw,\orh-\d);
\end{tikzpicture}}} %
& \text{if } k \geq l, \\ \\
\vcenter{\hbox{
\begin{tikzpicture}[scale=0.4,baseline=13ex]
\def \l {4}                     

\def \y {2.8}                   
\def \s {1.8}                   
\def \e {0}	                
\def \r {0.4}                   

\def \bh {1.4}                  
\def \bht {\bh}                 
\def \bwt {\r+\r}               
\def \bhb {\bh}                 
\def \bwb {\r+2*\s+\r}          
\def \m {0.5*\y-0.5*\bh}        

\def \orw {5*\s}	        
\def \orh {\l*\y+2*\e}	        

\def \i {0.3}	                
\def \d {0.6}                   

\begin{scope}[shift={(0,\e)}]
\coordinate (t1) at (\s,4*\y);
\coordinate (t2) at (2*\s,4*\y);
\coordinate (t3) at (3*\s,4*\y+\e-\d);
\coordinate (t4) at (4*\s,4*\y+\e-\d);
\coordinate (b1) at (\s,3*\y);
\coordinate (b2) at (2*\s,3*\y);
\coordinate (b3) at (3*\s,3*\y);
\coordinate (b4) at (4*\s,3*\y);

\draw (t3) to[out=-90,in=90] (b3);
\path (3*\s+0.4,3*\y+\m+0.1) -- ++(\i,0) node[scale=0.6, midway] {$\scriptscriptstyle(l-k)$};
\draw (t4) to[out=-90,in=90] (b4);
\draw (b1) to[out=90,in=90] (b2);
\path (1.5*\s,3*\y+\m+0.1) -- ++(\i-0.2,0) node[scale=0.6, midway] {$\scriptscriptstyle(k)$};
\end{scope}

\begin{scope}[shift={(0,\e)}]
\coordinate (t1) at (\s,3*\y);
\coordinate (t2) at (2*\s,3*\y);
\coordinate (t3) at (3*\s,3*\y);
\coordinate (t4) at (4*\s,3*\y);
\coordinate (b1) at (\s,2*\y);
\coordinate (b2) at (2*\s,2*\y);
\coordinate (b3) at (3*\s,2*\y);
\coordinate (b4) at (4*\s,2*\y);

\draw (t1) to[out=-90,in=90] (b1);
\path (\s+0.2,2*\y) -- ++(\i,0) node[scale=0.6, midway] {$\scriptscriptstyle(k)$};
\draw (t2) to[out=-90,in=90] (b2);
\draw (t3) to[out=-90,in=90] (b3);
\draw (t4) to[out=-90,in=90] (b4);
\end{scope}

\begin{scope}[shift={(0,\e)}]
\coordinate (t1) at (\s,2*\y);
\coordinate (t2) at (2*\s,2*\y);
\coordinate (t3) at (3*\s,2*\y);
\coordinate (t4) at (4*\s,2*\y);
\coordinate (b1) at (\s,\y);
\coordinate (b2) at (2*\s,\y+\m);
\coordinate (b3) at (3*\s,\y+\m);
\coordinate (b4) at (4*\s,\y);

\draw (t1) to[out=-90,in=90] (b1);
\draw (t2) to[out=-90,in=90] (b2);
\draw (t3) to[out=-90,in=90] (b3);
\draw (t4) to[out=-90,in=90] (b4);
\draw (2.5*\s,\y+\m) to[out=-90,in=90] (2.5*\s,\y);
\end{scope}

\begin{scope}[shift={(0,\e)}]
\coordinate (t1) at (\s,\y);
\coordinate (t2) at (2.5*\s,\y);
\coordinate (t3) at (4*\s,\y);
\coordinate (b1) at (\s,0-\e+\d);
\coordinate (b2) at (2.5*\s,0);
\coordinate (b3) at (4*\s,0);

\draw (t1) to[out=-90,in=90] (b1);
\path (\s+0.2,2*\m-0.4) -- ++(\i,0) node[scale=0.6, midway] {$\scriptscriptstyle(l)$};
\draw (t2) to[out=-90,in=-90] (t3);
\path (3.25*\s,2*\m-0.4) -- ++(\i-0.2,0) node[scale=0.6, midway] {$\scriptscriptstyle(k)$};
\end{scope}

\draw[thick,fill=white,rounded corners=2pt] (\s-\r-\r,\e+2*\y+\m) rectangle ++(\bwt+2*\r,\bht);
\path (\s-\r-\r,\e+2*\y+\m+0.5*\bh) -- ++(2*\r,0) node[scale=0.8] {\tiny{\textcolor{gray}{$D_{1}$}}};

\draw[thick,fill=white,rounded corners=2pt] (\s-\r-\r,\e+\y+\m) rectangle ++(\bwb+\r,\bhb);
\path (\s-\r-\r,\e+\y+\m+0.5*\bh) -- ++(\r+\r+\s,0) node[scale=0.8] {\tiny{\textcolor{gray}{$D_{2}$}}};

\draw[thick,rounded corners=5pt] (0,\d) rectangle (\orw,\orh-\d);
\end{tikzpicture}}} %
& \text{if } k \leq l,
\end{array}
\right.
\;\;
\rop^{k}_{k+l,l} = %
\left\{
\begin{array}{cl}
\vcenter{\hbox{
\begin{tikzpicture}[scale=0.4,baseline=13ex]
\def \l {4}                    

\def \y {2.8}                  
\def \s {1.8}                  
\def \e {0}                    
\def \r {0.4}                  

\def \bh {1.4}                 
\def \bht {\bh}                
\def \bwt {\r+\r}              
\def \bhb {\bh}                
\def \bwb {\r+2*\s+\r}         
\def \m {0.5*\y-0.5*\bh}       

\def \orw {5*\s}               
\def \orh {\l*\y+2*\e}         

\def \i {0.3}                  
\def \d {0.6}                  

\begin{scope}[shift={(0,\e)}]
\coordinate (t1) at (\s,4*\y-\d);
\coordinate (t2) at (2.5*\s,4*\y);
\coordinate (t3) at (4*\s,4*\y);
\coordinate (b1) at (\s,3*\y);
\coordinate (b2) at (2.5*\s,3*\y);
\coordinate (b3) at (4*\s,3*\y);

\draw (b1) to[out=90,in=-90] (t1);
\path (\s+0.2,4*\y-0.7*\m) -- ++(\i,0) node[scale=0.6, midway] {$\scriptscriptstyle(k)$};
\draw (b2) to[out=90,in=90] (b3);
\path (3.25*\s,4*\y-0.7*\m) -- ++(\i-0.2,0) node[scale=0.6, midway] {$\scriptscriptstyle(l)$};
\end{scope}

\begin{scope}[shift={(0,\e)}]
\coordinate (t1) at (\s,3*\y);
\coordinate (t2) at (2*\s,3*\y-\m);
\coordinate (t3) at (3*\s,3*\y-\m);
\coordinate (t4) at (4*\s,3*\y);
\coordinate (b1) at (\s,2*\y);
\coordinate (b2) at (2*\s,2*\y);
\coordinate (b3) at (3*\s,2*\y);
\coordinate (b4) at (4*\s,2*\y);

\draw (t1) to[out=-90,in=90] (b1);
\draw (t2) to[out=-90,in=90] (b2);
\draw (t3) to[out=-90,in=90] (b3);
\draw (t4) to[out=-90,in=90] (b4);
\draw (2.5*\s,3*\y) to[out=-90,in=90] (2.5*\s,3*\y-\m);
\end{scope}

\begin{scope}[shift={(0,\e)}]
\coordinate (t1) at (\s,2*\y);
\coordinate (t2) at (2*\s,2*\y);
\coordinate (t3) at (3*\s,2*\y);
\coordinate (t4) at (4*\s,2*\y);
\coordinate (b1) at (\s,\y);
\coordinate (b2) at (2*\s,\y);
\coordinate (b3) at (3*\s,\y);
\coordinate (b4) at (4*\s,\y);

\draw (t1) to[out=-90,in=90] (b1);
\path (\s+0.2,2*\y) -- ++(\i,0) node[scale=0.6, midway] {$\scriptscriptstyle(l)$};
\draw (t2) to[out=-90,in=90] (b2);
\draw (t3) to[out=-90,in=90] (b3);
\draw (t4) to[out=-90,in=90] (b4);
\end{scope}

\begin{scope}[shift={(0,\e)}]
\coordinate (t1) at (\s,\y);
\coordinate (t2) at (2*\s,\y);
\coordinate (t3) at (3*\s,\y);
\coordinate (t4) at (4*\s,\y);
\coordinate (b1) at (\s,0);
\coordinate (b2) at (2*\s,0);
\coordinate (b3) at (3*\s,0+\d);
\coordinate (b4) at (4*\s,0+\d);

\draw (t3) to[out=-90,in=90] (b3);
\path (3*\s+0.4,\y-0.8) -- ++(\i,0) node[scale=0.6, midway] {$\scriptscriptstyle(k-l)$};
\draw (t4) to[out=-90,in=90] (b4);
\draw (t1) to[out=-90,in=-90] (t2);
\path (1.5*\s,\y-0.8) -- ++(\i-0.2,0) node[scale=0.6, midway] {$\scriptscriptstyle(l)$};
\end{scope}

\draw[thick,fill=white,rounded corners=2pt] (\s-\r-\r,\e+2*\y+\m) rectangle ++(\bwb+\r,\bhb);
\path (\s-\r-\r,\e+2*\y+\m+0.5*\bh) -- ++(\r+\r+\s,0) node[scale=0.8] {\tiny{\textcolor{gray}{$D_{1}$}}};

\draw[thick,fill=white,rounded corners=2pt] (\s-\r-\r,\e+\y+\m) rectangle ++(\bwt+2*\r,\bht);
\path (\s-\r-\r,\e+\y+\m+0.5*\bh) -- ++(2*\r,0) node[scale=0.8] {\tiny{\textcolor{gray}{$D_{2}$}}};

\draw[thick,rounded corners=5pt] (0,\d) rectangle (\orw,\orh-\d);
\end{tikzpicture}}} %
& \text{if } k \geq l, \\ \\
\vcenter{\hbox{
\begin{tikzpicture}[scale=0.4,baseline=13ex]
\def \l {4}                    

\def \y {2.8}                  
\def \s {1.5}                  
\def \e {0}                    
\def \r {0.4}                  

\def \bh {1.4}                 
\def \bht {\bh}                
\def \bwt {\r+\s+\r}           
\def \bhb {\bh}                
\def \bwb {\r+2*\s+\r}         
\def \m {0.5*\y-0.5*\bh}       

\def \orw {6*\s}               
\def \orh {\l*\y+2*\e}         

\def \i {0.3}                  
\def \d {0.6}                  

\begin{scope}[shift={(0,\e)}]
\coordinate (t1) at (\s,4*\y-\d);
\coordinate (t2) at (2*\s,4*\y);
\coordinate (t3) at (3*\s,4*\y);
\coordinate (t4) at (4*\s,4*\y);
\coordinate (t5) at (5*\s,4*\y);
\coordinate (b1) at (\s,3*\y);
\coordinate (b2) at (2*\s,3*\y);
\coordinate (b3) at (3*\s,3*\y);
\coordinate (b4) at (4*\s,3*\y);
\coordinate (b5) at (5*\s,3*\y);

\draw (b1) to[out=90,in=-90] (t1);
\path (\s+0.2,3*\y+\m+0.9) -- ++(\i,0) node[scale=0.6, midway] {$\scriptscriptstyle(k)$};
\draw (b2) to[out=90,in=90] (b5);
\path (3.5*\s,3*\y+\m+0.9) -- ++(\i-0.2,0) node[scale=0.6, midway] {$\scriptscriptstyle(k)$};
\draw (b3) to[out=90,in=90] (b4);
\end{scope}

\begin{scope}[shift={(0,\e)}]
\coordinate (t1) at (\s,3*\y);
\coordinate (t2) at (2*\s,3*\y);
\coordinate (t3) at (3*\s,3*\y);
\coordinate (t4) at (4*\s,3*\y);
\coordinate (t5) at (5*\s,3*\y);
\coordinate (b1) at (\s,2*\y);
\coordinate (b2) at (2*\s,2*\y);
\coordinate (b3) at (3*\s,2*\y);
\coordinate (b4) at (4*\s,2*\y);
\coordinate (b5) at (5*\s,2*\y);

\draw (t1) to[out=-90,in=90] (b1);
\draw (t2) to[out=-90,in=90] (b2);
\draw (t3) to[out=-90,in=90] (b3);
\draw (t4) to[out=-90,in=90] (b4);
\draw (t5) to[out=-90,in=90] (b5);
\end{scope}

\begin{scope}[shift={(0,\e)}]
\coordinate (t1) at (\s,2*\y);
\coordinate (t2) at (2*\s,2*\y);
\coordinate (t3) at (3*\s,2*\y);
\coordinate (t4) at (4*\s,2*\y);
\coordinate (t5) at (5*\s,2*\y);
\coordinate (b1) at (\s,\y);
\coordinate (b2) at (2*\s,\y);
\coordinate (b3) at (3*\s,\y);
\coordinate (b4) at (4*\s,\y);
\coordinate (b5) at (5*\s,\y);

\draw (t1) to[out=-90,in=90] (b1);
\draw (t2) to[out=-90,in=90] (b2);
\draw (t3) to[out=-90,in=90] (b3);
\draw (t4) to[out=-90,in=90] (b4);
\draw (t5) to[out=-90,in=90] (b5);
\end{scope}

\begin{scope}[shift={(0,\e)}]
\coordinate (t1) at (\s,\y);
\coordinate (t2) at (2*\s,\y);
\coordinate (t3) at (3*\s,\y);
\coordinate (t4) at (4*\s,\y);
\coordinate (t5) at (5*\s,\y);
\coordinate (b1) at (\s,0);
\coordinate (b2) at (2*\s,0);
\coordinate (b3) at (3*\s,0);
\coordinate (b4) at (4*\s,0);
\coordinate (b5) at (5*\s,0+\d);

\draw (t5) to[out=-90,in=90] (b5);
\draw (t1) to[out=-90,in=-90] (t4);
\path (2.5*\s,0.5*\y-0.2) -- ++(\i-0.2,0) node[scale=0.6, midway] {$\scriptscriptstyle(l-k)$};
\draw (t2) to[out=-90,in=-90] (t3);
\path (2.5*\s,\y-0.1) -- ++(\i-0.2,0) node[scale=0.6, midway] {$\scriptscriptstyle(k)$};
\end{scope}

\fill[white] (\s-\r,\e+2*\y-0.8) rectangle ++(\r+\s+\r,2*\m);
\draw (\s+0.5*\s,\e+3*\y-\m) to[out=-90,in=90] (\s+0.5*\s,\e+1.5*\y+\m);
\path (\s+0.5*\s+0.2,2*\y) -- ++(\i,0) node[scale=0.6, midway] {$\scriptscriptstyle(l)$};

\draw[thick,fill=white,rounded corners=2pt] (\s-\r,\e+2*\y+\m) rectangle ++(\bwb,\bhb);
\path (\s-\r,\e+2*\y+\m+0.5*\bh) -- ++(\r+\s,0) node[scale=0.8] {\tiny{\textcolor{gray}{$D_{1}$}}};

\draw[thick,fill=white,rounded corners=2pt] (\s-\r,\e+\y+\m) rectangle ++(\bwt,\bht);
\path (\s-\r,\e+\y+\m+0.5*\bh) -- ++(\r+0.5*\s,0) node[scale=0.8] {\tiny{\textcolor{gray}{$D_{2}$}}};

\draw[thick,rounded corners=5pt] (0,\d) rectangle (\orw,\orh-\d);
\end{tikzpicture}}} %
& \text{if } k \leq l.
\end{array}
\right.
\end{equation*}
Moreover, it hold
\begin{equation}\tag{\lop 1}\label{item:tangle_si1}
E^{+}_{k}\circ M^{k+l}\circ_{1} H_{l,k} = M^{l}\circ_{2} \lop^{l}_{k,k+l};
\end{equation}
\begin{equation}\tag{\lop 2}\label{item:tangle_si2} 
\lop^{k+l}_{n,n+k+l}\circ_{2} H_{n+k,l} = H_{k,l}\circ_{1} \lop^{k}_{n,n+k};
\end{equation}
\begin{equation}\tag{\rop 1}\label{item:tangle_di1}
E^{+}_{k+l}\circ M^{k+l}\circ_{1} H^{\dagger}_{k,l} = E^{+}_{k}\circ M^{k}\circ_{2} (12)\rop^{k}_{k+l,l};
\end{equation}
\begin{equation}\tag{\rop 2}\label{item:tangle_di2}
\rop^{n+k}_{n+k+l,l}\circ_{1} H_{n,k+l} = H_{n,k}\circ_{2} \rop^{k}_{k+l,l};
\end{equation}
and
\begin{equation}\tag{J}\label{eq:unicity_J}
\lop^{k}_{k,2k}\circ_{2}\uu^{2k} = I^{k}_{k} = \rop^{k}_{2k,k}\circ_{1}\uu^{2k},
\end{equation}
for any $n,k,l\in\N$.
\end{lem}
\begin{proof}
It follows from a straightforward graphical calculus verification.
\end{proof}

\begin{defi}
Given a subfactor planar algebra $\P$ and $k,l\in\N$, consider $Z^{\P}_{A(k,l)}: \C \to \P_{k+l}$, the linear map associated with the tangle $A(k,l)$, then $a(k,l) := Z^{\P}_{A(k,l)}(1)$ yields an element of $\P_{k+l}$. Notice that additionally we have $a(k,l)^{*} = a(l,k)$, for any $k,l\in\N$.
\end{defi}

\begin{thm}\label{thm:planar_isometries}
Given a subfactor planar algebra $\P$ of modulus $\delta$, there exist isometric embeddings
\[
\iota^{\P}_{k,l}:\P_{k}\otimes\P_{l}\to \P_{k+l}
\]
for each $k,l\in\N$ such that the following conditions hold for any $n,k,l \in \N$:
\begin{enumerate}[label=\textup{(I\arabic*)}]
\item\label{cond:I1} we have
\begin{equation*}
\iota^{\P}_{n+k,l}(\iota^{\P}_{n,k}\otimes\id_{\P_{l}}) = \iota^{\P}_{n,k+l}(\id_{\P_{n}}\otimes\iota^{\P}_{k,l});
\end{equation*}

\item\label{cond:I2} for any $y\in\P_{l}$, we have
\begin{equation*}
\iota^{\P}_{n,k}(\id_{\P_{n}} \otimes (\rop^{k,l}_{y})^{*}) = (\rop^{n+k,l}_{y})^{*}\iota^{\P}_{n,k+l},
\end{equation*}
where $\rop^{k,l}_{y}: \P_{k} \to \P_{k+l}$ denotes the linear map given by $x \mapsto \iota^{\P}_{k,l}(x \otimes y)$.

\item\label{cond:I2'} for any $x\in\P_{n}$, we have
\begin{equation*}
\iota^{\P}_{k,l}((\lop^{n,k}_{x})^{*} \otimes \id_{\P_{l}}) = (\lop^{n,k+l}_{x})^{*}\iota^{\P}_{n+k,l},
\end{equation*}
where $\lop^{n,k}_{x}: \P_{k} \to \P_{n+k}$ denotes the linear map given by $y \in \mapsto \iota^{\P}_{n,k}(x \otimes y)$;

\end{enumerate}
\end{thm}
\begin{proof}
Given a planar algebra $\P$, consider the linear maps
\[
\begin{array}{lccc}
\iota^{\P}_{k,l}: & \P_{k} \otimes \P_{l} & \to & \P_{k+l} \\
& x \otimes y & \mapsto & \iota^{k+l}_{k}(x)a(k,l)\iota^{k+l}_{l}(y)
\end{array}
\]
for all $k,l\in\N$. In other words, each $\iota^{\P}_{k,l}$ is given by the linear map associated with the $(k+l)$-tangle $H_{k,l}$, given in \eqref{eq:tangle_H}, through the definition of an algebra over the (coloured) planar operad. By Lemma~\ref{lem:isometry_H}, we have
\begin{align*}
\langle \iota_{k,l}(x' \otimes y') | \iota_{k,l}(x \otimes y) \rangle_{\P_{k+l}}1^{+} 
& = \delta^{-(k+l)}Z^{\P}_{E^{+}_{k+l}\circ M^{k+l}\circ (H_{l,k},H_{k,l})}(y^{*} \otimes x^{*} \otimes x' \otimes y') \\
& = \delta^{-(k+l)}Z^{\P}_{\sigma(E^{+}_{k+l}\circ M^{k+l}\circ (H_{l,k},H_{k,l}))}(y^{*} \otimes y' \otimes x^{*} \otimes x') \\
& = \delta^{-(k+l)}Z^{\P}_{M^{+}\circ (E^{+}_{l}\circ M^{l},E^{+}_{k}\circ M^{k})}(y^{*} \otimes y' \otimes x^{*} \otimes x') \\
& = \delta^{-(k+l)}Z^{\P}_{E^{+}_{l}}(y^{*}y')Z^{\P}_{E^{+}_{k}}(x^{*}x') \\
& = \langle x'|x \rangle_{\P_{k}} \langle y'|y \rangle_{\P_{l}}1^{+},
\end{align*}
for any $x,x'\in\P_{n}$, $y,y'\in\P_{k}$, where $\sigma = (2,3,4)\in S_{4}$. The last equality says that $\iota^{\P}_{k,l}$ yields a isometric embedding for any $k,l\in\N$.

\begin{enumerate}[label=\textup{(I\arabic*)}]

\item By Lemma~\ref{lem:associative_H}, we have
\begin{align*}
\iota^{\P}_{n+k,l}(\iota^{\P}_{n,k}\otimes\id_{\P_{l}})(x \otimes y \otimes z) 
& = Z^{\P}_{H_{n+k,l}\circ_{1} H_{n,k}}(x \otimes y \otimes z) \\
& = Z^{\P}_{H_{n,k+l}\circ_{2} H_{k,l}}(x \otimes y \otimes z) \\
& = \iota_{n,k+l}(\id_{\P_{n}}\otimes\iota^{\P}_{k,l})(x \otimes y \otimes z),
\end{align*}
for any $x\in\P_{n}$, $y\in\P_{k}$ and $z\in\P_{l}$.

\item We claim that for each $k,l\in\N$ and $y\in\P_{l}$, we have
\[
(\rop^{k,l}_{y})^{*}(z) = \delta^{-l}Z^{\P}_{\rop^{k}_{k+l,l}}(z \otimes y^{*}), \qquad \text{for all $z\in\P_{k+l}$}.
\]
Indeed, fix $z\in\P_{n+k}$, then by equality~\eqref{item:tangle_di1} of Lemma~\ref{lem:adjoint_iota_tangles}, we have
\begin{align*}
\langle \delta^{-l}Z^{\P}_{\rop^{k}_{k+l,l}}(z \otimes y^{*}) | x \rangle_{\P_{k}}1^{+} & = \delta^{-(k+l)}Z^{\P}_{E^{+}_{k}}(x^{*}Z^{\P}_{(1,2)\rop^{k}_{k+l,l}}(y^{*} \otimes z)) \\
& = \delta^{-(k+l)}Z^{\P}_{E^{+}_{k}\circ M^{k}\circ (I^{k}_{k},(12)\rop^{k}_{k+l,l})}(x^{*} \otimes y^{*} \otimes z) \\
& = \delta^{-(k+l)}Z^{\P}_{E^{+}_{k+l}\circ M^{k+l}\circ (H^{*}_{k,l},I^{k+l}_{k+l})}(x^{*} \otimes y^{*} \otimes z) \\
& = \delta^{-(k+l)}Z^{\P}_{E^{+}_{k+l}}(Z^{\P}_{H^{*}_{k,l}}(x^{*} \otimes y^{*})z) \\
& = \delta^{-(k+l)}Z^{\P}_{E^{+}_{k+l}}(\iota^{\P}_{k,l}(x \otimes y)^{*}z) \\
& = \langle z | \rop^{k,l}_{y}(x) \rangle_{\P_{k+l}}1^{+},
\end{align*}
for all $y\in \P_{k}$. By non-degeneracy of the inner product, we obtain the result.

Now, fix $x\in\P_{n}$ and $z\in\P_{k+l}$. By equality~\eqref{item:tangle_di2} of Lemma~\ref{lem:adjoint_iota_tangles}, we have
\begin{align*}
(\rop^{n+k,l}_{y})^{*}\iota^{\P}_{n,k+l}(x \otimes z) & = \delta^{-l}Z^{\P}_{\rop^{n+k}_{n+k+l,l}}(\iota^{\P}_{n,k+l}(x \otimes z) \otimes y^{*}) \\
& = \delta^{-l}Z^{\P}_{\rop^{n+k}_{n+k+l,l}\circ (H_{n,k+l},I^{l}_{l})}(x \otimes z \otimes y^{*}) \\
& = \delta^{-l}Z^{\P}_{H_{n,k}\circ (I^{n}_{n},\rop^{k}_{k+l,l})}(x \otimes z \otimes y^{*}) \\
& = \delta^{-l}\iota^{\P}_{n,k}(x \otimes Z^{\P}_{\rop^{k}_{k+l,l}}(z \otimes y^{*})) \\
& = \iota^{\P}_{n,k}(x \otimes (\rop^{k,l}_{y})^{*}(z)).
\end{align*}

\item First, we claim that for each $k,l\in\N$ and $x\in\P_{k}$, we have
\[
(\lop^{k,l}_{x})^{*}(z) = \delta^{-k}Z^{\P}_{\lop^{l}_{k,k+l}}(x^{*} \otimes z), \qquad \text{for all $z\in\P_{k+l}$}.
\]
Using similar arguments as before, the claim and the statement follow directly from equalities~\eqref{item:tangle_si1} and \eqref{item:tangle_si2} of Lemma~\ref{lem:adjoint_iota_tangles}. 


\end{enumerate}
\end{proof}

\subsection{Ergodic actions arising from a subfactor planar algebra}

The next tangles will play also an important rol in order to construct weak unitary tensor functors from subfactor planar algebras.

\begin{defi}\label{def:tangles_U_V}
Consider the $(k+2+l)$-tangle $U_{k,l}$ with one internal box of color $(k+l)$ and the $(k+l)$-tangle $V_{k,l}$ with one internal box of color $(k+2+l)$ given by
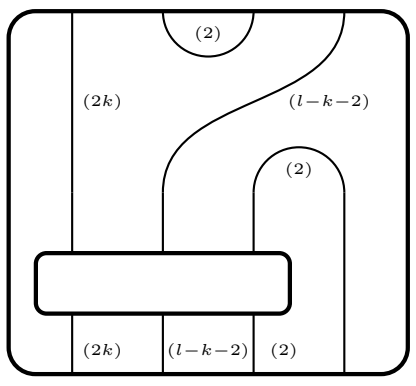
\footnotesize
\begin{equation*}
U_{k,l} = %
\left\{
\begin{array}{cl}
\vcenter{\hbox{
\begin{tikzpicture}[PAdefn:partition]
\def \rw {3}	
\def \rh {2}	
\def \s {\rw/3}	
\def \b {\rh/3} 
\def \p {\s/3}	
\def \e {0.4}	
\def \i {0.3}	
\def \l {0.3}	
\def \h {0.3}	
\def \ch {\rh/4}
\def \n {2}      
\def \t {\rh/6}
\def \bh {2*\t}      
\def \bw {\e+2*\s+\e}      

\def \orw {\rw+2*\l+2*\e}	
\def \orh {\n*\rh}	

\begin{scope}[shift={(\l+\e,0)}]
\coordinate (t1) at (0,\rh+\rh);
\coordinate (t2) at (\s,\rh+\rh);
\coordinate (t3) at (2*\s,\rh+\rh);
\coordinate (t4) at (\rw,\rh+\rh);
\coordinate (b1) at (0,\rh);
\coordinate (b2) at (\s,\rh);
\coordinate (b3) at (2*\s,\rh);
\coordinate (b4) at (\rw,\rh);

\draw (t1) to[out=-90,in=90] (b1);
\path (0,\rh+\rh/2) -- ++(2*\p,0) node[scale=0.6, midway] {$\scriptscriptstyle(2k)$};
\draw (t4) to[out=-90,in=90] (b2);
\path (2*\s+2*\p,\rh+\rh/2) -- ++(\p,0) node[scale=0.6, midway] {$\scriptscriptstyle(l-k-2)$};
\draw (t2) to[out=-90,in=180] ++(\s/2,-\ch) to[out=0,in=-90] (t3);
\path (\s+\p,\rh+7*\rh/8) -- ++(\p,0) node[scale=0.6, midway] {$\scriptscriptstyle(2)$};
\draw (b3) to[out=90,in=180] ++(\s/2,\ch) to[out=0,in=90] (b4);
\path (2*\s+\p,9*\rh/8) -- ++(\p,0) node[scale=0.6, midway] {$\scriptscriptstyle(2)$};
\end{scope}

\begin{scope}[shift={(\l+\e,0)}]
\coordinate (t1) at (0,\rh);
\coordinate (t2) at (\s,\rh);
\coordinate (t3) at (2*\s,\rh);
\coordinate (t4) at (\rw,\rh);
\coordinate (b1) at (0,0);
\coordinate (b2) at (\s,0);
\coordinate (b3) at (2*\s,0);
\coordinate (b4) at (\rw,0);

\draw (t1) -- (b1);
\path (0,\rh/8) -- ++(2*\p,0) node[scale=0.6, midway] {$\scriptscriptstyle(2k)$};
\draw (t2) -- (b2);
\path (\s+0.25,\rh/8) -- ++(\i+0.2,0) node[scale=0.6, midway] {$\scriptscriptstyle(l-k-2)$};
\draw (t3) -- (b3);
\path (2*\s,\rh/8) -- ++(2*\p,0) node[scale=0.6, midway] {$\scriptscriptstyle(2)$};
\draw (t4) -- (b4);

\draw[thick,fill=white,rounded corners=2pt] (-\e,2*\t) rectangle ++(\bw,\bh);
\end{scope}

\draw[thick,rounded corners=5pt] (0,0) rectangle (\orw,\orh);
\end{tikzpicture}}} %
& \text{if } k+2 \leq l, \\ & \\
\vcenter
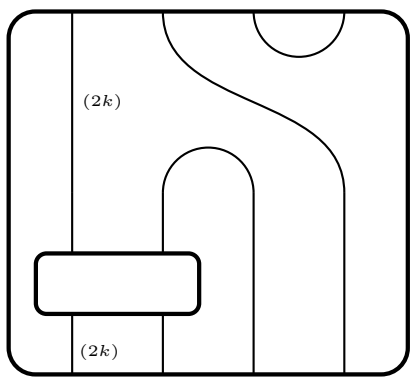
{\hbox{
\begin{tikzpicture}[PAdefn:partition]
\def \rw {3}	
\def \rh {2}	
\def \s {\rw/3}	
\def \b {\rh/3} 
\def \p {\s/3}	
\def \e {0.4}	
\def \i {0.3}	
\def \l {0.3}	
\def \h {0.3}	
\def \ch {\rh/4}
\def \n {2}      
\def \t {\rh/6}
\def \bh {2*\t}      
\def \bw {\e+\s+\e}      

\def \orw {\rw+2*\l+2*\e}	
\def \orh {\n*\rh}	

\begin{scope}[shift={(\l+\e,0)}]
\coordinate (t1) at (0,\rh+\rh);
\coordinate (t2) at (\s,\rh+\rh);
\coordinate (t3) at (2*\s,\rh+\rh);
\coordinate (t4) at (\rw,\rh+\rh);
\coordinate (b1) at (0,\rh);
\coordinate (b2) at (\s,\rh);
\coordinate (b3) at (2*\s,\rh);
\coordinate (b4) at (\rw,\rh);

\draw (t1) to[out=-90,in=90] (b1);
\path (0,\rh+\rh/2) -- ++(2*\p,0) node[scale=0.6, midway] {$\scriptscriptstyle(2k)$};
\draw (t2) to[out=-90,in=90] (b4);
\draw (b2) to[out=90,in=180] ++(\s/2,\ch) to[out=0,in=90] (b3);
\draw (t3) to[out=-90,in=180] ++(\s/2,-\ch) to[out=0,in=-90] (t4);
\end{scope}

\begin{scope}[shift={(\l+\e,0)}]
\coordinate (t1) at (0,\rh);
\coordinate (t2) at (\s,\rh);
\coordinate (t3) at (2*\s,\rh);
\coordinate (t4) at (\rw,\rh);
\coordinate (b1) at (0,0);
\coordinate (b2) at (\s,0);
\coordinate (b3) at (2*\s,0);
\coordinate (b4) at (\rw,0);

\draw (t1) -- (b1);
\path (0+\i/2,\rh/8) -- ++(\i,0) node[scale=0.6, midway] {$\scriptscriptstyle(2k)$};
\draw (t2) -- (b2);
\draw (t3) -- (b3);
\draw (t4) -- (b4);

\draw[thick,fill=white,rounded corners=2pt] (-\e,2*\t) rectangle ++(\bw,\bh);
\end{scope}

\draw[thick,rounded corners=5pt] (0,0) rectangle (\orw,\orh);
\end{tikzpicture}}} %
& \text{if } k+1 = l, \\ & \\
I^{k+2+l}_{k+1+l}\circ I^{k+1+l}_{k+l} & \text{if } k = l, \\ & \\
\vcenter
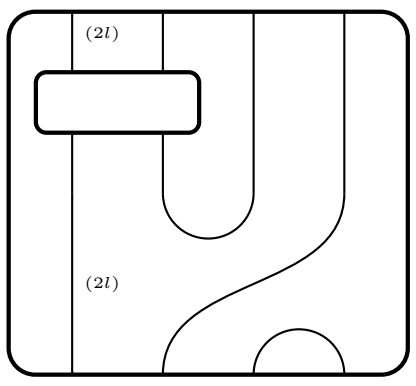
{\hbox{
\begin{tikzpicture}[PAdefn:partition]
\def \rw {3}	
\def \rh {2}	
\def \s {\rw/3}	
\def \b {\rh/3} 
\def \p {\s/3}	
\def \e {0.4}	
\def \i {0.3}	
\def \l {0.3}	
\def \h {0.3}	
\def \ch {\rh/4}
\def \n {2}      
\def \t {\rh/6}
\def \bh {2*\t}      
\def \bw {\e+\s+\e}      

\def \orw {\rw+2*\l+2*\e}	
\def \orh {\n*\rh}	

\begin{scope}[shift={(\l+\e,0)}]
\coordinate (t1) at (0,\rh+\rh);
\coordinate (t2) at (\s,\rh+\rh);
\coordinate (t3) at (2*\s,\rh+\rh);
\coordinate (t4) at (\rw,\rh+\rh);
\coordinate (b1) at (0,\rh);
\coordinate (b2) at (\s,\rh);
\coordinate (b3) at (2*\s,\rh);
\coordinate (b4) at (\rw,\rh);

\draw (t1) -- (b1);
\path (0,\rh+7*\rh/8) -- ++(2*\p,0) node[scale=0.6, midway] {$\scriptscriptstyle(2l)$};
\draw (t2) -- (b2);
\draw (t3) -- (b3);
\draw (t4) -- (b4);

\draw[thick,fill=white,rounded corners=2pt] (-\e,2*\t+\rh) rectangle ++(\bw,\bh);
\end{scope}

\begin{scope}[shift={(\l+\e,0)}]
\coordinate (t1) at (0,\rh);
\coordinate (t2) at (\s,\rh);
\coordinate (t3) at (2*\s,\rh);
\coordinate (t4) at (\rw,\rh);
\coordinate (b1) at (0,0);
\coordinate (b2) at (\s,0);
\coordinate (b3) at (2*\s,0);
\coordinate (b4) at (\rw,0);

\draw (t1) to[out=-90,in=90] (b1);
\path (0,\rh/2) -- ++(2*\p,0) node[scale=0.6, midway] {$\scriptscriptstyle(2l)$};
\draw (t4) to[out=-90,in=90] (b2);
\draw (t2) to[out=-90,in=180] ++(\s/2,-\ch) to[out=0,in=-90] (t3);
\draw (b3) to[out=90,in=180] ++(\s/2,\ch) to[out=0,in=90] (b4);
\end{scope}

\draw[thick,rounded corners=5pt] (0,0) rectangle (\orw,\orh);
\end{tikzpicture}}} %
& \text{if } k = l+1, \\ & \\
\vcenter
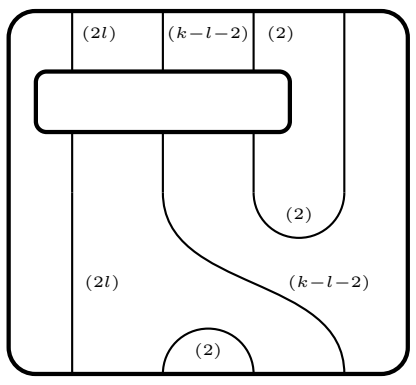
{\hbox{
\begin{tikzpicture}[PAdefn:partition]
\def \rw {3}	
\def \rh {2}	
\def \s {\rw/3}	
\def \b {\rh/3} 
\def \p {\s/3}	
\def \e {0.4}	
\def \i {0.3}	
\def \l {0.3}	
\def \h {0.3}	
\def \ch {\rh/4}
\def \n {2}      
\def \t {\rh/6}
\def \bh {2*\t}      
\def \bw {\e+2*\s+\e}      

\def \orw {\rw+2*\l+2*\e}	
\def \orh {\n*\rh}	

\begin{scope}[shift={(\l+\e,0)}]
\coordinate (t1) at (0,\rh+\rh);
\coordinate (t2) at (\s,\rh+\rh);
\coordinate (t3) at (2*\s,\rh+\rh);
\coordinate (t4) at (\rw,\rh+\rh);
\coordinate (b1) at (0,\rh);
\coordinate (b2) at (\s,\rh);
\coordinate (b3) at (2*\s,\rh);
\coordinate (b4) at (\rw,\rh);

\draw (t1) -- (b1);
\path (\i/2,\rh+7*\rh/8) -- ++(\i,0) node[scale=0.6, midway] {$\scriptscriptstyle(2l)$};
\draw (t2) -- (b2);
\path (\s+0.25,\rh+7*\rh/8) -- ++(\i+0.2,0) node[scale=0.6, midway] {$\scriptscriptstyle(k-l-2)$};
\draw (t3) -- (b3);
\path (2*\s+\i/2,\rh+7*\rh/8) -- ++(\i,0) node[scale=0.6, midway] {$\scriptscriptstyle(2)$};
\draw (t4) -- (b4);
\path (2*\s+\p,7*\rh/8) -- ++(\p,0) node[scale=0.6, midway] {$\scriptscriptstyle(2)$};

\draw[thick,fill=white,rounded corners=2pt] (-\e,2*\t+\rh) rectangle ++(\bw,\bh);
\end{scope}

\begin{scope}[shift={(\l+\e,0)}]
\coordinate (t1) at (0,\rh);
\coordinate (t2) at (\s,\rh);
\coordinate (t3) at (2*\s,\rh);
\coordinate (t4) at (\rw,\rh);
\coordinate (b1) at (0,0);
\coordinate (b2) at (\s,0);
\coordinate (b3) at (2*\s,0);
\coordinate (b4) at (\rw,0);

\draw (t1) to[out=-90,in=90] (b1);
\path (0,\rh/2) -- ++(2*\p,0) node[scale=0.6, midway] {$\scriptscriptstyle(2l)$};
\draw (t2) to[out=-90,in=90] (b4);
\path (2*\s+2*\p,\rh/2) -- ++(\p,0) node[scale=0.6, midway] {$\scriptscriptstyle(k-l-2)$};
\draw (t3) to[out=-90,in=180] ++(\s/2,-\ch) to[out=0,in=-90] (t4);
\draw (b2) to[out=90,in=180] ++(\s/2,\ch) to[out=0,in=90] (b3);
\path (\s+\p,\rh/8) -- ++(\p,0) node[scale=0.6, midway] {$\scriptscriptstyle(2)$};
\end{scope}

\draw[thick,rounded corners=5pt] (0,0) rectangle (\orw,\orh);
\end{tikzpicture}}} %
& \text{if } k \geq l+2, \\
\end{array}
\right.
\;\;
V_{k,l} = %
\left\{
\begin{array}{cl}
\vcenter
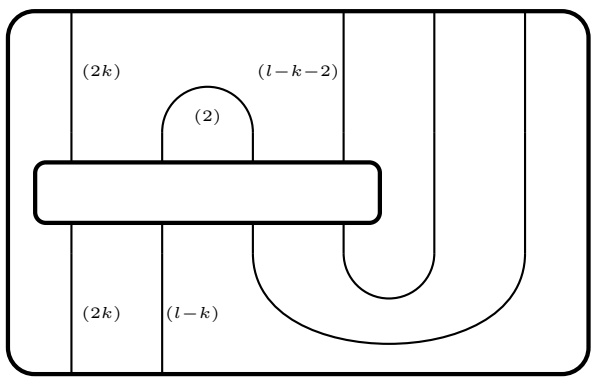
{\hbox{
\begin{tikzpicture}[PAdefn:partition]
\def \rw {5}	
\def \rh {2}	
\def \s {\rw/5}	
\def \b {\rh/3} 
\def \p {\s/3}	
\def \e {0.4}	
\def \i {0.3}	
\def \l {0.3}	
\def \h {2*\rh/3}	
\def \ch {\rh/4}
\def \n {2}      
\def \t {\rh/6}
\def \bh {2*\t}      
\def \bw {\e+3*\s+\e}      

\def \orw {\rw+2*\l+2*\e}	
\def \orh {\n*\rh}	

\begin{scope}[shift={(\l+\e,0)}]
\coordinate (t1) at (0,3*\h);
\coordinate (t2) at (\s,3*\h);
\coordinate (t3) at (2*\s,3*\h);
\coordinate (t4) at (3*\s,3*\h);
\coordinate (t5) at (4*\s,3*\h);
\coordinate (t6) at (\rw,3*\h);
\coordinate (b1) at (0,2*\h);
\coordinate (b2) at (\s,2*\h);
\coordinate (b3) at (2*\s,2*\h);
\coordinate (b4) at (3*\s,2*\h);
\coordinate (b5) at (4*\s,2*\h);
\coordinate (b6) at (\rw,2*\h);

\draw (t1) to[out=-90,in=90] (b1);
\path (0,2*\h+\h/2) -- ++(2*\p,0) node[scale=0.6, midway] {$\scriptscriptstyle(2k)$};
\draw (t4) to[out=-90,in=90] (b4);
\path (3*\s-3*\p,2*\h+\h/2) -- ++(3*\p,0) node[scale=0.6, midway] {$\scriptscriptstyle(l-k-2)$};
\draw (t5) to[out=-90,in=90] (b5);
\draw (t6) to[out=-90,in=90] (b6);
\draw (b2) to[out=90,in=180] ++(\s/2,\ch) to[out=0,in=90] (b3);
\path (\s+\p,2*\h+\h/8) -- ++(\p,0) node[scale=0.6, midway] {$\scriptscriptstyle(2)$};
\end{scope}

\begin{scope}[shift={(\l+\e,0)}]
\coordinate (t1) at (0,2*\h);
\coordinate (t2) at (\s,2*\h);
\coordinate (t3) at (2*\s,2*\h);
\coordinate (t4) at (3*\s,2*\h);
\coordinate (t5) at (4*\s,2*\h);
\coordinate (t6) at (\rw,2*\h);
\coordinate (b1) at (0,\h);
\coordinate (b2) at (\s,\h);
\coordinate (b3) at (2*\s,\h);
\coordinate (b4) at (3*\s,\h);
\coordinate (b5) at (4*\s,\h);
\coordinate (b6) at (\rw,\h);

\draw (t1) to[out=-90,in=90] (b1);
\draw (t2) to[out=-90,in=90] (b2);
\draw (t3) to[out=-90,in=90] (b3);
\draw (t4) to[out=-90,in=90] (b4);
\draw (t5) to[out=-90,in=90] (b5);
\draw (t6) to[out=-90,in=90] (b6);
\end{scope}

\begin{scope}[shift={(\l+\e,0)}]
\coordinate (t1) at (0,\h);
\coordinate (t2) at (\s,\h);
\coordinate (t3) at (2*\s,\h);
\coordinate (t4) at (3*\s,\h);
\coordinate (t5) at (4*\s,\h);
\coordinate (t6) at (\rw,\h);
\coordinate (b1) at (0,0);
\coordinate (b2) at (\s,0);
\coordinate (b3) at (2*\s,0);
\coordinate (b4) at (3*\s,0);
\coordinate (b5) at (4*\s,0);
\coordinate (b6) at (\rw,0);

\draw (t1) to[out=-90,in=90] (b1);
\path (0,\h/2) -- ++(2*\p,0) node[scale=0.6, midway] {$\scriptscriptstyle(2k)$};
\draw (t2) to[out=-90,in=90] (b2);
\path (\s,\h/2) -- ++(2*\p,0) node[scale=0.6, midway] {$\scriptscriptstyle(l-k)$};
\draw (t3) to[out=-90,in=180] ++(3*\s/2,-2*\ch) to[out=0,in=-90] (t6);
\draw (t4) to[out=-90,in=180] ++(\s/2,-\ch) to[out=0,in=-90] (t5);
\end{scope}

\draw[thick,fill=white,rounded corners=2pt] (\l,\h+\t) rectangle ++(\bw,\bh);

\draw[thick,rounded corners=5pt] (0,0) rectangle (\orw,\orh);
\end{tikzpicture}}} %
& \text{if } k+2 \leq l, \\ & \\
\vcenter
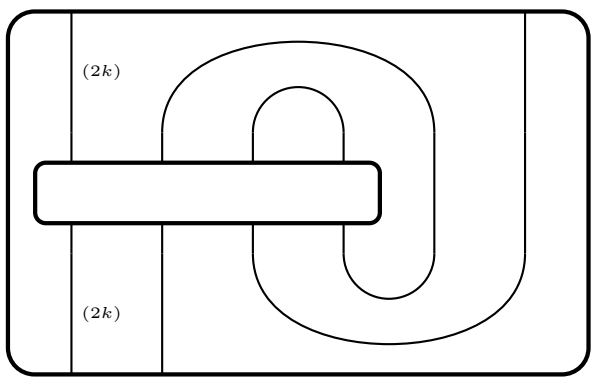
{\hbox{
\begin{tikzpicture}[PAdefn:partition]
\def \rw {5}	
\def \rh {2}	
\def \s {\rw/5}	
\def \b {\rh/3} 
\def \p {\s/3}	
\def \e {0.4}	
\def \i {0.3}	
\def \l {0.3}	
\def \h {2*\rh/3}	
\def \ch {\rh/4}
\def \n {2}      
\def \t {\rh/6}
\def \bh {2*\t}      
\def \bw {\e+3*\s+\e}      

\def \orw {\rw+2*\l+2*\e}	
\def \orh {\n*\rh}	

\begin{scope}[shift={(\l+\e,0)}]
\coordinate (t1) at (0,3*\h);
\coordinate (t2) at (\s,3*\h);
\coordinate (t3) at (2*\s,3*\h);
\coordinate (t4) at (3*\s,3*\h);
\coordinate (t5) at (4*\s,3*\h);
\coordinate (t6) at (\rw,3*\h);
\coordinate (b1) at (0,2*\h);
\coordinate (b2) at (\s,2*\h);
\coordinate (b3) at (2*\s,2*\h);
\coordinate (b4) at (3*\s,2*\h);
\coordinate (b5) at (4*\s,2*\h);
\coordinate (b6) at (\rw,2*\h);

\draw (t1) to[out=-90,in=90] (b1);
\path (0,2*\h+\h/2) -- ++(2*\p,0) node[scale=0.6, midway] {$\scriptscriptstyle(2k)$};
\draw (t6) to[out=-90,in=90] (b6);
\draw (b2) to[out=90,in=180] ++(3*\s/2,2*\ch) to[out=0,in=90] (b5);
\draw (b3) to[out=90,in=180] ++(\s/2,\ch) to[out=0,in=90] (b4);
\end{scope}

\begin{scope}[shift={(\l+\e,0)}]
\coordinate (t1) at (0,2*\h);
\coordinate (t2) at (\s,2*\h);
\coordinate (t3) at (2*\s,2*\h);
\coordinate (t4) at (3*\s,2*\h);
\coordinate (t5) at (4*\s,2*\h);
\coordinate (t6) at (\rw,2*\h);
\coordinate (b1) at (0,\h);
\coordinate (b2) at (\s,\h);
\coordinate (b3) at (2*\s,\h);
\coordinate (b4) at (3*\s,\h);
\coordinate (b5) at (4*\s,\h);
\coordinate (b6) at (\rw,\h);

\draw (t1) to[out=-90,in=90] (b1);
\draw (t2) to[out=-90,in=90] (b2);
\draw (t3) to[out=-90,in=90] (b3);
\draw (t4) to[out=-90,in=90] (b4);
\draw (t5) to[out=-90,in=90] (b5);
\draw (t6) to[out=-90,in=90] (b6);
\end{scope}

\begin{scope}[shift={(\l+\e,0)}]
\coordinate (t1) at (0,\h);
\coordinate (t2) at (\s,\h);
\coordinate (t3) at (2*\s,\h);
\coordinate (t4) at (3*\s,\h);
\coordinate (t5) at (4*\s,\h);
\coordinate (t6) at (\rw,\h);
\coordinate (b1) at (0,0);
\coordinate (b2) at (\s,0);
\coordinate (b3) at (2*\s,0);
\coordinate (b4) at (3*\s,0);
\coordinate (b5) at (4*\s,0);
\coordinate (b6) at (\rw,0);

\draw (t1) to[out=-90,in=90] (b1);
\path (0,\h/2) -- ++(2*\p,0) node[scale=0.6, midway] {$\scriptscriptstyle(2k)$};
\draw (t2) to[out=-90,in=90] (b2);
\draw (t3) to[out=-90,in=180] ++(3*\s/2,-2*\ch) to[out=0,in=-90] (t6);
\draw (t4) to[out=-90,in=180] ++(\s/2,-\ch) to[out=0,in=-90] (t5);
\end{scope}

\draw[thick,fill=white,rounded corners=2pt] (\l,\h+\t) rectangle ++(\bw,\bh);

\draw[thick,rounded corners=5pt] (0,0) rectangle (\orw,\orh);
\end{tikzpicture}}} %
& \text{if } k+1 = l, \\ & \\
E^{k+l}_{k+1+l}\circ E^{k+1+l}_{k+2+l} & \text{if } k = l, \\ & \\
\vcenter
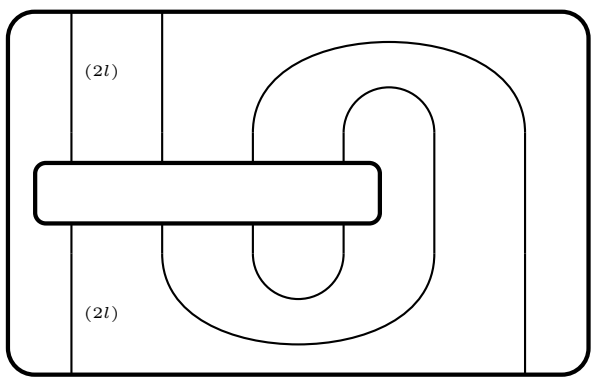
{\hbox{
\begin{tikzpicture}[PAdefn:partition]
\def \rw {5}	
\def \rh {2}	
\def \s {\rw/5}	
\def \b {\rh/3} 
\def \p {\s/3}	
\def \e {0.4}	
\def \l {0.3}	
\def \h {2*\rh/3}	
\def \ch {\rh/4}
\def \n {2}      
\def \t {\rh/6}
\def \bh {2*\t}      
\def \bw {\e+3*\s+\e}      

\def \orw {\rw+2*\l+2*\e}	
\def \orh {\n*\rh}	

\begin{scope}[shift={(\l+\e,0)}]
\coordinate (t1) at (0,3*\h);
\coordinate (t2) at (\s,3*\h);
\coordinate (t3) at (2*\s,3*\h);
\coordinate (t4) at (3*\s,3*\h);
\coordinate (t5) at (4*\s,3*\h);
\coordinate (t6) at (\rw,3*\h);
\coordinate (b1) at (0,2*\h);
\coordinate (b2) at (\s,2*\h);
\coordinate (b3) at (2*\s,2*\h);
\coordinate (b4) at (3*\s,2*\h);
\coordinate (b5) at (4*\s,2*\h);
\coordinate (b6) at (\rw,2*\h);

\draw (t1) to[out=-90,in=90] (b1);
\path (0,2*\h+\h/2) -- ++(2*\p,0) node[scale=0.6, midway] {$\scriptscriptstyle(2l)$};
\draw (t2) to[out=-90,in=90] (b2);
\draw (b3) to[out=90,in=180] ++(3*\s/2,2*\ch) to[out=0,in=90] (b6);
\draw (b4) to[out=90,in=180] ++(\s/2,\ch) to[out=0,in=90] (b5);
\end{scope}

\begin{scope}[shift={(\l+\e,0)}]
\coordinate (t1) at (0,2*\h);
\coordinate (t2) at (\s,2*\h);
\coordinate (t3) at (2*\s,2*\h);
\coordinate (t4) at (3*\s,2*\h);
\coordinate (t5) at (4*\s,2*\h);
\coordinate (t6) at (\rw,2*\h);
\coordinate (b1) at (0,\h);
\coordinate (b2) at (\s,\h);
\coordinate (b3) at (2*\s,\h);
\coordinate (b4) at (3*\s,\h);
\coordinate (b5) at (4*\s,\h);
\coordinate (b6) at (\rw,\h);

\draw (t1) to[out=-90,in=90] (b1);
\draw (t2) to[out=-90,in=90] (b2);
\draw (t3) to[out=-90,in=90] (b3);
\draw (t4) to[out=-90,in=90] (b4);
\draw (t5) to[out=-90,in=90] (b5);
\draw (t6) to[out=-90,in=90] (b6);
\end{scope}

\begin{scope}[shift={(\l+\e,0)}]
\coordinate (t1) at (0,\h);
\coordinate (t2) at (\s,\h);
\coordinate (t3) at (2*\s,\h);
\coordinate (t4) at (3*\s,\h);
\coordinate (t5) at (4*\s,\h);
\coordinate (t6) at (\rw,\h);
\coordinate (b1) at (0,0);
\coordinate (b2) at (\s,0);
\coordinate (b3) at (2*\s,0);
\coordinate (b4) at (3*\s,0);
\coordinate (b5) at (4*\s,0);
\coordinate (b6) at (\rw,0);

\draw (t1) to[out=-90,in=90] (b1);
\path (0,\h/2) -- ++(2*\p,0) node[scale=0.6, midway] {$\scriptscriptstyle(2l)$};
\draw (t6) to[out=-90,in=90] (b6);
\draw (t2) to[out=-90,in=180] ++(3*\s/2,-2*\ch) to[out=0,in=-90] (t5);
\draw (t3) to[out=-90,in=180] ++(\s/2,-\ch) to[out=0,in=-90] (t4);
\end{scope}

\draw[thick,fill=white,rounded corners=2pt] (\l,\h+\t) rectangle ++(\bw,\bh);

\draw[thick,rounded corners=5pt] (0,0) rectangle (\orw,\orh);
\end{tikzpicture}}} %
& \text{if } k = l+1, \\ & \\
\vcenter
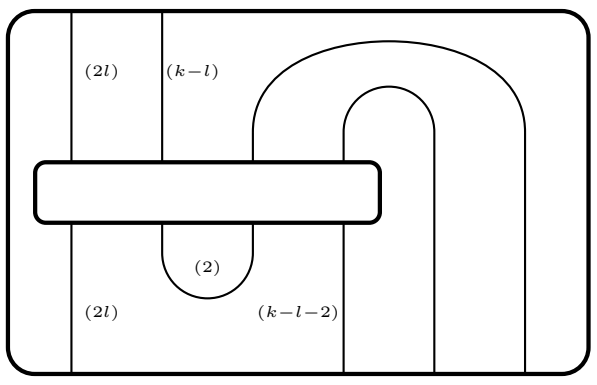
{\hbox{
\begin{tikzpicture}[PAdefn:partition]
\def \rw {5}	
\def \rh {2}	
\def \s {\rw/5}	
\def \b {\rh/3} 
\def \p {\s/3}	
\def \e {0.4}	
\def \l {0.3}	
\def \h {2*\rh/3}	
\def \ch {\rh/4}
\def \n {2}      
\def \t {\rh/6}
\def \bh {2*\t}      
\def \bw {\e+3*\s+\e}      

\def \orw {\rw+2*\l+2*\e}	
\def \orh {\n*\rh}	

\begin{scope}[shift={(\l+\e,0)}]
\coordinate (t1) at (0,3*\h);
\coordinate (t2) at (\s,3*\h);
\coordinate (t3) at (2*\s,3*\h);
\coordinate (t4) at (3*\s,3*\h);
\coordinate (t5) at (4*\s,3*\h);
\coordinate (t6) at (\rw,3*\h);
\coordinate (b1) at (0,2*\h);
\coordinate (b2) at (\s,2*\h);
\coordinate (b3) at (2*\s,2*\h);
\coordinate (b4) at (3*\s,2*\h);
\coordinate (b5) at (4*\s,2*\h);
\coordinate (b6) at (\rw,2*\h);

\draw (t1) to[out=-90,in=90] (b1);
\path (0,2*\h+\h/2) -- ++(2*\p,0) node[scale=0.6, midway] {$\scriptscriptstyle(2l)$};
\draw (t2) to[out=-90,in=90] (b2);
\path (\s,2*\h+\h/2) -- ++(2*\p,0) node[scale=0.6, midway] {$\scriptscriptstyle(k-l)$};
\draw (b3) to[out=90,in=180] ++(3*\s/2,2*\ch) to[out=0,in=90] (b6);
\draw (b4) to[out=90,in=180] ++(\s/2,\ch) to[out=0,in=90] (b5);
\end{scope}

\begin{scope}[shift={(\l+\e,0)}]
\coordinate (t1) at (0,2*\h);
\coordinate (t2) at (\s,2*\h);
\coordinate (t3) at (2*\s,2*\h);
\coordinate (t4) at (3*\s,2*\h);
\coordinate (t5) at (4*\s,2*\h);
\coordinate (t6) at (\rw,2*\h);
\coordinate (b1) at (0,\h);
\coordinate (b2) at (\s,\h);
\coordinate (b3) at (2*\s,\h);
\coordinate (b4) at (3*\s,\h);
\coordinate (b5) at (4*\s,\h);
\coordinate (b6) at (\rw,\h);

\draw (t1) to[out=-90,in=90] (b1);
\draw (t2) to[out=-90,in=90] (b2);
\draw (t3) to[out=-90,in=90] (b3);
\draw (t4) to[out=-90,in=90] (b4);
\draw (t5) to[out=-90,in=90] (b5);
\draw (t6) to[out=-90,in=90] (b6);
\end{scope}

\begin{scope}[shift={(\l+\e,0)}]
\coordinate (t1) at (0,\h);
\coordinate (t2) at (\s,\h);
\coordinate (t3) at (2*\s,\h);
\coordinate (t4) at (3*\s,\h);
\coordinate (t5) at (4*\s,\h);
\coordinate (t6) at (\rw,\h);
\coordinate (b1) at (0,0);
\coordinate (b2) at (\s,0);
\coordinate (b3) at (2*\s,0);
\coordinate (b4) at (3*\s,0);
\coordinate (b5) at (4*\s,0);
\coordinate (b6) at (\rw,0);

\draw (t1) to[out=-90,in=90] (b1);
\path (0,\h/2) -- ++(2*\p,0) node[scale=0.6, midway] {$\scriptscriptstyle(2l)$};
\draw (t4) to[out=-90,in=90] (b4);
\path (3*\s-3*\p,\h/2) -- ++(3*\p,0) node[scale=0.6, midway] {$\scriptscriptstyle(k-l-2)$};
\draw (t5) to[out=-90,in=90] (b5);
\draw (t6) to[out=-90,in=90] (b6);
\draw (t2) to[out=-90,in=180] ++(\s/2,-\ch) to[out=0,in=-90] (t3);
\path (\s+\p,7*\h/8) -- ++(\p,0) node[scale=0.6, midway] {$\scriptscriptstyle(2)$};
\end{scope}

\draw[thick,fill=white,rounded corners=2pt] (\l,\h+\t) rectangle ++(\bw,\bh);

\draw[thick,rounded corners=5pt] (0,0) rectangle (\orw,\orh);
\end{tikzpicture}}} %
& \text{if } k \geq l+2, \\
\end{array}
\right.
\end{equation*}
\normalsize
respectively.
\end{defi}

A continuation, we give some technical properties about the tangles defined above.

\begin{lem}\label{lem:involution_UV}
For any $k,l\in\N$, we have
\[
E^{+}_{k+2+l}\circ M^{k+2+l}\circ_{1} U^{\dagger}_{k,l} = E^{+}_{k+l}\circ M^{k+l}\circ_{2} V_{k,l}.
\]
\end{lem}
\begin{proof}
It follows from a straightforward graphical calculus verification.
\end{proof}

\begin{lem}\label{lem:compatibility_UV}
For any $k,l\in\N$, consider
\[
H_{k,2,l} := H_{k+2,l}\circ_{1} H_{k,2} = H_{k,2+l}\circ_{2} H_{2,l}
\]
then, we have
\begin{equation}\tag{UH}\label{eq:relations_UH}
U_{k,l}\circ H_{k,l} = H_{k,2,l}\circ_{2} U_{0,0};
\end{equation}
\begin{equation}\tag{VH}\label{eq:relations_VH}
V_{k,l}\circ H_{k,2,l} = H_{k,l}\circ_{2} V_{0,0}.
\end{equation}
\end{lem}
\begin{proof}
It follows from a straightforward graphical calculus verification.
\end{proof}

Let $\P$ be a subfactor planar algebra of modulus $\delta$. Our goal now is to define a familly of maps $\varphi^{\P}: NC^{F}_{2}(k,l) \to \B(\P_{k},\P_{l})$ for all $k,l\in\N$, in such way that they are compatible with the isometric embeddings found in Theorem~\ref{thm:planar_isometries}. Since any noncrossing partition in $NC^{F}_{2}$ can be expressed as (compatible) concatenation of basic elements of the form 
\[
|^{\pdot k}, \qquad |^{\pdot k} \pdot r \pdot |^{\pdot l}, \quad \text{and} \quad |^{\pdot k} \pdot r^{*} \pdot |^{\pdot l},
\]
it suffices to define the maps $\varphi^{\P}$ on those basic elements. Define $\varphi^{\P}(|^{\odot k}) := Z^{\P}_{I^{k}_{k}} = \id_{\P_{k}}$ for all $k\in\N$, with the convention $|^{\pdot 0} = \emptyset$ and $I^{0}_{0} = \uu^{0_{+}}$, and
\[
\varphi^{\P}(|^{\pdot k} \pdot r \pdot |^{\pdot l}) := \delta Z^{\P}_{U_{k,l}}, \qquad \varphi^{\P}(|^{\pdot k} \pdot r^{*} \pdot |^{\pdot l}) := \delta^{-1} Z^{\P}_{V_{k,l}},
\]
for any $k,l\in\N$.

\begin{prop}
For any $k,l\in\N$, it holds
\[
\varphi^{\P}(|^{\pdot k} \pdot r \pdot |^{\pdot l})^{*} = \varphi^{\P}(|^{\pdot k} \pdot r^{*} \pdot |^{\pdot l}).
\]
\end{prop}
\begin{proof}
Fix $k,l\in\N$. By Lemma~\ref{lem:involution_UV}, we have
\begin{align*}
\langle \varphi^{\P}(|^{\pdot k} \pdot r^{*} \pdot |^{\pdot l})(y) | x \rangle_{\P_{k+l}}1^{+} & = \delta^{-1}\langle Z^{\P}_{V_{k,l}}(y) | x \rangle_{\P_{k+l}} 1^{+} \\
& = \delta^{-1}\delta^{-(k+l)}Z^{\P}_{E^{+}_{k+l}}(Z^{\P}_{I^{k+l}_{k+l}}(x^{*})Z^{\P}_{V_{k,l}}(y)) \\
& = \delta\delta^{-(k+2+l)}Z^{\P}_{E^{+}_{k+2+l}}(Z^{\P}_{U^{\dagger}_{k,l}}(x^{*})Z^{\P}_{I^{k+2+l}_{k+2+l}}(y)) \\
& = \delta\langle y | Z^{\P}_{U_{k,l}}(x) \rangle_{\P_{k+2+l}}1^{+} \\
& = \langle y | \varphi^{\P}(|^{\pdot k} \pdot r \pdot |^{\pdot l})(x) \rangle_{\P_{k+2+l}}1^{+}
\end{align*}
for any $x\in\P_{k+l}$ and $y\in\P_{k+2+l}$.
\end{proof}

\begin{rem}
By definition $\varphi^{\P}(\emptyset) = Z^{\P}_{\uu^{+}}$, $\varphi^{\P}(r)=\delta Z^{\P}_{\uu^{2}}$ and $\varphi^{\P}(r^{*}) = \delta^{-1} Z^{\P}_{E^{0_{+}}_{2}}$. 
%
%
In general, for any $k\geq 1$, it hold
\[
\varphi^{\P}(r_{(k)}) = \delta^{k}Z^{\P}_{\uu^{2k}} \qquad\text{and}\qquad \varphi^{\P}(r^{*}_{(k)}) = \delta^{-k}Z^{\P}_{E^{0_{+}}_{2k}},
\]
where
\[
r_{(k)} := \prod^{k}_{i=1}(|^{\pdot (k-i)} \pdot r \pdot |^{\pdot (k-i)}).
\]
\end{rem}

\begin{prop}
For any $k,l\in N$, the diagrams
\[
\xymatrix{\P_{k} \otimes \P_{+} \otimes \P_{l}\ar[r]^-{\iota^{\P}_{k,l}}\ar[d]_-{\id_{k} \otimes \varphi^{\P}(r) \otimes \id_{l}} & \P_{k+l}\ar[d]^-{\varphi^{\P}(|^{\pdot k} \pdot r \pdot |^{\pdot l})} \\ \P_{k} \otimes \P_{2} \otimes \P_{l}\ar[r]_-{\iota^{\P}_{k,2,l}} & \P_{k+2+l}}
\]
and
\[
\xymatrix{\P_{k} \otimes \P_{2} \otimes \P_{l}\ar[r]^-{\iota^{\P}_{k,2,l}}\ar[d]_-{\id_{k} \otimes \varphi^{\P}(r^{*}) \otimes \id_{l}} & \P_{k+2+l}\ar[d]^-{\varphi^{\P}(|^{\pdot k} \pdot r^{*} \pdot |^{\pdot l})} \\ \P_{k} \otimes \P_{+} \otimes \P_{l}\ar[r]_-{\iota^{\P}_{k,l}} & \P_{k+l}}
\]
are commutatives.
\end{prop}
\begin{proof}
By Lemma~\ref{lem:compatibility_UV}, we have
\begin{align*}
\varphi^{\P}(|^{\pdot k} \pdot r \pdot |^{\pdot l})\iota^{\P}_{k,l} & = \delta Z^{\P}_{U_{k,l}} Z^{\P}_{H_{k,l}} \\
& = \delta Z^{\P}_{H_{k,2,l}}(Z^{\P}_{I^{k}_{k}} \otimes Z^{\P}_{U_{0,0}} \otimes Z^{\P}_{I^{l}_{l}}) \\
& = \iota^{\P}_{k,2,l}(\varphi^{\P}(|^{\pdot k}) \otimes \varphi^{\P}(r) \otimes \varphi^{\P}(|^{\pdot l}))
\end{align*}
and
\begin{align*}
\varphi^{\P}(|^{\pdot k} \pdot r^{*} \pdot |^{\pdot l})\iota^{\P}_{k,2,l} & = \delta^{-1} Z^{\P}_{V_{k,l}} Z^{\P}_{H_{k,2,l}} \\
& = \delta^{-1} Z^{\P}_{H_{k,l}}(Z^{\P}_{I^{k}_{k}} \otimes Z^{\P}_{V_{0,0}} \otimes Z^{\P}_{I^{l}_{l}}) \\
& = \iota^{\P}_{k,l}(\varphi^{\P}(|^{\pdot k}) \otimes \varphi^{\P}(r^{*}) \otimes \varphi^{\P}(|^{\pdot l})).
\end{align*}
\end{proof}

We summarize all the results above in the next theorem.

\begin{thm}\label{thm:ergodic_planar}
Given a subfactor planar algebra $\P$ of modulus $\delta$ and any $F\in\GL(N,\C)$ satisfying $2\leq N\leq \delta^{2}$, $F\bar{F} = \Id_{N}$ and $\tr(F^{*}F) = \delta^{2}$. There exist maps
\[
\varphi^{\P}: NC^{F}_{2}(k,l) \to \B(\P_{k},\P_{l})
\]
for all $k,l \in \N$ such that for all $k,k',l,l'\in \N$ and for all $p\in NC^{F}_{2}(k,k')$, $q\in NC^{F}_{2}(l,l')$ the following conditions hold:
\begin{enumerate}[label=\textup{(\arabic*)}]
\item the map $p \mapsto \varphi^{\P}(p)$ satisfies
\begin{enumerate}[label=\textup{(1\alph*)}]
\item $\varphi^{\P}(|) = \id_{\P_{1}}$,
\item $\varphi^{\P}(p^{*}) = \varphi^{\P}(p)^{*}$,
\item $\varphi^{\P}(pq) = \varphi^{\P}(p)\varphi^{\P}(q)$ if $k'=l$;
\item $\varphi^{\P}(r) = \delta Z^{\P}_{\uu^{2}}$ with $r\in NC^{F}_{2}(0,2)$ such that $r^{*}r=\delta^{2}\emptyset$;
\end{enumerate}

\item we have
\[
\varphi^{\P}(p \pdot q)\iota^{\P}_{k,l} = \iota^{\P}_{k',l'}(\varphi^{\P}(p) \otimes \varphi^{\P}(q)).
\]
where $\iota^{\P}_{k,l}:\P_{k}\otimes\P_{l}\to \P_{k+l}$ denotes the isometric embedding associated with $\P$.


\end{enumerate}
\end{thm}

\begin{rem}[Pictorical representation of $\varphi^{\P}$]\label{rem:pictorical}
Let $p \in NC^{F}_{2}(k,l)$. Denote by $p^{*}_{(2)}$ the planar diagram obtained by a two-cabling procedure on the partition $p^{*}$. We have
\[
\varphi^{\P}(p) = \delta^{(m^{p}_{r} - m^{p}_{r^{*}})}Z^{\P}_{T^{l}_{k}(p)},
\]
where $m^{p}_{r}$ denotes the number of partitions $r$ appearing in $p$, $m^{p}_{r^{*}}$ denotes the number of partitions $r^{*}$ appearing in $p$ and $T^{l}_{k}(p)$ denotes the $l$-tangle with one internal box of color $k$ given by
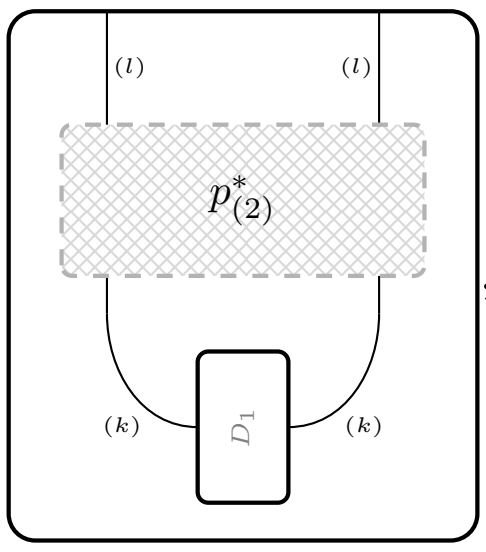
\[
T^{l}_{k}(p) = \vcenter{\hbox{
\begin{tikzpicture}[scale=0.5,baseline=13ex]
\def \lph {0.3}	                     
\def \lpv {0.5}	                     
\def \e {0.2}	                     
\def \l {0.2}	                     
\def \i {0.3}

\def \orw {\l+\e+18*\lph+\e+\l}	     
\def \orh {14*\lpv}	             

\begin{scope}[shift={(\l+\e,0)}]
\coordinate (t1) at (3*\lph,14*\lpv);
\coordinate (t2) at (15*\lph,14*\lpv);
\coordinate (pt1) at (3*\lph,11*\lpv);
\coordinate (pt2) at (15*\lph,11*\lpv);
\coordinate (pb1) at (3*\lph,7*\lpv);
\coordinate (pb2) at (15*\lph,7*\lpv);
\coordinate (b1) at (3*\lph,6*\lpv);
\coordinate (b2) at (15*\lph,6*\lpv);

\draw (t1) -- (pt1);
\path (3*\lph,12.5*\lpv) -- ++(2*\i,0) node[scale=0.8, midway] {$\scriptscriptstyle(l)$};
\draw (t2) -- (pt2);
\path (15*\lph,12.5*\lpv) -- ++(-2*\i,0) node[scale=0.8, midway] {$\scriptscriptstyle(l)$};
\draw (pb1) -- (b1);
\draw (pb2) -- (b2);

\draw[dashed,gray!60,thick,pattern=crosshatch,pattern color=gray!30,rounded corners=2pt] (\lph,7*\lpv) rectangle ++(16*\lph,4*\lpv);
\path (9*\lph,9*\lpv) -- ++(0,0) node[scale=0.8] {$p^{*}_{(2)}$};
\end{scope}

\begin{scope}[shift={(\l+\e,0)}]
\coordinate (t1) at (3*\lph,6*\lpv);
\coordinate (t2) at (15*\lph,6*\lpv);
\coordinate (d1) at (7*\lph,3*\lpv);
\coordinate (d2) at (11*\lph,3*\lpv);

\draw (t1) to[out=-90,in=180] (d1);
\path (3*\lph,3*\lpv) -- ++(\i+0.1,0) node[scale=0.8, midway] {$\scriptscriptstyle(k)$};
\draw (t2) to[out=-90,in=0] (d2);
\path (15*\lph,3*\lpv) -- ++(-\i-0.1,0) node[scale=0.8, midway] {$\scriptscriptstyle(k)$};

\draw[thick,fill=white,rounded corners=2pt] (7*\lph,\lpv) rectangle ++(4*\lph,4*\lpv);
\path (9*\lph,3*\lpv) -- ++(0,0) node[scale=0.8,rotate=90] {\tiny{\textcolor{gray}{$D_{1}$}}};
\end{scope}

\draw[thick,rounded corners=5pt] (0,0) rectangle (\orw,\orh);
\end{tikzpicture}}},
\]
where the marked points are always at the leftmost top point of each box. It can easily check, using graphical calculus, that all the conditions of Theorem~\ref{thm:ergodic_planar} are satified.
\end{rem}

Then, applying Theorem~\ref{thm:tkergodic}, we obtain our main result in this section. This establishes the desired functor from (1) to (2) in Theorem~\ref{thm:intro}. We will see in the next section that the resulting action is of braided commutative Yetter--Drinfeld type, and that the functor is fully faithful.

\begin{thm}\label{thm:functor_planar}
Given a subfactor planar algebra $\P$ of modulus $\delta$ and any $F\in\GL(N,\C)$ satisfying $2\leq N\leq \delta^{2}$, $F\bar{F} = \Id_{N}$ and $\tr(F^{*}F) = \delta^{2}$. There exists a unique (up to natural equivalence) weak unitary tensor functor $\F^{(\P,F)}$ from $\rep(O^{+}_{F})$ to the category of finite-dimensional Hilbert spaces $\hil_{f}$, such that for all index $n,k,l\in\N$
\[
\F^{(\P,F)}(u^{\boxtimes n}) = \P_{n},
\]
\[
\F^{(\P,F)}(\id^{\otimes k}_{u} \otimes R_{F} \otimes \id^{\otimes l}_{u}) = \delta Z^{\P}_{U_{k,l}} \qquad \text{and} \qquad \F^{(\P,F)}(\id^{\otimes k}_{u} \otimes R^{*}_{F} \otimes \id^{\otimes l}_{u}) = \delta^{-1} Z^{\P}_{V_{k,l}},
\]
where $u$ denotes the fundamental representation of $O^{+}_{F}$, $R_{F} = \sum^{N}_{i=1} e_{i} \otimes Fe_{i}$ denotes the fundamental intertwiner of $O^{+}_{F}$ and $U$, $V$ denote the tangles given in Definition~\ref{def:tangles_U_V}.

Moreover, there exists a universal unital C*-algebra $B^{(\P,F)}$ endowed with an ergodic action $\alpha_{(\P,F)}$ of $O^{+}_{F}$ such that $\F^{(\P,F)}$ is naturally equivalent to $\F_{\alpha_{(\P,F)}}$. In particular, there is a unitary isomorphism
\[
\mor_{O^{+}_{F}}(u^{\boxtimes n},B^{(\P,F)}) \cong \bar{\P}_{n},
\]
for all $n\in\N$.
\end{thm}

\begin{rem}\label{rem:definition_J}
Follows from the equality~\eqref{eq:unicity_J} of Lemma~\ref{lem:adjoint_iota_tangles} that, for each $k\in\N$, the anti-linear involutive maps $J_{k},J^{*}_{k}:\F^{(\P,F)}(u^{\boxtimes k}) \to \F^{(\P,F)}(u^{\boxtimes k})$ associated to the functor $\F^{(\P,F)}$ are given by
\[
J_{k}(x) = (\rop^{k,k}_{x})^{*}\F^{(\P,F)}(R_{k})(1) = Z^{\P}_{\rop^{k}_{k,2k}\circ_{2}\uu^{2k}}(x^{*}) = x^{*}
\]
and
\[
J^{*}_{k}(x) = (\lop^{k,k}_{x})^{*}\F^{(\P,F)}(R_{k})(1) = Z^{\P}_{\lop^{k}_{2k,k}\circ_{1}\uu^{2k}}(x^{*}) = x^{*}
\]
for all $x\in\P_{k}$.
\end{rem}

We finish this section studying the behavior of the ergodic actions attached to subfactor planar algebras with respect to morphisms of subfactor planar algebras (see Definition~\ref{def:planar_morphism}). As a corollary of Theorem~\ref{thm:functor_planar}, we obtain the following result.

\begin{prop}\label{prop:functor_planar_morphism}
Given a morphism $\psi:\P^{1}\to\P^{2}$ of subfactor planar algebras of modulus $\delta$, and any $F\in\GL(N,\C)$ satisfying $2\leq N\leq \delta^{2}$, $F\bar{F} = \Id_{N}$ and $\tr(F^{*}F) = \delta^{2}$. There exists a unique unital C*-morphism $f_{\psi}: B^{(\P^{1},F)}\to B^{(\P^{2},F)}$ intertwining the respective ergodic actions of $O^{+}_{F}$. Moreover, $f_{\psi}$ yields a C*-isomorphism if and only if $\psi$ is an isomorphism of subfactor planar algebras.
\end{prop}
\begin{proof}
Denote $\F_{i} = \F^{(\P^{i},F)}$ for $i=1,2$. By definition of morphism of subfactor planar algebras, we have a collection of linear maps $\{\psi_{n}:\P^{1}_{n}\to\P^{2}_{n}\}_{n\in\N}$ verifying
\begin{enumerate}
\item $\P^{1}_{0_{\pm}} \cong \C \cong \P^{2}_{0_{\pm}}$ and $\psi_{0_{\pm}} = \id_{\C}$;
\item $\F_{2}(T)\psi_{k} = \psi_{l}\F_{1}(T)$ for any $T\in\mor_{O^{+}_{F}}(k,l)$. Indeed, for any $k,l\in\N$, it hold
\begin{align*}
\F_{2}(\id_{k} \otimes R_{F} \otimes \id_{l})\psi_{k+l} & = \delta Z^{\P^{2}}_{U_{k,l}}\psi_{k+l} \\
& = \delta\psi_{k+2+l}Z^{\P^{1}}_{U_{k,l}} \\
& = \psi_{k+2+l}\F_{1}(\id_{k} \otimes R_{F} \otimes \id_{l}),
\end{align*}
and
\begin{align*}
\F_{2}(\id_{k} \otimes R^{*}_{F} \otimes \id_{l})\psi_{k+2+l} & = \delta^{-1} Z^{\P^{2}}_{V_{k,l}}\psi_{k+2+l} \\
& = \delta^{-1}\psi_{k+l}Z^{\P^{1}}_{V_{k,l}} \\
& = \psi_{k+l}\F_{1}(\id_{k} \otimes R^{*}_{F} \otimes \id_{l});
\end{align*}

\item for any $k,l\in\N$, it holds
\[
\iota^{\P^{2}}_{k,l}(\psi_{k} \otimes \psi_{l}) = Z^{\P^{2}}_{H_{k,l}}(\psi_{k} \otimes \psi_{l}) = \psi_{k+l}Z^{\P^{1}}_{H_{k,l}} = \psi_{k+l}\iota^{\P^{1}}_{k,l};
\]

\item\label{item:S-D} for any $z\in\P_{k+l}$, it hold
\begin{align*}
\left((\rop^{k,l}_{\psi_{l}(y)})^{*}\circ\psi_{k+l}\right)(z) & = \delta^{-l}Z^{\P^{2}}_{\rop^{k}_{k+l,l}}(\psi_{k+l}(z) \otimes \psi_{l}(y)^{*}) \\
& = \delta^{-l}\psi_{k}(Z^{\P^{2}}_{\rop^{k}_{k+l,l}}(z \otimes y^{*})) \\
& = \left(\psi_{k}(\rop^{k,l}_{y})^{*}\right)(z),
\end{align*}
and
\begin{align*}
\left((\lop^{k,l}_{\psi_{k}(x)})^{*}\psi_{k+l}\right)(z) & = \delta^{-k}Z^{\P^{2}}_{\lop^{l}_{k,k+l}}(\psi_{k}(x)^{*} \otimes \psi_{k+l}(z)) \\
& = \delta^{-k}\psi_{l}(Z^{\P^{2}}_{\lop^{l}_{k,k+l}}(x^{*} \otimes z)) \\
& = \left(\psi_{l}(\lop^{k,l}_{x})^{*}\right)(z).
\end{align*}
\end{enumerate}
Then, by Proposition~\ref{prop:power_transformation}, there is a natural morphism $\Psi$ between the weak unitary tensor functors $\F_{1}$ and $\F_{2}$ such that $\Psi_{u^{\boxtimes n}} = \psi_{n}$ for all $n\in\N$ and verifying the condition~\eqref{eq:natural_modular_preserving}. Proposition~\ref{prop:categorical_intertwiner_YD} and Corollary~\ref{prop:categorical_intertwiner_preserving} show the existence of a unique C*-morphism $f_{\psi}: B^{(\P^{1},F)}\to B^{(\P^{2},F)}$ intertwining the respective ergodic actions of $O^{+}_{F}$ and preserving the modular groups of the respective invariant states. Finally, it is obvious that $\psi$ is an isomorphism of subfactor planar algebras if and only if $f_{\psi}$ is an isomorphism, indeed this statement follows since $\Psi$ is a natural equivalence if and only if $f_{\psi}$ yields an isomorphism of C*-algebras.
\end{proof}

\section{Yetter--Drinfeld C*-algebras arising from a subfactor planar algebra}\label{sec:unicity}

In this section, we improve Theorem~\ref{thm:functor_planar} showing that the ergodic actions arising from subfactor planar algebras are indeed of braided commutative Yetter--Drinfeld type, and establish the full faithfulness of this construction, therefore verifying the equivalence of categories in Theorem~\ref{thm:intro}.

Given $k,l\in\N$, consider the $(k+2l)$-tangle
\[
(I')^{k+2l}_{k} := %
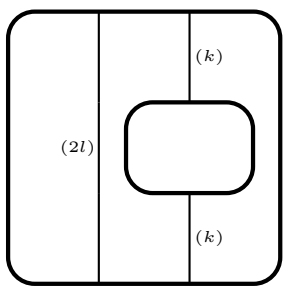
\begin{tikzpicture}[scale=0.6,baseline=5ex]
\def \rw {2}	
\def \rh {3}	
\def \s {\rw/2}	

\def \p {\s/3}	
\def \e {0.2}	
\def \i {0.2}	
\def \l {0.5}	

\def \t {\rh/3}
\def \ch {3*\t/6}

\begin{scope}[shift={(\l,0)}]
\coordinate (t1) at (0.5*\s,\rh);
\coordinate (t2) at (1.5*\s,\rh);
\coordinate (i1) at (0.5*\s,2*\t);
\coordinate (i2) at (1.5*\s,2*\t);
\coordinate (j1) at (0.5*\s,\t);
\coordinate (j2) at (1.5*\s,\t);
\coordinate (b1) at (0.5*\s,0);
\coordinate (b2) at (1.5*\s,0);

\draw (t1) to[out=-90,in=90] (i1);
\draw (t2) to[out=-90,in=90] (i2);
\path (1.5*\s,\rh-0.5*\t) -- ++(\p+0.1,0) node[scale=0.6, midway] {$\scriptscriptstyle(k)$};

\draw (i1) to[out=-90,in=90] (j1);
\path (0.5*\s-0.4,1.5*\t) -- ++(\p,0) node[scale=0.6, midway] {$\scriptscriptstyle(2l)$};

\draw (j1) to[out=-90,in=90] (b1);
\draw (j2) to[out=-90,in=90] (b2);
\path (1.5*\s,0.5*\t) -- ++(\p+0.1,0) node[scale=0.6, midway] {$\scriptscriptstyle(k)$};

\draw[thick,rounded corners=5pt] (\s-\e,\t) rectangle ++(\s+2*\e,\t);
\end{scope}

\draw[thick,rounded corners=5pt] (0,0) rectangle (\rw+2*\l,\rh);
\end{tikzpicture}\,.
\]

\begin{lem}
For any $k,l\in\N$, it hold
\begin{enumerate}[label=\textup{(C\arabic*)}]
\item \[(I')^{k+2}_{k}\circ \uu^{k} = \uu^{k+2};\]

\item \[(I')^{k+l+4}_{k+l+2}\circ U_{k,l} = U_{1+k,l+1}\circ (I')^{k+l+2}_{k+l}; \quad (I')^{k+l+2}_{k+l}\circ V_{k,l} = V_{1+k,l+1}\circ (I')^{k+l+4}_{k+l+2};\]

\item \[V_{1+k,l+1}\circ H_{k+2,l+2}\circ ((I')^{k+2}_{k},(I')^{l+2}_{l}) = (I')^{k+l+2}_{k+l}\circ H_{k,l};\]

\item \[((I')^{k+2}_{k})^{\dagger} = (I')^{k+2}_{k};\]

\item 
\[\left(\circ^{k-1}_{i=0}V_{i,i+k+l}\right)\circ H_{k,l+2k}\circ_{2} (I')^{l+2k}_{l} = (1,2)(H_{l,k}).\]
\end{enumerate}
\end{lem}
\begin{proof}
It follows from a straightforward graphical calculus verification.
\end{proof}

\begin{thm}\label{thm:functor_planar_YD}
Given a subfactor planar algebra $\P$ of modulus $\delta$ and any $F\in\GL(N,\C)$ satisfying $2\leq N\leq \delta^{2}$, $F\bar{F} = \Id_{N}$ and $\tr(F^{*}F) = \delta^{2}$. There exists a braided compatible collection $\{\mathcal{A}^{w}_{v}(\P,F)\}_{v,w\in\rep(O^{+}_{F})}$ for the weak unitary tensor functor $\F^{(\P,F)}$ such that for all index $k,l\in\N$
\[
\mathcal{A}^{u^{\boxtimes l}}_{u^{\boxtimes k}}(\P,F) = \delta^{l}Z^{\P}_{(I')^{k+2l}_{k}},
\]
where $u$ denotes the fundamental representation of $O^{+}_{F}$. Moreover, there is a Hopf $*$-algebra action of $A_{o}(F)$ on $\BB^{(\P,F)}$, denoted by $\lhd_{(\P,F)}: \BB^{(\P,F)} \otimes A_{o}(F) \to \BB^{(\P,F)}$, such that the tuple
\[
(B^{(\P,F)},\lhd_{(\P,F)},\alpha_{(\P,F)})
\]
yields a braided commutative Yetter--Drinfeld $O^{+}_{F}$-C*-algebra and the braided compatible collection $\{\mathcal{A}^{w}_{v}(\P,F)\}$ is naturally equivalent with $\{{}^{\lhd_{\P}}\mathcal{A}^{w}_{v}\}$.
\end{thm}
\begin{proof}
For each $k,l\in\N$, consider
\[
\mathrm{a}_{k} := \delta Z^{\P}_{(I')^{k+2}_{k}}, \quad \mathrm{a}^{0}_{k} := Z^{\P}_{I^{k}_{k}} \quad  \text{ and }\quad \mathrm{a}^{l+1}_{k} := \delta^{l+1}Z^{\P}_{(I')^{k+2(l+1)}_{k}}.
\]

First notice that for any two partitions $p,q\in NC^{F}_{2}(k',k')$, by Remark~\ref{rem:pictorical} and graphical calculus using tangles, we have
\begin{align*}
\varphi^{\P}(p \pdot |^{\pdot k} \pdot q)\mathrm{a}^{k'}_{k} 
& = \delta^{(k'+m^{p}_{r}+m^{q}_{r}-m^{p}_{r^{*}}-m^{q}_{r^{*}})}Z^{\P}_{M^{k+2k'}\circ(I^{k+2k'}_{2k'}\circ (qp^{*})_{(2)},(I')^{k+2k'}_{k})},
\end{align*}
then
\begin{equation}\label{eq:relation_partitions_tangles}
\varphi^{\P}(p \pdot |^{\pdot k} \pdot q)\mathrm{a}^{k'}_{k} = \varphi^{\P}(pq^{*} \pdot |^{\pdot k} \pdot |^{\pdot k'})\mathrm{a}^{k'}_{k}. 
\end{equation}
Now, let $P,Q\in\mor_{O^{+}_{F}}(k',k')$ be two orthogonal projections. It can be shown that $P = \sum_{i}\lambda_{i}T_{p_{i}}$ and $Q = \sum_{j}\lambda'_{j}T_{q_{j}}$ as finite sums with real coeficients and intertwiners associated with projective partitions $p_{i},q_{j}\in NC^{F}_{2}(k',k')$. Thus
\begin{align*}
\F^{(\P,F)}(P \otimes \id_{k} \otimes Q)\mathrm{a}^{k'}_{k} & = \sum_{i,j}\lambda_{i}\lambda'_{j}\varphi^{\P}(p_{i} \pdot |^{\pdot k} \pdot q_{j})\mathrm{a}^{k'}_{k} \\
& = \sum_{i,j}\lambda_{i}\lambda'_{j}\varphi^{\P}(p_{i}q^{*}_{j} \pdot |^{\pdot k} \pdot |^{\pdot k'})\mathrm{a}^{k'}_{k} \\
& = \F^{(\P,F)}(PQ \otimes \id_{k} \otimes \id_{k'})\mathrm{a}^{k'}_{k} = 0.
\end{align*}

Moreover, for any $k,l\in\N$, it hold
\begin{enumerate}
\item
\begin{align*}
\mathrm{a}_{2k}\varphi^{\P}(r_{(k)}) & = \delta^{k+1}Z^{\P}_{(I')^{2k+2}_{2k}\circ\uu^{2k}} = \delta^{k+1}Z^{\P}_{\uu^{2(k+1)}} = \varphi^{\P}(r_{(k+1)});
\end{align*}
\item
\begin{align*}
\mathrm{a}_{k+l+2}\varphi^{\P}(|^{\pdot k} \pdot r \pdot |^{\pdot l}) & = \delta^{2}Z^{\P}_{(I')^{k+l+4}_{k+l+2}\circ U_{k,l}} \\
& = \delta^{2}Z^{\P}_{U_{1+k,l+1}\circ(I')^{k+l+2}_{k+l}} \\
& = \varphi^{\P}(|^{\pdot (k+1)} \pdot r \pdot |^{\pdot (l+1)})\mathrm{a}_{k+l};
\end{align*}
\begin{align*}
\mathrm{a}_{k+l}\varphi^{\P}(|^{\pdot k} \pdot r^{*} \pdot |^{\pdot l}) & = Z^{\P}_{(I')^{k+l+2}_{k+l}\circ V_{k,l}} \\
& = Z^{\P}_{V_{1+k,l+1}\circ(I')^{k+l+4}_{k+l+2}} \\
& = \varphi^{\P}(|^{\pdot (k+1)} \pdot r^{*} \pdot |^{\pdot (l+1)})\mathrm{a}_{k+l+2};
\end{align*}

\item
\begin{align*}
\varphi^{\P}(|^{\pdot (1+k)} \pdot r^{*} \pdot |^{\pdot (l+1)})\iota^{\P}_{k+2,l+2}(\mathrm{a}_{k} \otimes \mathrm{a}_{l}) & = \delta Z^{\P}_{V_{1+k,l+1}\circ H_{k+2,l+2}\circ((I')^{k+2}_{k},(I')^{l+2}_{l})} \\
& = \delta Z^{\P}_{(I')^{k+l+2}_{k+l}\circ H_{k,l}} \\
& = \mathrm{a}_{k+l}\iota^{\P}_{k,l};
\end{align*}

\item
\begin{align*}
\mathrm{a}_{k}(J_{k}(x)) & = \delta Z^{\P}_{(I')^{k+2}_{k}}(x^{*}) = \delta Z^{\P}_{(I')^{k+2}_{k}}(x)^{*} = J_{k+2}(\mathrm{a}_{k}(x)) \quad \text{for all } x \in \P_{k};
\end{align*}

\item
\small
\begin{align*}
\varphi^{\P}(r^{*}_{(k)} \pdot |^{\pdot (k+l)})\iota^{\P}_{k,l+2k}(\mathrm{a}^{0}_{k} \otimes \mathrm{a}^{k}_{l}) & = \left(\circ^{k-1}_{i=0}\varphi^{\P}(|^{\pdot i} \pdot r^{*} \pdot |^{\pdot (i+k+l)})\right)\iota^{\P}_{k,l+2k}(\mathrm{a}^{0}_{k} \otimes \mathrm{a}^{k}_{l}) \\
& = Z^{\P}_{\left(\circ^{k-1}_{i=0} V_{i,i+k+l}\right)\circ H_{k,l+2k}\circ_{2} (I')^{l+2k}_{l}} \\
& = Z^{\P}_{(1,2)(H_{l,k})} \\
& = \iota^{\P}_{l,k}\Sigma_{k,l}.
\end{align*}
\normalsize
\end{enumerate}
Then, the statement follows by Theorem~\ref{thm:tkergodic_yd}.
\end{proof}

A continuation we give the behavior of the Yetter--Drinfeld $O^{+}_{F}$-C*-algebras attached to subfactor planar algebras with respect to morphisms of subfactor planar algebras (see Definition~\ref{def:planar_morphism}). As a corollary of Theorem~\ref{thm:functor_planar_YD}, we obtain the following result.

\begin{prop}\label{prop:functor_planar_morphism_YD}
Given a morphism $\psi:\P^{1}\to\P^{2}$ of subfactor planar algebras of modulus $\delta$, and any $F\in\GL(N,\C)$ satisfying $2\leq N\leq \delta^{2}$, $F\bar{F} = \Id_{N}$ and $\tr(F^{*}F) = \delta^{2}$. The unique unital C*-morphism $f_{\psi}: B^{(\P^{1},F)}\to B^{(\P^{2},F)}$ intertwining the respective ergodic actions of $O^{+}_{F}$, found in Proposition~\ref{prop:functor_planar_morphism}, also intertwines the respective Hopf $*$-algebra actions of $A_{o}(F)$, i.e. $f_{\psi}$ yields a unital Yetter--Drinfeld $O^{+}_{F}$-C*-morphism. Moreover, $f_{\psi}$ yields a Yetter--Drinfeld $O^{+}_{F}$-C*-isomorphism if and only if $\psi$ is an isomorphism of subfactor planar algebras.
\end{prop}
\begin{proof}
By Proposition~\ref{prop:functor_planar_morphism}, the unital C*-morphism $f_{\psi}$ is reconstructed using the unique natural morphism $\Psi$ satistying $\Psi_{u^{\boxtimes n}} = \psi_{n}$ for all $n\in\N$. Keep the notations of the proof of Theorem~\ref{thm:functor_planar_YD}. Since
\[
\psi_{k+2}\mathrm{a}^{\P^{1}}_{k} = \delta\psi_{k+2}Z^{\P^{1}}_{(I')^{k+2}_{k}} = \delta Z^{\P^{2}}_{(I')^{k+2}_{k}}\psi_{k} = \mathrm{a}^{\P^{2}}_{k}\psi_{k},
\]
for any $k\in\N$, then by Proposition~\ref{prop:power_transformation_YD}, the natural morphism $\Psi$ intertwines the braided compatible famillies $\{\mathcal{A}^{w}_{v}(\P^{i},F)\}_{v,w\in\rep(O^{+}_{F})}$. Thus, the statement follows directly from Proposition~\ref{prop:categorical_intertwiner_YD}.
\end{proof}

\subsubsection{Full faithfulness of the construction}

We show that the ergodic action of Yetter--Drinfeld type associated with a subfactor planar algebra remember completly the subfactor planar algebra structure.

\begin{defi}
Let $\P^{1}$ and $\P^{2}$ be two subfactor planar algebras of modulus $\delta$ and let any $F\in\GL(N,\C)$ satisfying $2\leq N\leq \delta^{2}$, $F\bar{F} = \Id_{N}$ and $\tr(F^{*}F) = \delta^{2}$. Denote by $\Psi^{i}$ the canonical natural morphism from $\F^{(\TLJ(\delta),F)}$ to $\F^{(\P^{i},F)}$ arising from the canonical inclusion $\TLJ(\delta) \into \P^{i}$, for each $i=1,2$. A natural morphism $\Psi:\F^{(\P^{1},F)}\nt\F^{(\P^{2},F)}$ is called a {\em natural morphism over $\F^{(\TLJ(\delta),F)}$} if
\[
\Psi\circ\Psi^{1} = \Psi^{2}.
\]
\end{defi}

 For any $k\in\N$, consider the $(2k+3)$-tangles
\begin{equation}\label{eq:defi_C_D_tangles_short}
C^{2k+3} := %
\begin{tikzpicture}[scale=0.6,baseline=5ex]
\def \rw {3}	
\def \rh {3}	
\def \s {\rw/3}	
\def \p {\s/3}	
\def \e {0.2}	
\def \l {0.5}	
\def \ch {\rh/4}

\begin{scope}[shift={(\l,0)}]
\draw (\p,0) -- ++(0,\rh);
\end{scope}	

\begin{scope}[shift={(\l+\s+2*\e,0)}]
\coordinate (t1) at (0,\rh);
\coordinate (t2) at (\s,\rh);
\coordinate (t3) at (2*\s,\rh);
\coordinate (t4) at (\rw,\rh);
\coordinate (b1) at (0,0);
\coordinate (b2) at (\s,0);
\coordinate (b3) at (2*\s,0);
\coordinate (b4) at (\rw,0);

\draw (t3) to[out=-90,in=90] (b1);
\path (2*\s-\p,2*\rh/3) -- ++(2*\p,0) node[scale=0.8, midway] {$\cdots$};
\path (\s+\p,\rh/2) -- ++(\p,0) node[scale=0.6, midway] {$\scriptscriptstyle(2k)$};
\path (\s-\p,\rh/3) -- ++(2*\p,0) node[scale=0.8, midway] {$\cdots$};
\draw (t4) to[out=-90,in=90] (b2);

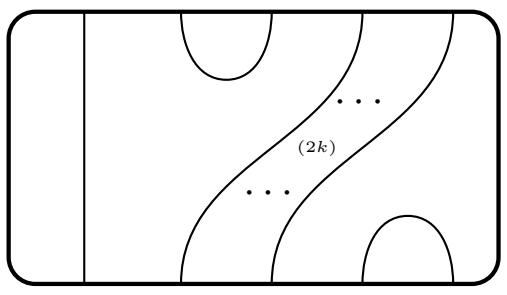
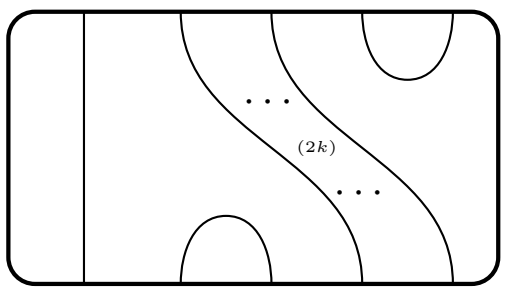
\draw (t1) to[out=-90,in=180] ++(\s/2,-\ch) to[out=0,in=-90] (t2);
\draw (b3) to[out=90,in=180] ++(\s/2,\ch) to[out=0,in=90] (b4);
\end{scope}

\draw[thick,rounded corners=5pt] (0,0) rectangle (\l+\s+2*\e+\rw+\l,\rh);
\end{tikzpicture}
\quad\text{and}\quad C'^{2k+3} := %
\begin{tikzpicture}[scale=0.6,baseline=5ex]
\def \rw {3}	
\def \rh {3}	
\def \s {\rw/3}	
\def \p {\s/3}	
\def \e {0.2}	
\def \l {0.5}	
\def \ch {\rh/4}

\begin{scope}[shift={(\l,0)}]
\draw (\p,0) -- ++(0,\rh);
\end{scope}	

\begin{scope}[shift={(\l+\s+2*\e,0)}]
\coordinate (t1) at (0,\rh);
\coordinate (t2) at (\s,\rh);
\coordinate (t3) at (2*\s,\rh);
\coordinate (t4) at (\rw,\rh);
\coordinate (b1) at (0,0);
\coordinate (b2) at (\s,0);
\coordinate (b3) at (2*\s,0);
\coordinate (b4) at (\rw,0);

\draw (t1) to[out=-90,in=90] (b3);
\path (\s-\p,2*\rh/3) -- ++(2*\p,0) node[scale=0.8, midway] {$\cdots$};
\path (\s+\p,\rh/2) -- ++(\p,0) node[scale=0.6, midway] {$\scriptscriptstyle(2k)$};
\path (2*\s-\p,\rh/3) -- ++(2*\p,0) node[scale=0.8, midway] {$\cdots$};
\draw (t2) to[out=-90,in=90] (b4);

\draw (b1) to[out=90,in=180] ++(\s/2,\ch) to[out=0,in=90] (b2);
\draw (t3) to[out=-90,in=180] ++(\s/2,-\ch) to[out=0,in=-90] (t4);
\end{scope}

\draw[thick,rounded corners=5pt] (0,0) rectangle (\l+\s+2*\e+\rw+\l,\rh);
\end{tikzpicture}
\,.
\end{equation}

\begin{prop}\label{prop:equivalence_over_condition}
Let $\P^{1}$ and $\P^{2}$ be two subfactor planar algebras of modulus $\delta$ and let any $F\in\GL(N,\C)$ satisfying $2\leq N\leq \delta^{2}$, $F\bar{F} = \Id_{N}$ and $\tr(F^{*}F) = \delta^{2}$. Assume $\Psi:\F^{(\P^{1},F)}\nt\F^{(\P^{2},F)}$ is a natural morphism verifying
\begin{equation*}
\Psi_{\bar{w} \boxtimes v \boxtimes w}\mathcal{A}^{w}_{v}(\P^{1},F) = \mathcal{A}^{w}_{v}(\P^{2},F)\Psi_{v}, \quad\text{for all $v,w\in\rep(O^{+}_{F})$}. 
\end{equation*}
The following statements are equivalent:
\begin{enumerate}[label=\textup{(\roman*)}]
\item $\Psi$ is a natural morphism over $\F^{(\TLJ(\delta),F)}$;

\item for all $k\in\N$,
\begin{equation*}
\Psi_{u^{\boxtimes (2k+3)}}Z^{\P^{1}}_{C^{2k+3}} = Z^{\P^{2}}_{C^{2k+3}};
\end{equation*}

\item for all $k\in\N$,
\begin{equation*}
\Psi_{u^{\boxtimes (2k+3)}}Z^{\P^{1}}_{C'^{2k+3}} = Z^{\P^{2}}_{C'^{2k+3}}.
\end{equation*}

\end{enumerate}
\end{prop}
\begin{proof}
It is obvious the equivalence of the last two items since $\Psi_{u^{\boxtimes (2k+3)}}J_{2k+3} = J_{2k+3}\Psi_{u^{\boxtimes (2k+3)}}$, i.e. $\Psi_{u^{\boxtimes (2k+3)}}$ commutes with the involution (see Remark~\ref{rem:compatibility-J-F} and Remark~\ref{rem:definition_J}). On the other hand, the tangle $C^{2k+3}$ belongs to $\TLJ_{2k+3}(\delta)$ for any $k\in\N$, then the first item implies the other two. Finally, the condition $\Psi_{u^{\boxtimes k}}Z^{\P^{1}}_{\e^{k}} = Z^{\P^{2}}_{\e^{k}}$ for all $k\geq 2$ follows if the second or the item is verified (see proof of Theorem~\ref{thm:uniciy_planar_functor_YD} below).
\end{proof}

The following theorem given V. Kodiyalam and V.S. Sunder is going to be our main tool.

\begin{thm}\cite[Thm~3.5]{KS04}\label{thm:minimal_colection}
Let $\mathcal{T}$ denote the set of all (coloured) planar tangles, and suppose $\mathcal{T}_{0}$ is a subclass of $\mathcal{T}$ which satisfies
\begin{enumerate}[label=\textup{(\roman*)}]
\item $\{\uu^{0_{+}},\uu^{0_{-}}\}\cup\{R_{k} \mid k \geq 2\}\cup\{E^{k}_{k+1},M_{k},I^{k+1}_{k} \mid k\in\N\}\subset\mathcal{T}_{0}$; and
\item $\mathcal{T}_{0}$ is closed under composition, when it makes sense; i.e. $T,S\in\mathcal{T}_{0}$ with $k_{0}(S) = k_{i}(T)$ implies $T\circ_{i}S\in\mathcal{T}_{0}$.
\end{enumerate}
Then $\mathcal{T}_{0} = \mathcal{T}$.
\end{thm}

\begin{thm}\label{thm:uniciy_planar_functor_YD}
Let $\P^{1}$ and $\P^{2}$ be two subfactor planar algebras of modulus $\delta$ and let any $F\in\GL(N,\C)$ satisfying $2\leq N\leq \delta^{2}$, $F\bar{F} = \Id_{N}$ and $\tr(F^{*}F) = \delta^{2}$. Assume there is a natural morphism $\Psi:\F^{(\P^{1},F)}\nt\F^{(\P^{2},F)}$ verifying
\begin{equation*}
\Psi_{\bar{w} \boxtimes v \boxtimes w}\mathcal{A}^{w}_{v}(\P^{1},F) = \mathcal{A}^{w}_{v}(\P^{2},F)\Psi_{v}, \quad\text{for all $v,w\in\rep(O^{+}_{F})$}.
\end{equation*}
If $\Psi$ satisfices one of the following equivalent conditions:
\begin{equation}\tag{NC}\label{eq:condition_important_C}
\Psi_{u^{\boxtimes (2k+3)}}Z^{\P^{1}}_{C^{2k+3}} = Z^{\P^{2}}_{C^{2k+3}}, \quad\text{for all } k\in\N;
\end{equation}
%
\begin{equation}\tag{NC'}\label{eq:condition_important_C'}
\Psi_{u^{\boxtimes (2k+3)}}Z^{\P^{1}}_{C'^{2k+3}} = Z^{\P^{2}}_{C'^{2k+3}}, \quad\text{for all } k\in\N,
\end{equation}
then the collection $\psi = \{\Psi_{u^{\boxtimes n}}\}_{n\in\N}:\P^{1}\to\P^{2}$ yields a morphism of subfactor planar algebras.
\end{thm}
\begin{proof}
Consider the collection $\psi = \{\psi_{n} := \Psi_{u^{\boxtimes n}}: \P^{1}_{n} \to \P^{2}_{n}\}_{n\in\N}$. We say that $\psi$ intertwines the action of a (coloured) planar $k_{0}$-tangle $T$ with $b$ internal boxes if it holds
\[
Z^{\P^{2}}_{T}(\bigotimes^{b}_{i=1}\psi_{k_{i}}) = \psi_{k_{0}}Z^{\P^{1}}_{T}.
\]
Now, define the subclass
\[
\mathcal{T}_{\psi}:=\{T\in\mathcal{T} \mid \text{$\psi$ intertwines the action of the (coloured) planar tangle $T$}\} \subset\mathcal{T},
\]
which by a simple verification is closed under composition, when the composition makes sense. Given any tangle $T$, observe that since $\psi_{n}$ conmutates with $J_{n}= *$ for each $n\in\N$ (see Remark~\ref{rem:compatibility-J-F} and Remark~\ref{rem:definition_J}), then $T\in\mathcal{T}_{\psi}$ if and only if $T^{\dagger}\in\mathcal{T}_{\psi}$. On the other hand, for simplicity, we adopt the following slight abuse of notation: given two $k_{0}$-tangles $T$ and $T'$ where $T'$ is obtained from $T$ by adding $l$ contractible closed loops of either white or black shaded type, we write $T' = \delta^{l}T$. Observe that since each $\psi_{n}$ is lineal, then $T' \in\mathcal{T}_{\psi}$ if only if $T \in\mathcal{T}_{\psi}$.

We have
\begin{itemize}
\item $\{\uu^{0_{+}},\uu^{0_{-}}\}\subset\mathcal{T}_{\psi}$, since $\psi_{0_{\pm}}=\id_{\C}$;

\item $\{(I')^{k+2}_{k} \mid k\in\N\}\subset\mathcal{T}_{\psi}$, since
\[
\mathcal{A}^{u}_{u^{\boxtimes k}}(\P^{i},F) = \delta Z^{\P^{i}}_{(I')^{k+2}_{k}}
\]
for any $k\in\N$;

\item $\{C^{2k+3},C'^{2k+3} \mid k\in\N\}\subset\mathcal{T}_{\psi}$, by assumption of condition \eqref{eq:condition_important_C} or condition \eqref{eq:condition_important_C'};  

\item $\{H_{k,l},U_{k,l},V_{k,l} \mid k,l \in\N\}\subset\mathcal{T}_{\psi}$, since $\Psi$ is a natural transformation of functors compatible with the isometries $\iota$ of each weak unitary tensor functor;

\item $\{\lop^{l}_{k,k+l},\rop^{k}_{k+l,l} \mid k,l\in\N\}\subset\mathcal{T}_{\psi}$, since $\{\rop^{k}_{k+l,l} \mid k,l\in\N\}\subset\mathcal{T}_{\psi}$ because $\psi$ is a natural morphism of weak unitary tensor functors.
\end{itemize}

Now, we are going to show that $\mathcal{T}_{\psi}$ verifies the conditions for applying Theorem~\ref{thm:minimal_colection}. More precisely, we have the following facts.
\begin{enumerate}
\item $\{\uu^{k} \mid k\in\N\}\subset\mathcal{T}_{\psi}$. By hypothesis, $\{\uu^{0_{+}},\uu^{0_{-}}\}\subset\mathcal{T}_{\psi}$. Moreover,
\[
\delta\uu^{2k+1} = \left(\circ^{k}_{i=1}(I')^{2(k+1-i)+1}_{2(k-i)+1}\right)\circ V_{1,0}\circ C^{3},
\]
and
\[
\uu^{2k} = \left(\circ^{k}_{i=1}(I')^{2(k+1-i)}_{2(k-i)}\right)\circ\uu^{0_{+}},
\]
for any $k\in\N$.

\item $\{A(k,l) \mid k,l\in\N\}\subset\mathcal{T}_{\psi}$. This is because
\[
A(k,l) = H_{k,l}\circ(\uu^{k},\uu^{l}) \in \mathcal{T}_{\psi}
\]
for any $k\in\N$.

\item $\{C(2k,k),C'(2k,k) \mid k\in\N\}\subset\mathcal{T}_{\psi}$, where $C$ and $C'$ are the tangles defined in \eqref{eq:defi_C_C'_graphic}. This is because
\[
C(2k,k) =
\begin{cases}
(I')^{2k+1}_{k+1}\circ A(1,k) & \text{if $k$ is even}, \\
(I')^{2k+1}_{k+2}\circ C^{k+2} & \text{if $k$ is odd},
\end{cases}
\]
and
\[
C'(2k,k) =
\begin{cases}
(I')^{2k+1}_{k+1}\circ A(k,1) & \text{if $k$ is even}, \\
(I')^{2k+1}_{k+2}\circ C'^{k+2} & \text{if $k$ is odd}.
\end{cases}
\]

\item $\{I^{k}_{k} \mid k\in\N\}\subset\mathcal{T}_{\psi}$. Indeed,
\[
I^{k}_{k} = H_{k,0} = H_{0,k}
\]
for any $k\in\N$.

\item $\{E^{k}_{k+1} \mid k\in\N\}\subset\mathcal{T}_{\psi}$. Indeed, it holds
\[
E^{0_{+}}_{1} = \lop^{0}_{1,1}\circ_{2}\uu^{1} = \rop^{0}_{1,1}\circ_{1} \uu^{1}
\]
and
\[
E^{k}_{k+1} = \lop^{k}_{k+1,2k+1}\circ_{2} C(2k,k) = \rop^{k}_{2k+1,k+1}\circ_{1} C'(2k,k),
\]
for any $k\in\N$.

\item $\{M^{k} \mid k\in\N\}\subset\mathcal{T}_{\psi}$. Indeed,
\[
M^{k} = E^{k}_{2k}\circ H_{k,k}
\]
for any $k\in\N$.

\item $\{\e^{k+2} \mid k\in\N\}\subset\mathcal{T}_{\psi}$. Indeed,
\[
\delta\e^{k+2} = M^{k+2}\circ(A(k+1,1),A(1,k+1))
\]
for any $k\in\N$.

\item $\{I^{k+1}_{k} \mid k\in\N\}\subset\mathcal{T}_{\psi}$. To see this, first notice that
\[
\delta I^{2k+1}_{2k} = E^{2k+1}_{2k+2}\circ U_{k,k}
\]
for any $k\in\N$. Thus, in particular
\[
I^{6k+3}_{4k+2} =
\begin{cases}
I^{3}_{2} & \text{if } k = 0, \\
I^{2(3k+1)+1}_{2(3k+1)}\circ\left(\circ^{k}_{i=1}U_{(3k+1)-i,(3k+1)-i}\right) & \text{if } k > 0,
\end{cases}
\]
belongs to $\mathcal{T}_{\psi}$, for any $k\in\N$. Finally the claim follows because
\[
\delta^{(4k+1)}I^{2k+2}_{2k+1} = E^{2k+2}_{6k+3}\circ M^{6k+3}_{(4)}(\tilde{O}^{6k+3},O^{6k+3}_{2k+1},O^{6k+3}_{2k+1}\circ \uu^{2k+1},\tilde{O}^{6k+3}),
\]
for any $k\in\N$, where
\[
\delta^{(2k+1)}\tilde{O}^{6k+3} := M^{6k+3}\circ(A(4k+2,2k+1),A(2k+1,4k+2))
\]
and
\[
O^{6k+3}_{2k+1} := I^{6k+3}_{4k+2}\circ H_{2k+1,2k+1}\circ_{2} \uu^{2k+1}.
\]

\item $\{C(k+1,l+1),C'(k+1,l+1) \mid k,l\in\N  \text{ and } k \geq l\}\subset\mathcal{T}_{\psi}$. It suffices to note that for any $k,l\in\N$ such that $k\geq l$, it holds
\[
C(k+1,l+1) = M^{k+2}_{(l+1)}\circ(\e^{k+2-l},\e^{k+3-l},\cdots,\e^{k+1},\e^{k+2})
\]
and
\[
C'(k+1,l+1) = C(k+1,l+1)^{\dagger},
\]
by definition in \eqref{eq:defi_C_C'}.

\item $\{(E')^{k+1}_{k+1} \mid k\in\N\}\subset\mathcal{T}_{\psi}$. Indeed,
\[
\delta(E')^{k+1}_{k+1} = E^{k+1}_{k+3}\circ M^{k+3}_{(3)}\circ(C'(k+2,k+1),(I')^{k+3}_{k+1},C(k+2,k+1))
\]
for any $k\in\N$.

\item $\{R_{k} \mid k \geq 2\}\subset\mathcal{T}_{\psi}$. Indeed, by \cite[Lem~3.4]{KS04}, it holds
\[
R_{k} = E^{k}_{k+1}\circ M^{k+1}\circ (W^{k+1},(E')^{k+1}_{k+1}\circ M^{k+1}\circ(I^{k+1}_{k},W^{k+1})),
\]
for any $k\in\N$, where
\[
W^{k} = \begin{cases}\e^{2} & \text{if } k=2, \\ M^{k}\circ(\e^{k},I^{k}_{k-1}\circ W^{k-1}) & \text{if } k>2. \end{cases}
\]
\end{enumerate}

Thus, by Theorem~\ref{thm:minimal_colection}, it follows $\mathcal{T}_{\psi} = \mathcal{T}$.
\end{proof}

\begin{thm}\label{thm:unicity_YD_action}
Let $\P^{1}$ and $\P^{2}$ be two subfactor planar algebras of modulus $\delta$ and let any $F\in\GL(N,\C)$ satisfying $2\leq N\leq \delta^{2}$, $F\bar{F} = \Id_{N}$ and $\tr(F^{*}F) = \delta^{2}$. Assume there is a natural equivalence $\Psi:\F^{(\P^{1},F)}\cong\F^{(\P^{2},F)}$ over $\F^{(\TLJ(\delta),F)}$ verifying
\begin{equation*}
\Psi_{\bar{w} \boxtimes v \boxtimes w}\mathcal{A}^{w}_{v}(\P^{1},F) = \mathcal{A}^{w}_{v}(\P^{2},F)\Psi_{v}, \quad\text{for all $v,w\in\rep(O^{+}_{F})$}, 
\end{equation*}
then there exists an isomorphism $\psi:\P^{1}\to\P^{2}$ such that $\psi_{n} = \Psi_{u^{\boxtimes n}}$ for each $n\in\N$.
\end{thm}
\begin{proof}
Follows from Theorem~\ref{thm:uniciy_planar_functor_YD} and Proposition~\ref{prop:equivalence_over_condition}.
\end{proof}

\begin{defi}\label{def:coslice-category}
The {\em coslice category of braided commutative Yetter--Drinfeld ergodic $O^{+}_{F}$-C*-algebras}, denoted by $\mathcal{YD}^{\bullet}_{\mathrm{bc}}(O^{+}_{F})$, is defined as the category
\begin{enumerate}[label=\textup{(\roman*)}]
\item whose objects are tuples $(B,\lhd,\alpha,f_{B})$ with $(B,\lhd,\alpha)$ an object in $\mathcal{YD}^{\mathrm{erg}}_{\mathrm{bc}}(O^{+}_{F})$ and $f_{B}$ a morphism in $\mathcal{YD}^{\mathrm{erg}}_{\mathrm{bc}}(O^{+}_{F})$ from $(B^{(\TLJ(\delta),F)},\lhd_{(\TLJ(\delta),F)},\alpha_{(\TLJ(\delta),F)})$ to $(B,\lhd,\alpha)$;

\item and whose morphisms from $(B^{1},\lhd_{1},\alpha_{1},f_{B_{1}})$ to $(B^{2},\lhd_{2},\alpha_{2},f_{B_{2}})$ are unital Yetter--Drinfeld $O^{+}_{F}$-C*-morphisms $f$ from $(B^{1},\lhd_{1},\alpha_{1})$ to $(B^{2},\lhd_{2},\alpha_{2})$ satisfying $ff_{B^{1}} = f_{B^{2}}$.
\end{enumerate}
\end{defi}

Finally, Theorem~\ref{thm:functor_planar_YD}, Proposition~\ref{prop:functor_planar_morphism_YD} and Theorem~\ref{thm:unicity_YD_action} could be summarize in the following theorem.

\begin{thm}\label{thm:embedding_general}
Let $\delta\geq\sqrt{2}$ and let any $F\in\GL(N,\C)$ satisfying $2\leq N\leq \delta^{2}$, $F\bar{F} = \Id_{N}$ and $\tr(F^{*}F) = \delta^{2}$. There exists a well defined fully faithful functor $\Pi_{F}$ from the category $\mathrm{SPA}_{\delta}$ of subfactor planar algebras of modulus $\delta$ to the coslice category $\mathcal{YD}^{\bullet}_{\mathrm{bc}}(O^{+}_{F})$ of braided commutative Yetter--Drinfeld ergodic $O^{+}_{F}$-C*-algebras.
\end{thm}

\begin{defi}
The essential image subcategory in $\mathcal{YD}^{\bullet}_{\mathrm{bc}}(O^{+}_{F})$ of the fully faithful functor $\Pi_{F}$ will be called {\em the category of planar-type braided commutative Yetter--Drinfeld C*-algebras over $O^{+}_{F}$}.
\end{defi}

\medskip

We now turn to some consequences of Theorem~\ref{thm:embedding_general}.

\subsection*{Banica's Tannaka--Galois duality} As a corollary of our last theorem, the result \cite[Thm~5.1]{B05} could be easily obtained from our approach.

\begin{cor}
Give a natural number $N \geq 2$. There is a (contravariant) one-to-one correspondences between
\begin{enumerate}[label=\textup{(\roman*)}]
\item irreducible subfactor planar algebras $\P$ of modulus $N^{1/2}$ satisfying
\begin{equation*}\label{eq:intermediate_spa}
\TLJ(N^{1/2}) \into \P \into \P(S_{N-1} < S_{N}).
\end{equation*}
\item and compact quantum groups $\HH$ satisfying
\begin{equation*}\label{eq:intermediate_qsubgp}
S_{N} < \HH < S^{+}_{N}.
\end{equation*}
\end{enumerate}
\end{cor}
\begin{proof}
By the construction of ergodic actions, we have a C*-algebra $B^{\P}$ such that $C(S^{+}_{N}\backslash O^{+}_{N}) \subset B^{\P} \subset C(S_{N}\backslash O^{+}_{N})$. Since $C(S_{N}\backslash O^{+}_{N})$ is a braided commutative Yetter--Drinfeld $O^{+}_{N}$-C*-algebra of quotient type, then by \cite[Thm~3.1]{NY14}, there is a unique compact quantum group $\HH_{\P} < O^{+}_{N}$ such that $B^{\P} \cong C(\HH_{\P}\backslash O^{+}_{N})$ as braided commutative Yetter--Drinfeld $O^{+}_{N}$-C*-algebras, and necessarily $S_N < \HH_{\P} < S^{+}_{N}$. Notice that if $\P = \TLJ(N^{1/2})$, $\HH_{\P} = S^{+}_{N}$ and if $\P = \P(S_{N-1} < S_{N})$, then $\HH_{\P} = S_{N}$.

Reciprocally, if $S_{N} < \HH < S^{+}_{N}$, then $C(S^{+}_{N}\backslash O^{+}_{N}) \subset C(\HH\backslash O^{+}_{N}) \subset C(S_{N}\backslash O^{+}_{N})$ is an inclusion of braided commmutative Yetter--Drinfeld $O^{+}_{N}$-C*-algebras with $\alpha = \com_{O^{+}_{N}}\mid_{C(\HH\backslash O^{+}_{N})}$ denoting the ergodic action of Yetter--Drinfeld type on $C(\HH\backslash O^{+}_{N})$. Then computing the spectral spaces associated with the powers of the fundamental representtion of $O^{+}_{N}$ we have
\[
\TLJ_{k}(N^{1/2}) \into \F_{\alpha}(u^{\otimes k}) \into \P_{k}(S_{N-1} < S_{N})
\]
for each $k\in\N$. Since the collection of finite-dimensional Hilbert spaces spaces in the middle are compatible with any planar tangle since all the weak unitary tensor functor are endowed with a braided compatible collection and the morphisms interwtine those structures, then $\P_{\HH} := (\F_{\alpha}(u^{\otimes n}))_{n\in\N}$ yields an irreducible subfactor planar algebra of modulus $N^{1/2}$. From the injectivity of the construction, we have the one-to-one condition.
\end{proof}

\subsection*{Subfactor planar algebras as compact quantum groupoids}

Since any subfactor planar algebra gives a braided commutative Yetter--Drinfeld $O^{+}_{F}$-C*-algebra with ergodic $O^{+}_{F}$-action, thus using the  ergodicity of the action this Yetter--Drinfeld C*-algebra is endowed with a nice invariant state making possible the construction of a compact quantum transformation groupoid (see \cite{T23,ET16}). Considering all the subfactor planar algebras, we obtain a new class of examples of compact quantum transformation groupoids wich are not necessarily of quotient type coideal.

\begin{prop}
Given a subfactor planar algebra $\P$ of modulus $\delta\geq\sqrt{2}$ and any $F\in \GL(N,\C)$ satisfying $2\leq N\leq \delta^{2}$, $F\bar{F} = \Id_{N}$ and $\tr(F^{*}F) = \delta^{2}$. Then there is a unique (up equivalence) compact quantum transformation groupoid, denoted by $\mathfrak{G}(\P,F)$, with base C*-algebra given by $B^{(\P,F)}$. Moreover, for any morphism of subfactor planar algebras $\psi:\P^{1}\to\P^{2}$ of modulus $\delta$, there is a morphism of quantum groupoids $N_{\psi}:\mathfrak{G}(\P^{1},F) \to \mathfrak{G}(\P^{2},F)$ intertwing the base C*-algebras $B^{(\P^{1},F)}$ to $B^{(\P^{2},F)}$.
\end{prop}
\begin{proof}
Follows from Theorem~\ref{thm:functor_planar_YD}, Proposition~\ref{prop:functor_planar_morphism_YD}, \cite[Prop 3.3]{T23}, \cite[Thm 4.5]{T23} and \cite[Prop 4.11]{T23}.
\end{proof}

Moreover, thanks to the fully faithful condition of the functor obtained in Theorem~\ref{thm:embedding_general}, we could see subfactor planar algebras as special examples of compact quantum groupoids.

\section{An embedding of subfactor planar algebras into quantum $SU(2)$ homogeneous spaces}\label{sec:correspondence}

The ergodic actions of Yetter--Drinfeld type associated with a given subfactor planar algebra, by Theorem~\ref{thm:functor_planar_YD}, can be interpreted in terms of {\em transported actions} through a {\em monoidal equivalence} of compact quantum groups \cite[Def~3.1]{BDRV06}. This transport procedure for actions of compact quantum groups has been studied in \cite[Sec~7]{DRVV10} using an algebraic approach. However, in that work the construction was made without the use of the language of weak unitary tensor functors. Therefore, even though some of the results are well-known to experts, we decided to include a categorical approach of the transport procedure for completeness.

\subsection{Correspondence between the actions of monoidally equivalent quantum groups revisited}

Let $\G_{1}$ and $\G_{2}$ be two monoidally equivalent compact quantum groups and denoted by $\moeq: \G_{2} \moeqsym \G_{1}$ the monoidal equivalence $\moeq:\irr(\G_{2}) \to \irr(\G_{1})$ between $\G_{2}$ and $\G_{1}$ \cite[Def~3.1]{BDRV06}.

\subsubsection{Algebraic approach of the transport procedure}

Denote by $A(\moeq)$ the linking C*-algebra, by
\[
\theta_{\G_{2}}: A(\moeq)\to A(\moeq) \otimes C(\G_{2}) \quad \text{and} \quad {}_{\G_{1}}\theta: A(\moeq) \to C(\G_{1}) \otimes A(\moeq)
\]
the two pair of commuting actions arising from the monoidal equivalence $\moeq$ \cite[Thm~3.9 \& Prop~3.13]{BDRV06}. Sometimes we also use $\AA(\moeq)$ for denote the algebraic core of $A(\moeq)$. For any $x\in\irr(\G_{2})$, there is an unitary $X^{x}\in B(\h_{x},\h_{\moeq(x)}) \otimes A(\moeq)$ such that
\begin{equation*}
(\id \otimes \theta_{\G_{2}})(X^{x}) = X^{x}_{12}u^{x}_{13}, \qquad (\id \otimes {}_{\G_{1}}\theta)(X^{x}) = u^{\moeq(x)}_{12}X^{x}_{13}
\end{equation*}
and
\[
X^{x}_{13}X^{y}_{23}(T \otimes 1) = (\moeq(T) \otimes 1)X^{z}
\]
for all $T \in \mor_{\G_{2}}(z,x \otimes y)$. If we denote by $\delta_{x,\moeq(x)}:\h_{x}\to \h_{\moeq(x)} \otimes A(\moeq)$ the linear map given by $\delta_{x,\moeq(x)}(\xi) = X^{x}(\xi \otimes 1)$ for any $\xi \in \h_{x}$, then
\begin{equation*}
(\id \otimes \theta_{\G_{2}})\delta_{x,\moeq(x)} = (\delta_{x,\moeq(x)} \otimes \id)\delta_{x}, \qquad (\id \otimes {}_{\G_{1}}\theta)\delta_{x,\moeq(x)} = (\delta_{\moeq(x)} \otimes \id)\delta_{x,\moeq(x)}
\end{equation*}
for any $x\in\irr(\G_{2})$.

\begin{rem}
Let $v\in\rep(\G_{2})$. Considering a decomposition $v = \oplus_{z\prec v} z$ and denoting by $i_{z}\in\mor_{\G_{2}}(z,v)$ the isometries such that $\id_{v} = \sum_{z\prec v}i_{z}i^{*}_{z}$, set
\[
\delta_{v,\moeq(v)} := \sum_{z\prec v}(\moeq(i_{z}) \otimes \id)\delta_{z,\moeq(z)} i^{*}_{z}: \h_{v} \to \h_{\moeq(v)} \otimes A(\moeq).
\]
In particular, for $x,y\in\irr(\G_{2})$ it holds
\begin{align*}
\delta_{x\boxtimes y,\moeq(x\boxtimes y)}(\xi \otimes \eta) 
= X^{x}_{13}X^{y}_{23}(\xi \otimes \eta \otimes 1),
\end{align*}
for any $\xi\otimes\eta\in \h_{x}\otimes \h_{y}$.
\end{rem}

Given an action $\alpha: B\to B\otimes C(\G_{1})$, by \cite[Thm 7.3]{DRVV10}, the $*$-algebra
\begin{equation*}
B \overset{\alpha}{\boxtimes} A(\moeq) := \left\{a\in B\otimes A(\moeq) \mid (\alpha\otimes \id)(a) = (\id\otimes {}_{\G_{1}}\theta)(a)\right\}
\end{equation*}
is endowed with an action of $\G_{2}$ through the $*$-homomorphism $\tme{\moeq}{\alpha} := (\id \otimes \theta_{\G_{2}})|_{B \overset{\alpha}{\boxtimes} A(\moeq)}$. Moreover, the map $b \mapsto b \otimes 1_{A(\moeq)}$ is a unital C*-isomorphism between $B^{\G_{1}}$ and $(B \overset{\alpha}{\boxtimes} A(\moeq))^{\G_{2}}$. In particular, $\alpha$ is ergodic if and only if $\alpha^{\moeq}$ is ergodic.

\begin{defi}
The action $(B \overset{\alpha}{\boxtimes} A(\moeq),\tme{\moeq}{\alpha})$ is called the {\em transported action} of $(B,\alpha)$ along the monoidal equivalence $\moeq$.
\end{defi}

\begin{rem}
Considering the monoidal equivalence $\moeq^{-1}:\irr(\G_1)\to\irr(\G_2)$, the linking C*-algebra $A(\moeq^{-1})$ is generated by coefficients of unitary elements $Y^x\in \B(\h_{\moeq(x)},\h_{x}) \otimes A(\moeq^{-1})$ and there is two commuting ergodic actions
\[
\gamma_{\G_{1}}:A(\moeq^{-1}) \to A(\moeq^{-1}) \otimes C(\G_{1}), \qquad {}_{\G_{2}}\gamma:A(\moeq^{-1}) \to C(\G_{2}) \otimes A(\moeq^{-1})
\]
with
\[
(\id \otimes \gamma_{\G_{1}})(Y^{x}) = Y^{x}_{12}u^{\moeq(x)}_{13} \quad \text{and} \quad (\id \otimes {}_{\G_{2}}\gamma)(Y^{x}) = u^{x}_{12}Y^{x}_{13}.
\]
If we denote by $\delta_{\moeq(x),x}: \h_{\moeq(x)}\to \h_{x} \otimes A(\moeq^{-1})$ the linear map given by $\delta_{\moeq(x),x}(\eta) = Y^{x}(\eta \otimes 1)$ for any $\eta \in \h_{\moeq(x)}$, then
\begin{equation*}
(\id \otimes \gamma_{\G_{1}})\delta_{\moeq(x),x} = (\delta_{\moeq(x),x} \otimes \id)\delta_{\moeq(x)}, \qquad (\id \otimes {}_{\G_{2}}\gamma)\delta_{\moeq(x),x} = (\delta_{x} \otimes \id)\delta_{\moeq(x),x}
\end{equation*}
for any $x\in\irr(\G_{2})$.

By \cite[Prop~7.7]{DRVV10}, there is a $*$-isomorphism $\pi_{1}: C(\G_{1}) \to A(\moeq) \overset{\theta_{\G_{2}}}{\boxtimes} A(\moeq^{-1})$ such that $(\id \otimes \pi_{1})(u^{\moeq(x)}) = X^{x}_{12}Y^{x}_{13}$ and
\[
\pi_{\alpha}:=(\id \otimes \pi_{1})\alpha: B \to (B \overset{\alpha}{\boxtimes} A(\moeq)) \overset{\tme{\moeq}{\alpha}}{\boxtimes} A(\moeq^{-1})
\]
yields a $\G_{1}$-equivariant $*$-isomorphism that intertwines $\alpha$ and $\tme{\moeq^{-1}}{(\tme{\moeq}{\alpha})}$. Similarly, by \cite[Prop~7.6]{DRVV10}, there exist a $*$-isomorphism $\pi_{2}: C(\G_{2}) \to A(\moeq^{-1}) \overset{\gamma_{\G_{1}}}{\boxtimes} A(\moeq)$ such that $(\id \otimes \pi_{2})(u^{x}) = Y^{x}_{12}X^{x}_{13}$ and $\pi_{2}$ yields a $\G_{2}$-equivariant $*$-isomorphism that intertwines $\com_{\G_{2}}$ and $\tme{\moeq}{\gamma}_{\G_{1}}$. Moreover, since
\begin{align*}
(\id \otimes \pi_{1} \otimes \id)((\id \otimes {}_{\G_{1}}\theta)(X^{x})) & = (\id \otimes \pi_{1} \otimes \id)(u^{\moeq(x)}_{12}X^{x}_{13}) \\
& = (\id \otimes \pi_{1})(u^{\moeq(x)})_{123}X^{x}_{14} \\
& = X^{x}_{12}Y^{x}_{13}X^{x}_{14}, \\
& = X^{x}_{12}(\id \otimes \pi_{2})(u^{x})_{134} \\
& = (\id \otimes \id \otimes \pi_{2})(X^{x}_{12}u^{x}_{13}) \\
& = (\id \otimes \id \otimes \pi_{2})((\id \otimes \theta_{\G_{2}})(X^{x})),
\end{align*}
it holds
\[
(\id \otimes \pi_{1} \otimes \id)(\id \otimes {}_{\G_{1}}\theta) = (\id \otimes \id \otimes \pi_{2})(\id \otimes \theta_{\G_{2}}).
\]
\end{rem}

The preservation of the Yetter--Drinfeld type condition for actions of compact quantum groups in the algebraic transport procedure along a monoidal equivalence was first consider by J. Bichon in \cite[Prop~6.2]{B14}. Our next proposition shows that the braided commutative condition is also conserved.

First recall that since $(\AA(\moeq),\theta_{\G_{2}}$) is a Hopf-Galois extension of $\C$ over $\pol(\G_{2})$, there exist a bijective map called the {\em canonical Galois map} $\Gamma_{\G_{2}}: \AA(\moeq) \otimes \AA(\moeq) \to \AA(\moeq) \otimes \pol(\G_{2})$ given by
\[
\Gamma_{\G_{2}}(p \otimes p') = (p \otimes 1_{\G_{2}})\theta_{\G_{2}}(p')
\]
for all $p,p'\in\AA(\moeq)$. Consider then the {\em translation map} $\tau_{\G_{2}}: \pol(\G_{2}) \to \AA(\moeq) \otimes \AA(\moeq)$ given by
\[
\tau_{\G_{2}}(a) = \Gamma^{-1}_{\G_{2}}(1_{A(\moeq)} \otimes a),
\]
for all $a\in\pol(\G_{2})$.

\begin{nota}
The Sweedler type leg notation for the action ${}_{\G_{1}}\theta$ and the translation map $\tau_{\G_{2}}$ are given by
\[
p_{[-1]} \otimes p_{[0]} := {}_{\G_{1}}\theta(p) \qquad\text{and}\quad a^{\langle 1\rangle} \otimes a^{\langle 2\rangle} := \tau_{\G_{2}}(a)
\]
for all $p\in\AA(\moeq)$ and all $a\in\pol(\G_{2})$, respectively.
\end{nota}

\begin{prop}\label{transported_yd}
Let $\G_{1}$ and $\G_{2}$ be a two monoidally equivalent compact quantum groups through $\moeq:\irr(\G_{2})\to\irr(\G_{1})$ and let $(B,\lhd,\alpha)$ be a Yetter--Drinfeld $\G_{1}$-C*-algebra. There exist a Hopf $*$-algebra action $\lhd^{\moeq}: B \overset{\alpha}{\boxtimes} A(\moeq) \otimes \pol(\G_{2}) \to B \overset{\alpha}{\boxtimes} A(\moeq)$, defined by
\[
\left(\sum_{i} b_{i} \otimes p_{i}\right) \lhd^{\moeq} a = \sum_{i} (b_{i} \lhd S_{\G_{1}}(a^{\langle 1\rangle}_{[-1]})) \otimes a^{\langle 1\rangle}_{[0]}p_{i}a^{\langle 2\rangle},
\]
for all $\sum_{i} b_{i} \otimes p_{i} \in B \overset{\alpha}{\boxtimes} A(\moeq)$ and $a \in \pol(\G_{2})$, such that the tuple $(B \overset{\alpha}{\boxtimes} A(\moeq),\lhd^{\moeq},\tme{\moeq}{\alpha})$ yields a Yetter--Drinfeld $\G_{2}$-C*-algebra. Moreover, if the Yetter--Drinfeld $\G_{1}$-C*-algebra $(B,\lhd,\alpha)$ is braided commutative, then the Yetter--Drinfeld $\G_{2}$-C*-algebra $(B \overset{\alpha}{\boxtimes} A(\moeq),\lhd^{\moeq},\tme{\moeq}{\alpha})$ is braided commutative.
\end{prop}
\begin{proof}
This follows by straightforward verification.
\end{proof}

\begin{ex}\label{ex:quotient_type_yd_algebra_transported}
Let $\HH_{1} < \G_{1}$ be a quantum subgroup, the tuple $(C(\HH_{1}\backslash\G_{1}),\lhd_{\HH_{1}\backslash\G_{1}},\com_{\HH_{1}\backslash\G_{1}})$ is a braided commutative Yetter--Drinfeld ergodic $\G_{1}$-C*-algebra. Recall that if $\pi:C(\G_{1}) \to C(\HH_{1})$ denotes the unital C*-morphism comming from the quantum subgroup condition, the $*$-algebra
\[
A(\moeq)^{\HH_{1}} := \{p \in A(\moeq) \mid (\pi \otimes \id){}_{\G_{1}}\theta(p) = 1_{C(\HH_{1})} \otimes p \}
\]
is endowed with an action of $\G_{2}$ through the $*$-homomorphism $\theta_{\G_{2}}|_{A(\moeq)^{\HH_{1}}}$. Additionally, the Miyashita--Ulbrich action of $(\pol(\G_{2}),\com_{\G_{2}})$ on $A(\moeq)$ restricted to $A(\moeq)^{\HH_{1}}$, denoted by
\[
\lhd_{A(\moeq)^{\HH_{1}}}: A(\moeq)^{\HH_{1}} \otimes \pol(\G_{2}) \to A(\moeq)^{\HH_{1}}
\]
yields a Hopf $*$-algebra action on $A(\moeq)^{\HH_{1}}$. Thus, by \cite[Prop~7.7]{DRVV10}, the linear map
\[
\cou_{\G_{1}} \otimes \id: C(\HH_{1}\backslash\G_{1}) \overset{\com_{\HH_{1}\backslash\G_{1}}}{\boxtimes} A(\moeq) \cong A(\moeq)^{\HH_{1}}
\]
yields the unique $*$-isomorphism intertwining the ergodic actions $\com^{\moeq}_{\HH_{1}\backslash\G_{1}}$ and $\theta_{\G_{2}}|_{A(\moeq)^{\HH_{1}}}$. On the other hand, we have
\small
\begin{align*}
(\cou_{\G_{1}} \otimes \id)\left(\left(\sum_{i} b_{i} \otimes p_{i}\right) \lhd^{\moeq}_{\HH_{1}\backslash\G_{1}} a\right) & = \sum_{i}\cou_{\G_{1}}(b_{i} \lhd_{\HH_{1}\backslash\G_{1}} S_{\G_{1}}(a^{\langle 1 \rangle}_{[-1]}))a^{\langle 1 \rangle}_{[0]}p_{i}a^{\langle 2 \rangle} \\
& = a^{\langle 1 \rangle}\left(\sum_{i}\cou_{\G_{1}}(b_{i})p_{i}\right)a^{\langle 2 \rangle} \\
& = \left(\sum_{i}\cou_{\G_{1}}(b_{i})p_{i}\right) \lhd_{A(\moeq)^{\HH_{1}}} a
\end{align*}
\normalsize
for all $\sum_{i} b_{i}\otimes p_{i} \in C(\HH_{1}\backslash\G_{1}) \overset{\com_{\HH_{1}\backslash\G_{1}}}{\boxtimes} A(\moeq)$ and $a \in \pol(\G_{2})$. Then, it can be easily check that
\[
(C(\HH_{1}\backslash\G_{1}) \overset{\com_{\HH_{1}\backslash\G_{1}}}{\boxtimes} A(\moeq),\lhd^{\moeq}_{\HH_{1}\backslash\G_{1}},\com^{\moeq}_{\HH_{1}\backslash\G_{1}})
\]
is a braided commutative Yetter--Drinfeld ergodic $\G_{2}$-C*-algebra (see \cite[Exa~B.8]{FTW23}).
\end{ex}

\subsubsection{Categorical approach of the transport procedure}

We will now establish a Frobenius type reciprocity for actions which will enable us to understand the ergodic actions associated with subfactor planar algebras in the next section. All the proofs works fine without assuming the ergodicity condition on the compact quantum group actions, however as our primary focus is on ergodic actions, we confine our attention to this specific setting.

\begin{prop}[Frobenius type reciprocity]\label{prop:frob_type}
For any $x\in\irr(\G_{2})$ and any ergodic action $(B, \alpha)$ of $\G_{1}$ on a C*-algebra $B$, it holds
\begin{equation*}
\mor_{\G_{1}}(\moeq(x), \alpha)\cong \mor_{\G_{2}}(x,\tme{\moeq}{\alpha}),
\end{equation*}
isometrically.
\end{prop}
\begin{proof}
Given $T\in \mor_{\G_{1}}(\moeq(x), \alpha)$, consider the linear map
\begin{equation*}
\Phi_{x}(T) := (T\otimes\id)\delta_{x,\moeq(x)}: \h_{x}\to B\otimes A(\moeq).
\end{equation*}
We claim that $\Phi_{x}(T)\in\mor_{\G_{2}}(x,\tme{\moeq}{\alpha})$. Indeed, the equality
\begin{align*}
(\alpha \otimes \id)\Phi_{x}(T) & = (\alpha T \otimes \id)\delta_{x,\moeq(x)} = (T \otimes \id \otimes \id)(\delta_{\moeq(x)} \otimes \id)\delta_{x,\moeq(x)} \\
& = (T \otimes \id \otimes \id)(\id \otimes {}_{\G_{1}}\theta)\delta_{x,\moeq(x)} \\
& = (\id \otimes {}_{\G_{1}}\theta)(T \otimes \id)\delta_{x,\moeq(x)} \\
& = (\id \otimes {}_{\G_{1}}\theta)\Phi_{x}(T)
\end{align*}
implies that $\Phi_{x}(T)(\h_{x})\subset B \overset{\alpha}{\boxtimes} A(\moeq)$, and the assertion therefore follows from
\begin{align*}
\tme{\moeq}{\alpha}\Phi_{x}(T) & = (\id\otimes \theta_{\G_{2}})(T\otimes \id)\delta_{x,\moeq(x)} \\
& = (T\otimes \theta_{\G_{2}})\delta_{x,\moeq(x)} \\
& = ((T\otimes \id)\delta_{x,\moeq(x)} \otimes \id)\delta_{x} \\
& = (\Phi_{x}(T)\otimes \id)\delta_{x}.
\end{align*}

Conversely, given $T'\in\mor_{\G_{2}}(x,\tme{\moeq}{\alpha})$, by a similar verification than above
\[
(T' \otimes \id) \delta_{\moeq(x),x}: \h_{\moeq(x)} \to (B \overset{\alpha}{\boxtimes} A(\moeq)) \otimes A(\moeq^{-1})
\]
yields an element of $\mor_{\G_{1}}(\moeq(x),\tme{\moeq^{-1}}{(\tme{\moeq}{\alpha})})$. Consider the linear map
\begin{equation*}
\widehat{\Phi}_{x}(T') = \pi^{-1}_{\alpha}(T' \otimes \id) \delta_{\moeq(x),x}: \h_{\moeq(x)} \to B,
\end{equation*}
we claim that $\widehat{\Phi}_{x}(T')\in\mor_{\G_{1}}(\moeq(x), \alpha)$. Indeed,
\begin{align*}
\alpha\widehat{\Phi}_{x}(T') & = \alpha\pi^{-1}_{\alpha}(T' \otimes \id)\delta_{\moeq(x),x} \\
& = (\pi^{-1}_{\alpha} \otimes \id)\tme{\moeq^{-1}}{(\tme{\moeq}{\alpha})}(T' \otimes \id)\delta_{\moeq(x),x} \\
& = (\pi^{-1}_{\alpha} \otimes \id)(T' \otimes \id \otimes \id)(\delta_{\moeq(x),x} \otimes \id)\delta_{\moeq(x)}\\
& = (\widehat{\Phi}_{x}(T')\otimes \id)\delta_{\moeq(x)}.
\end{align*}
Finally, the result follows because we have on one hand
\begin{align*}
\widehat{\Phi}_{x}(\Phi_{x}(T)) & = \pi^{-1}_{\alpha}(\Phi_{x}(T) \otimes \id)\delta_{\moeq(x),x} \\
& = \pi^{-1}_{\alpha}(T \otimes \id \otimes \id)(\delta_{x,\moeq(x)} \otimes \id)\delta_{\moeq(x),x} \\
& = \pi^{-1}_{\alpha}(T \otimes \id \otimes \id)(\id \otimes \pi_{1})\delta_{\moeq(x)} \\
& = \pi^{-1}_{\alpha}(\id \otimes \pi_{1})(T \otimes \id)\delta_{\moeq(x)} \\
& = \pi^{-1}_{\alpha}(\id \otimes \pi_{1})\alpha T \\
& = T,
\end{align*}
for any $T\in \mor_{\G_{1}}(\moeq(x),\alpha)$, and on the other hand
\begin{align*}
\Phi_{x}(\widehat{\Phi}_{x}(T')) & = (\widehat{\Phi}_{x}(T') \otimes \id)\delta_{x,\moeq(x)} \\
& = (\pi^{-1}_{\alpha} \otimes \id)(T' \otimes \id \otimes \id)(\delta_{\moeq(x),x} \otimes \id)\delta_{x,\moeq(x)} \\
& = (\pi^{-1}_{\alpha} \otimes \id)(T' \otimes \id \otimes \id)(\id \otimes \pi_{2})\delta_{x} \\
& = (\pi^{-1}_{\alpha} \otimes \id)(\id \otimes \pi_{2})(T' \otimes \id)\delta_{x} \\
& = (\pi^{-1}_{\alpha} \otimes \id)(\id \otimes \pi_{2})\tme{\moeq}{\alpha} T' \\
& = (\pi^{-1}_{\alpha} \otimes \id)(\id \otimes \id \otimes \pi_{2})(\id \otimes \theta_{\G_{2}}) T' \\
& = (\pi^{-1}_{\alpha} \otimes \id)(\id \otimes \pi_{1} \otimes \id)(\id \otimes {}_{\G_{1}}\theta) T' \\
& = (\pi^{-1}_{\alpha} \otimes \id)(\id \otimes \pi_{1} \otimes \id)(\alpha \otimes \id) T' \\
& = T',
\end{align*}
for any $T'\in \mor_{\G_{2}}(x,\tme{\moeq}{\alpha})$. Finally, considering orthonormal basis $\{\xi_{i}\}$ and $\{\xi^{\moeq}_{i}\}$ of $\h_{x}$ and $\h_{\moeq(x)}$, respectively, and writting
\[
\delta_{x,\moeq(x)}(\xi_{j}) = X^{x}(\xi_{j} \otimes 1) = \sum_{j} \xi^{\moeq}_{i} \otimes X^{x}_{ij} \in \h_{\moeq(x)} \otimes A(\moeq),
\]
it follows
\[
\langle \Phi_{x}(T),\Phi_{x}(T') \rangle (1_{B} \otimes 1_{A(\moeq)}) = \sum_{i,i'}\left(T(\xi^{\moeq}_{i})T'(\xi^{\moeq}_{i'})^{*} \otimes \sum_{j}X^{x}_{ij}(X^{x}_{i'j})^{*}\right) = \langle T,T' \rangle 1_{B} \otimes 1_{A(\moeq)},
\]
for any $T,T' \in \mor_{\G_{1}}(\moeq(x),\alpha)$.
\end{proof}

Our aim now is to upgrade the previous statement, which was in terms of morphism spaces, into a statement at the level of weak unitary tensor functors. Observe that the functor $\F_{\alpha}\circ\moeq$ is always a weak unitary tensor functor on $\rep(\G_{2})$, so that it make sense to try to compare it to $\F_{\tme{\moeq}{\alpha}}$. As one may expect, these two functors turn out to be the same.

\begin{thm}\label{thm:categorical_transport}
Let $\G_{1}$ and $\G_{2}$ be a two monoidally equivalent compact quantum groups through $\moeq:\irr(\G_{2})\to\irr(\G_{1})$ and let $\alpha$ be an ergodic action of $\G_{1}$. Then, there is a natural equivalence between the weak unitary tensor functors $\F_{\alpha}\circ\moeq$ and $\F_{\tme{\moeq}{\alpha}}$.
\end{thm}
\begin{proof}
Using the description of spectral functors involving morphism spaces, Proposition~\ref{prop:frob_type} tells us that for all $x\in\irr(\G_{2})$,
\begin{equation*}
\xymatrix{
\F_{\alpha}(\moeq(x)) = \overline{\mor}_{\G_{1}}({\moeq(x)},\alpha)\ar[r]^-{\overline{\Phi}_{x}}_-{\cong} & \overline{\mor}_{\G_{2}}(x,\tme{\moeq}{\alpha}) = \F_{\tme{\moeq}{\alpha}}(x).
}
\end{equation*}
Now, using the explicit isomorphisms $\Phi_{x}: T\mapsto (T\otimes \id)\delta_{x,\moeq(x)}$, define the linear map
\[
\Phi_{v}:=\sum_{x\prec v}\F_{\tme{\moeq}{\alpha}}(i_{x})\Phi_{x}\F_{\alpha}(i^{*}_{x})
\]
for any $v=\oplus_{x\prec v}x$ with isometries $i_{x}\in\mor_{\G_{2}}(x,v)$ satisfying $\id_{v} = \sum_{x\prec v}i_{x}i^{*}_{x}$. We have
\begin{enumerate}
\item for each $v\in\rep(\G)$ and $T\in\mor_{\G_{1}}(\moeq(v),\alpha)$, it holds
\begin{align*}
\Phi_{v}(T) & = \sum_{x\prec v}\Phi_{x}(T\moeq(i_{x}))i^{*}_{x} \\
& = \sum_{x\prec v}(T\moeq(i_{x}) \otimes \id)\delta_{x,\moeq(x)}i^{*}_{x} \\
& = (T \otimes \id)\left(\sum_{x\prec v}(\moeq(i_{x})\otimes \id)\delta_{x,\moeq(x)}i^{*}_{x}\right) \\
& = (T \otimes \id)\delta_{v,\moeq(v)};
\end{align*}

\item for any $x,y\in\irr(\G)$ and $T_{1}\in\mor_{\G_{1}}(\moeq(x),\alpha)$, $T_{2}\in\mor_{\G_{1}}(\moeq(y),\alpha)$, it holds 
\begin{align*}
\iota_{x,y}(\Phi_{x}(T_{1}) \otimes \Phi_{y}(T_{2}))(\xi \otimes \eta) 
& = (T_{1} \otimes \id)(\delta_{x,\moeq(x)}(\xi))(T_{2} \otimes \id)(\delta_{y,\moeq(y)}(\eta)) \\
& = (T_{1} \otimes \id)(X^{x}(\xi \otimes 1))(T_{2} \otimes \id)(X^{y}(\eta \otimes 1)) \\
& = (\iota_{\moeq(x),\moeq(y)}(T_{1} \otimes T_{2}) \otimes \id)(X^{x}_{13}X^{y}_{23}(\xi \otimes \eta \otimes 1)) \\
& = (\iota_{\moeq(x),\moeq(y)}(T_{1} \otimes T_{2}) \otimes \id)(\delta_{x\boxtimes y,\moeq(x\boxtimes y)}(\xi \otimes \eta)) \\
& = \Phi_{x\boxtimes y}(\iota_{\moeq(x),\moeq(y)}(T_{1} \otimes T_{2}))(\xi \otimes \eta)
\end{align*}
for all $\xi\in H_{x}$, $\eta\in H_{y}$, i.e. the diagram
\[
\xymatrix{\mor_{\G_{1}}(\moeq(x),\alpha) \otimes \mor_{\G_{1}}(\moeq(y),\alpha)\ar[rr]^-{\iota_{\moeq(x),\moeq(y)}}\ar[d]_-{\Phi_{x} \otimes \Phi_{y}} && \mor_{\G_{1}}(\moeq(x \otimes y),\alpha)\ar[d]^-{\Phi_{x\boxtimes y}} \\ \mor_{\G_{2}}(x,\tme{\moeq}{\alpha}) \otimes \mor_{\G_{2}}(y,\tme{\moeq}{\alpha})\ar[rr]_-{\iota_{x,y}} && \mor_{\G_{2}}(x\boxtimes y,\tme{\moeq}{\alpha})}
\]
is commutative;

\item for any $S\in \mor_{\G_{2}}(x\boxtimes y, z)$ and $T \in \mor_{\G_{1}}({\moeq(x\boxtimes y)},\alpha)$, then
\begin{align*}
(\F_{\tme{\moeq}{\alpha}}(S)\Phi_{x\boxtimes y})(T) & = (T\otimes \id)\delta_{x\boxtimes y,\moeq(x\boxtimes y)}S^{*} \\
& =  (T\moeq(S^{*})\otimes \id)\delta_{z,\moeq(z)} \\
& = \Phi_{z}(T\moeq(S^{*})) \\
& = (\Phi_{z}\F_{\alpha}(\moeq(S)))(T),
\end{align*}
i.e. the diagram
\[
\xymatrix{\mor_{\G_{1}}(\moeq(x\boxtimes y),\alpha)\ar[rr]^-{\F_{\alpha}(\moeq(S))}\ar[d]_-{\Phi_{x\boxtimes y}} && \mor_{\G_{1}}({\moeq(z)},\alpha)\ar[d]^-{\Phi_{z}} \\ \mor_{\G_{2}}(x\boxtimes y,\tme{\moeq}{\alpha})\ar[rr]_-{\F_{\tme{\moeq}{\alpha}}(S)} && \mor_{\G_{2}}(z,\tme{\moeq}{\alpha})}
\]
is commutative;

\item for any $S'\in \mor_{\G_{2}}(z,x\boxtimes y)$, considering the projections $p_{z'}\in\mor_{\G_{2}}(x\boxtimes y,z')$ such that $x\otimes y = \oplus_{z'\prec x\boxtimes y} z'$, we have
\begin{align*}
\F_{\tme{\moeq}{\alpha}}(p_{z'})\F_{\tme{\moeq}{\alpha}}(S')\Phi_{z} & = \F_{\tme{\moeq}{\alpha}}(p_{z'}S')\Phi_{z} \\
& = \Phi_{z'}\F_{\alpha}(\moeq(p_{z'}S')) \\
& = \F_{\tme{\moeq}{\alpha}}(p_{z'})\Phi_{x\boxtimes y}\F_{\alpha}(\moeq(S')).
\end{align*}
Since $\sum_{z'\prec x\boxtimes y}p^{*}_{z'}p_{z'} = \id_{x\boxtimes y}$, we obtain $\F_{\tme{\moeq}{\alpha}}(S')\Phi_{z} = \Phi_{x\boxtimes y}\F_{\alpha}(\moeq(S'))$.
\end{enumerate}

Thus, the collection $\Phi = \{\Phi_{v}\}_{v \in \rep(\G_{2})}: \F_{\alpha}\circ\moeq \nt \F_{\tme{\moeq}{\alpha}}$ yields a natural equivalence of weak unitary tensor functors. 
\end{proof}

\begin{ex}
As an application, we obtain a categorical proof of \cite[Prop~7.5]{DRVV10}. Indeed, observe that $\F_{\com_{\G_{1}}} = \F_{\mathrm{forg}}:\rep(\G_{1})\to\mathrm{Hilb}_{f}$, then $\F_{\tme{\moeq}{\com}_{\G_{1}}} \simeq \F_{\mathrm{forg}}\circ\moeq$. Thus, following \cite[Exa~B.8]{FTW23}, there exists a unique C*-isomorphism
\[
C(\G_{1}) \overset{\com_{\G_{1}}}{\boxtimes} A(\moeq)\cong A(\moeq)
\]
intertwining the ergodic actions $\tme{\moeq}{\com}_{\G_{1}}$ and $\theta_{\G_{2}}$.
\end{ex}

Now, we show that the categorical transport procedure of actions is also compatible with the preservation of the (braided commutative) Yetter–Drinfeld type condition along a monoidal equivalence.

\begin{nota}
Let us introduce some notations that will be used in the next proposition. Given a monoidal equivalence $\moeq: \G_{2} \moeqsym \G_{1}$ and ireducible representations $x,y,z\in\irr(\G_{2})$, we will denote
\[
\mathfrak{u}_{x}: \overline{\moeq(x)} \to \moeq(\bar{x}), \qquad \moeq^{(2)}_{x,y}: \moeq(x) \otimes \moeq(y) \to \moeq(x \otimes y),
\]
and
\[
\moeq^{(3)}_{x,y,z} := \moeq^{(2)}_{x,y\boxtimes z}(\id_{x} \otimes \moeq^{(2)}_{y,z}) = \moeq^{(2)}_{x \boxtimes y,z}(\moeq^{(2)}_{y,z} \otimes \id_{z}): \moeq(x) \otimes \moeq(y) \otimes \moeq(z) \to \moeq(x \otimes y \otimes z) 
\]
for the canonical isomorphisms in $\rep(\G_{1})$ arising from the monoidal equivalence $\moeq$. These isomorphisms extend naturally to any object in $\rep(\G_{2})$, and will be used without further comment.
\end{nota}

\begin{prop}\label{thm:transport_yd_eq}
Let $\G_{1}$ and $\G_{2}$ be a two monoidally equivalent compact quantum groups through $\moeq:\irr(\G_{2})\to\irr(\G_{1})$ and let $(B,\lhd,\alpha)$ be a Yetter--Drinfeld $\G_{1}$-C*-algebra. Denote by $\Phi: \F_{\alpha}\circ\moeq \nt \varphi_{\alpha^{\moeq}}$ the natural equivalence of weak unitary tensor functors given by Theorem~\ref{thm:categorical_transport}, then the following diagram
\[
\xymatrix@C=10pc{
\F_{\alpha}(\moeq(v))\ar[r]^-{\F_{\alpha}(\moeq^{(3)}_{\bar{w},v,w}(\mathfrak{u}_{w} \otimes \id \otimes \id)){}^{\lhd}\mathcal{A}^{\moeq(w)}_{\moeq(v)}}\ar[d]_-{\Phi_{v}}^-{\cong} & \F_{\alpha}(\moeq(\bar{w} \boxtimes v \boxtimes w))\ar[d]\ar[d]^-{\Phi_{\bar{w} \boxtimes v \boxtimes w}}_-{\cong} \\
\F_{\alpha^{\moeq}}(v)\ar[r]_-{{}^{\lhd^{\moeq}}\mathcal{A}^{u}_{v}} & \F_{\alpha^{\moeq}}(\bar{w} \boxtimes v \boxtimes w)}
\]
commutes for any $v,w\in\rep(\G_{2})$.
\end{prop}
\begin{proof}
It is straightforward.
\end{proof}

\begin{thm}[Categorical transport procedure for Yetter--Drinfeld C*-algebras]\label{thm:categorical_transport_YD}
Let $\G_{1}$ and $\G_{2}$ be two monoidally equivalent compact quantum groups through $\moeq:\irr(\G_{2})\to\irr(\G_{1})$ and let $\F:\rep(\G_{1}) \to \hil_{f}$ be a weak unitary tensor functor. Then, $\F$ has a (resp. braided) compatible collection if and only if $\F\circ\moeq$ has a (resp. braided) compatible collection.
\end{thm}
\begin{proof}
It suffices to prove one direction, since the inverse of a monoidal equivalence is again a monoidal equivalence. Suppose that $\F$ is endowed with a (resp. braided) compatible collection
\[
\{\mathcal{A}^{w}_{v}:\F(v) \to \F(\bar{w} \boxtimes v \boxtimes w)\}_{v,w\in\rep(\G_{1})}.
\]
Thus, it is straightforward to verify that
\[
\left\{{}^{\moeq}\mathcal{A}^{w'}_{v'} := \F(\moeq^{(3)}_{\bar{w}',v',w'}(\mathfrak{u}_{w'} \otimes \id \otimes \id))\mathcal{A}^{\moeq(w')}_{\moeq(v')}\right\}_{v',w'\in\rep(\G_{2})}
\]
yields a (resp. braided) compatible collection for $\F\circ\moeq$.
\end{proof}

\subsection{Quantum $SU(2)$ homogeneous space associated with a subfactor planar algebra}

Given a subfactor planar algebra $\P$ of modulus $\delta$, and a matrix $F\in\GL(N,\C)$ satisfying $2\leq N\leq \delta^{2}$, $F\bar{F} = \Id_{N}$ and $\tr(F^{*}F) = \delta^{2}$, by Theorem~\ref{thm:functor_planar} and Theorem~\ref{thm:functor_planar_YD}, there exists a braided commutative Yetter--Drinfeld $O^{+}_{F}$-C*-algebra $(B^{(\P,F)},\lhd_{(\P,F)},\alpha_{(\P,F)})$ such that $B^{(\P,F)}_{k} = \bar{\P}_{k} \otimes (\C^{N})^{\otimes k}$ for each $k\in\N$. For any two matrix $F_{1}\in\GL(N_{1},\C)$, $F_{2}\in\GL(N_{2},\C)$ verifying $2\leq N_{i}\leq \delta^{2}$, $F_{i}\bar{F}_{i} = \Id_{N_{i}}$ and $\tr(F^{*}_{i}F_{i}) = \delta^{2}$, it is well known that $O^{+}_{F_{1}}$ and $O^{+}_{F_{2}}$ are monoidally equivalent compact quantum groups \cite[Thm 5.3]{BDRV06}, then it makes sense compare the two Yetter--Drinfeld structures through Theorem~\ref{thm:categorical_transport} and Theorem~\ref{thm:categorical_transport_YD}.

\begin{thm}\label{thm:monoidal_equivalence_unicity}
Let $\moeq:\irr(O^{+}_{F_{2}})\to\irr(O^{+}_{F_{1}})$ be a monoidal equivalence between $O^{+}_{F_{2}}$ and $O^{+}_{F_{1}}$, and let $(B_{i},\lhd_{i},\alpha_{i})$ denote the ergodic action of Yetter--Drinfeld type arising from the subfactor planar algebra $\P$ and the matrix $F_{i}$, for $i=1,2$. Then, there exits a unique C*-isomorphism
\[
B_{1} \overset{\alpha_{1}}{\boxtimes} A_{o}(F_{2},F_{1}) \to B_{2}
\]
intertwining the respective ergodic actions $\tme{\moeq}{\alpha}_{1}$ and $\alpha_{2}$, and the respective Hopf $*$-algebra actions $\lhd^{\moeq}_{1}$ and $\lhd_{2}$.
\end{thm}
\begin{proof}
Denote $\Phi:\F_{\alpha_{1}}\circ\moeq \to \F_{\tme{\moeq}{\alpha}_{1}}$ the natural equivalence given by Theorem~\ref{thm:categorical_transport}. For each $n\in\N$, consider the linear map $\psi_{n}$ defined by the composition
\[
\xymatrix{
\F_{\tme{\moeq}{\alpha}_{1}}((u_{F_{2}})^{\boxtimes n})\ar[rr]^-{\Phi^{-1}_{n}} && (\F_{\alpha_{1}}\circ\moeq)((u_{F_{2}})^{\boxtimes n}) = \F_{\alpha_{1}}((u_{F_{1}})^{\boxtimes n})\ar[r]^-{\id_{\P_{n}}} & \F_{\alpha_{2}}((u_{F_{2}})^{\boxtimes n}),
}
\]
where $\Phi_{n}:=\Phi_{(u_{F_{2}})^{\boxtimes n}}$, then
\begin{enumerate}
\item for each $T\in\mor_{O^{+}_{F_{2}}}(k,l)$,
\begin{align*}
\psi_{l}\F_{\tme{\moeq}{\alpha}_{1}}(T) & = \Phi^{-1}_{l}\F_{\tme{\moeq}{\alpha}_{1}}(T) = \F_{\alpha_{1}}(\moeq(T))\Phi^{-1}_{k} = \F_{\alpha_{2}}(T)\psi_{k};
\end{align*}

\item for each pair $k,l\in\N$,
\begin{align*}
\iota^{\alpha_{2}}_{k,l}(\psi_{k} \otimes \psi_{l}) & = \iota^{\alpha_{1}}_{k,l}(\Phi^{-1}_{k} \otimes \Phi^{-1}_{l})  = \Phi^{-1}_{k+l} \iota^{\tme{\moeq}{\alpha}_{1}}_{k,l} = \psi_{k+l}\iota^{\tme{\moeq}{\alpha}_{1}}_{k,l}.
\end{align*}
\end{enumerate}

Thus, by Proposition~\ref{prop:power_transformation}, there exist a unique natural equivalence $\Psi:\F_{\tme{\moeq}{\alpha}_{1}}\nt\F_{\alpha_{2}}$ satisfying $\Psi_{(u_{F_{2}})^{\boxtimes n}} = \psi_{n} = \Phi^{-1}_{n}$ for all $n\in\N$. By Tannaka--Krein reconstruction for equivariant morphism, Proposition~\ref{prop:categorical_intertwiner}, the unital C*-morphism $f: B_{1} \overset{\alpha_{1}}{\boxtimes} A_{o}(F_{2},F_{1}) \to B_{2}$ is given by
\small
\[
\bigoplus_{x\in\irr(O^{+}_{F_{2}})}\overline{\Psi}_{x} \otimes \id_{\h_{x}}: B_{1} \overset{\alpha_{1}}{\boxtimes} A_{o}(F_{2},F_{1}) \cong \bigoplus_{x\in\irr(O^{+}_{F_{2}})} \overline{\F_{\tme{\moeq}{\alpha}_{1}}(x)} \otimes \h_{x} \to \bigoplus_{x\in\irr(O^{+}_{F_{2}})} \overline{\F_{\alpha_{2}}(x)} \otimes \h_{x} \cong \B_{2}.
\]
\normalsize
Moreover, since
\[
\mathcal{A}^{u_{F_{i}}}_{u^{\boxtimes k}_{F_{i}}}(\P,F_{i}) = \delta Z^{\P}_{(I')^{k+2}_{k}}
\]
for $i = 1,2$ and any $k\in\N$, it holds
\[
\psi_{k+2}{}^{\lhd^{\moeq}_{1}}\mathcal{A}^{u_{F_{2}}}_{u^{\boxtimes k}_{F_{2}}} = \Phi^{-1}_{k+2}{}^{\lhd^{\moeq}_{1}}\mathcal{A}^{u_{F_{2}}}_{u^{\boxtimes k}_{F_{2}}} = \mathcal{A}^{u_{F_{1}}}_{u^{\boxtimes k}_{F_{1}}}(\P,F_{1})\Phi^{-1}_{k} = \mathcal{A}^{u_{F_{2}}}_{u^{\boxtimes k}_{F_{2}}}(\P,F_{2})\psi_{k}
\]
for all $k\in\N$. By Proposition~\ref{prop:power_transformation_YD}, it follows
\begin{equation*}
\Psi_{\bar{w} \boxtimes v \boxtimes w}{}^{\lhd^{\moeq}_{1}}\mathcal{A}^{w}_{v} = \mathcal{A}^{w}_{v}(\P,F_{2})\Psi_{v}, \quad\text{for all $v,w\in\rep(O^{+}_{F_{2}})$},
\end{equation*}
and then, by Proposition~\ref{prop:categorical_intertwiner_YD}, the C*-morphism $f$ yields a unital Yetter--Drinfeld $O^{+}_{F_{2}}$-C*-morphism which by definition intertwines the respective ergodic actions and Hopf $*$-algebra actions.
\end{proof}

We know that $SU_{q}(2) \cong O^{+}_{F_{q}}$ with
\[
F_{q} := \begin{pmatrix}0&|q|^{1/2}\\-\mathrm{sqn}(q)|q|^{-1/2}&0\end{pmatrix}\in\GL(2,\C),
\]
verifying $F_{q}\bar{F}_{q} = -\mathrm{sgn}(q)\Id_{2}$ and $\tr(F^{*}_{q}F_{q}) = |q^{-1}+q|$. For any $F\in\GL(N,\C)$ verifying $2\leq N\leq \delta^{2}$, $F\bar{F} = c\Id_{N}$ and $\tr(F^{*}F) = \delta^{2}$, we denote by $\moeq_{F}:O^{+}_{F} \moeqsym SU_{q}(2)$ the monoidal equivalence between $O^{+}_{F}$ and $SU_{q}(2)$ where $q$ is the unique parameter verifying $-c(q^{-1}+q) = \delta^{2}$. Then, the next result follows directly from Theorem~\ref{thm:monoidal_equivalence_unicity}.

\begin{prop}\label{prop:YD_planar_action}
For any subfactor planar algebra $\P$ of modulus $\delta$, there is a parameter $q \in [-1,0[$ such that $-(q^{-1}+q)=\delta^{2}$ and a unique (up to isomorphim) Yetter--Drinfeld $SU_{q}(2)$-C*-algebra
\[
(B^{\P}:=B^{(\P,F_{q})},\lhd_{\P}:=\lhd_{(\P,F_{q})},\alpha_{\P}:=\alpha_{(\P,F_{q})}),
\]
such that
\[
\mor_{SU_{q}(2)}(u^{\boxtimes k},\alpha_{\P}) \cong \bar{\P}_{k},
\]
for all $k\in\N$. Moreover, for any $F\in\GL(N,\C)$ satisfying $2\leq N\leq \delta^{2}$, $F\bar{F} = \Id_{N}$ and $\tr(F^{*}F) = \delta^{2}$, there exist a unique C*-isomorphism $g_{F}: B^{\P} \overset{\alpha_{\P}}{\boxtimes} A(\moeq_{F}) \to B^{(\P,F)}$ satisfying
\[
\alpha_{(\P,F)}\circ g_{F} = (g_{F} \otimes \id)\circ\tme{\moeq_{F}}{\alpha}_{\P}, \quad \lhd_{(\P,F)}\circ(g_{F} \otimes \id) = g_{F}\circ\lhd^{\moeq_{F}}_{\P}.
\]
\end{prop}

As a corollary, using the subfactor planar algebra associated with a finite index extremal subfactor (see Theorem~\ref{thm:jones}), a result of Pinzari and Roberts in \cite{PR10} is recovered.

\begin{cor}
Let $\mathcal{N}\subset\mathcal{M}$ be a proper inclusion of $\mathrm{II}_{1}$ factors with finite index. Then, there is a parameter $q\in[-1,0[$ such that $\llbracket 2\rrbracket_{q}=[\mathcal{M}:\mathcal{N}]$ and an ergodic action $(B,\alpha)$ of $SU_{q}(2)$, with morphism spaces given by
\[
\mor_{SU_{q}(2)}(u^{\boxtimes k},\alpha) \cong \overline{\mathcal{N}'\cap \mathcal{M}_{k-1}},
\]
for all $k\in\N$.
\end{cor}

Let $\delta\geq\sqrt{2}$ and $q \in [-1,0[$ such that $-(q^{-1}+q)=\delta^{2}$. Denote by $(B^{\bullet},\lhd_{\bullet},\alpha_{\bullet})$ the braided commutative Yetter--Drinfeld $SU_{q}(2)$-C*-algebra arising from the subfactor planar algebra $\TLJ(\delta)$. For any subfactor planar algebra $\P$ of modulus $\delta$ there is a unital Yetter--Drinfeld $SU_{q}(2)$-C*-morphism denoted by $f_{\P}: (B^{\bullet},\lhd_{\bullet},\alpha_{\bullet}) \to (B^{\P},\lhd_{\P},\alpha_{\P})$ with associated natural morphism denoted by $\psi^{\P}: \F^{(\TLJ(\delta),F_{q})} \nt \F^{(\P,F_{q})}$. All this structures arise from the canonical inclusion $\TLJ(\delta) \into \P$. Then, Theorem~\ref{thm:embedding_general} and Proposition~\ref{prop:YD_planar_action} allow to state our main theorem in this section, which established the more refined equivalence of categories (2) $\Leftrightarrow$ (3) in Theorem~\ref{thm:intro}.

\begin{thm}
Let $\delta\geq\sqrt{2}$ and $q \in [-1,0[$ such that $-(q^{-1}+q)=\delta^{2}$. There exists a well defined fully faithful functor $\Pi$ from the category $\mathrm{SPA}_{\delta}$ of subfactor planar algebras of modulus $\delta$ to the coslice category $\mathcal{YD}^{\bullet}_{\mathrm{bc}}(SU_{q}(2))$ of braided commutative Yetter--Drinfeld ergodic $SU_{q}(2)$-C*-algebras given in objects by
\[
\Pi(\P) = (B^{\P},\lhd_{\P},\alpha_{\P},f_{\P})
\]
for each subfactor planar algebra $\P$ of modulus $\delta$, and in morphims by a Yetter--Drinfeld $SU_{q}(2)$-C*-morphism $\Pi(\psi): (B^{\P^{1}},\lhd_{\P^{1}},\alpha_{\P^{1}}) \to (B^{\P^{2}},\lhd_{\P^{2}},\alpha_{\P^{2}})$ satisfying $\Pi(\psi)f_{\P^{1}} = f_{\P^{2}}$, i.e. ensuring that the following diagram commutes
\[
\xymatrix{
(B^{\P^{1}},\lhd_{\P^{1}},\alpha_{\P^{1}})\ar[rr]^-{\Pi(\psi)} && (B^{\P^{2}},\lhd_{\P^{2}},\alpha_{\P^{2}}) \\
& (B^{\bullet},\lhd_{\bullet},\alpha_{\bullet})\ar[lu]^-{f_{\P^{1}}}\ar[ru]_-{f_{\P^{2}}} &
},
\]
for each morphism of subfactor planar algebras $\psi: \P^{1} \to \P^{2}$.

Moreover, for any matrix $F\in\GL(N,\C)$ satisfying $2\leq N\leq \delta^{2}$, $F\bar{F} = \Id_{N}$ and $\tr(F^{*}F) = \delta^{2}$, there is an equivalence of categories $\mathcal{L}_{F}: \mathcal{YD}^{\bullet}_{\mathrm{bc}}(SU_{q}(2)) \to \mathcal{YD}^{\bullet}_{\mathrm{bc}}(O^{+}_{F})$ such that the fully faithful functor $\Pi_{F}: \mathrm{SPA}_{\delta} \to \mathcal{YD}^{\bullet}_{\mathrm{bc}}(O^{+}_{F})$ factorizes through $\mathcal{YD}^{\bullet}_{\mathrm{bc}}(SU_{q}(2))$ via a natural equivalence
\[
\Pi_{F} \simeq \mathcal{L}_{F}\circ\Pi.
\]
\end{thm}

\begin{defi}
The essential image subcategory in $\mathcal{YD}^{\bullet}_{\mathrm{bc}}(SU_{q}(2)))$ of the fully faithful functor $\Pi$ will be called {\em the category of planar-type braided commutative Yetter--Drinfeld C*-algebras over $SU_{q}(2)$}.
\end{defi}

\appendix

\section{Complements on weak unitary tensor functors and Tannaka--Krein duality}\label{appendix:weakfunctors}

\subsection{Equivalences of condition \ref{cond:3}}

The following results are well known to experts but we do not find any explicit arguments in the literature. For the convenience of the reader we include the details here.

For each $v,w\in\rep(\G)$, let $\iota_{v,w}: \F(v)\otimes\F(w) \to \F(v \boxtimes w)$ be the isometric embedding associated with a weak unitary tensor functor $\F$ on $\rep(\G)$. For each $X\in\F(v)$, we put
\[
\lop^{v,w}_{X}: \F(w) \to \F(v \boxtimes w), \quad Y \mapsto \iota_{v,w}(X \otimes Y) .
\]

\begin{prop}
Let $v,w,w'\in\rep(\G)$. The following statements are equivalent:
\begin{enumerate}[label=\textup{(\roman*)}]
\item\label{item:adjoint_S} for each $X\in\F(v)$, we have
\begin{equation*}
\iota_{w,w'}((\lop^{v,w}_{X})^{*} \otimes \id) = (\lop^{v,w \boxtimes w'}_{X})^{*}\iota_{v \boxtimes w,w'};
\end{equation*}

\item\label{item:only_isometries} we have
\[
\iota^{*}_{v \boxtimes w,w'}\iota_{v,w \boxtimes w'} = (\iota_{v,w} \otimes \id)(\id \otimes \iota^{*}_{w,w'});
\]

\item\label{item:projections} we have
\[
P_{v,w,w'} = P_{v,w \boxtimes w'}P_{v \boxtimes w,w'} = P_{v \boxtimes w,w'}P_{v,w \boxtimes w'}
\]
where $P_{v,w \boxtimes w'}$, $P_{v \boxtimes w,w'}$ and $P_{v,w,w'}$ are the range projection of the maps $\iota_{v,w \boxtimes w'}$, $\iota_{v \boxtimes w,w'}$, and
\[
\iota_{v,w,w'} := \iota_{v \boxtimes w,w'}(\iota_{v,w} \otimes \id_{\F(w')}) = \iota_{v,w \boxtimes w'}(\id_{\F(v)} \otimes \iota_{w,w'}),
\]
respectively.
\end{enumerate}
\end{prop}
\begin{proof}
Fix $v,w,w'\in\rep(\G)$, hence by the adjoint version of the condition \ref{item:adjoint_S}, it follows
\begin{align*}
\iota^{*}_{v \boxtimes w,w'}\iota_{v,w \boxtimes w'}(X \otimes Y) & = \iota^{*}_{v \boxtimes w,w'}\lop^{v,w \boxtimes w'}_{X}(Y) \\
& = (\lop^{v,w}_{X} \otimes \id)\iota^{*}_{w,w'}(Y) \\
& = (\iota_{v,w} \otimes \id)(\id \otimes \iota^{*}_{w,w'})(X \otimes Y)
\end{align*}
for all $X\in\F(v)$ and $Y\in\F(w \otimes w')$, which give the condition \ref{item:only_isometries}. Then, using this condition, it holds
\begin{align*}
P_{v,w,w'} & = \iota_{v,w,w'}\iota^{*}_{v,w,w'} \\
& = \iota_{v \boxtimes w,w'}(\iota_{v,w} \otimes \id)(\iota_{v,w \boxtimes w'}(\id \otimes \iota_{w,w'}))^{*} \\
& = \iota_{v \boxtimes w,w'}(\iota_{v,w} \otimes \id)(\id \otimes \iota^{*}_{w,w'})\iota^{*}_{v,w \boxtimes w'} \\
& = \iota_{v \boxtimes w,w'}\iota^{*}_{v \boxtimes w,w'}\iota_{v,w \boxtimes w'}\iota^{*}_{v,w \boxtimes w'} \\
& = P_{v \boxtimes w,w'}P_{v,w \boxtimes w'},
\end{align*}
which gives the condition \ref{item:projections}. Finally, a proof of the fact that the statement \ref{item:projections} implies the statement \ref{item:adjoint_S} was already given in \cite[App~A.1]{FTW23}.
\end{proof}

Now, for each $Y \in \F(w)$, we put
\[
\rop^{v,w}_{Y}: \F(v) \to \F(v \boxtimes w), \quad X \mapsto \iota_{v,w}(X \otimes Y).
\]

\begin{cor}
The following statements are equivalent:
\begin{enumerate}[label=\textup{(\roman*)}]
\item\label{item:usual_to_spectral} For any $v,v',w\in\rep(\G)$, we have
\begin{equation*}
\iota_{v,v'}(\id \otimes (\rop^{v',w}_{Y})^{*}) = (\rop^{v \boxtimes v',w}_{Y})^{*}\iota_{v,v' \boxtimes w},
\end{equation*}
for each $Y \in \F(w)$;

\item\label{item:usual_to_use} For any $v,w,w'\in\rep(\G)$, we have
\begin{equation*}
\iota_{w,w'}((\lop^{v,w}_{X})^{*} \otimes \id) = (\lop^{v,w \boxtimes w'}_{X})^{*}\iota_{v \boxtimes w,w'},
\end{equation*}
for each $X\in\F(v)$.
\end{enumerate}
\end{cor}
\begin{proof}
Notice that the condition \ref{item:usual_to_spectral} is equivalent to the condition
\[
\iota^{*}_{v,v' \boxtimes w}\iota_{v \boxtimes v',w} = (\id \otimes \iota_{v',w})(\iota^{*}_{v,v'} \otimes \id),
\]
for any $v,v',w\in\rep(\G)$. Considering the adjoint of the equality, the last condition is equivalent to the condition
\[
\iota^*_{v \boxtimes w,w'}\iota_{v,w \boxtimes w'} = (\iota_{v,w} \otimes \id)(\id \otimes \iota^{*}_{w,w'}),
\]
for any $v,w,w'\in\rep(\G)$. Then, by the proposition above, the equivalence holds.
\end{proof}

\subsection{Proof of Theorem~\ref{thm:tkergodic}}

For the sake of clarity, we will split the proof of our theorem into two parts. The first part is the existence of the weak unitary tensor functor meaning that we have to extend the construction to all finite-dimensional representations of $\G$. Since any such representation splits into a direct sum of irreducible representations, it should be sufficient to be able to extend the construction to irreducible representations. Similar to the proof of \cite[Thm~3.4]{FTW23}, a result of Neshveyev in \cite{N14} makes that precisely. 

\begin{proof}[Proof of Theorem~\ref{thm:tkergodic}, first part]

The same proof of the first part of \cite[Thm~3.4]{FTW23} works here. For completeness, we briefly recall the construction of the family $(K_{x})_{x\in\irr(\G)}$ and the maps $\nes$ satisfying the conditions of \cite[Prop~4.1]{N14}. Let $u^{x}$ be a representative of $x\in\irr(\G)$ and let $k_{x}$ be an integer such that $u^{x}$ is a subrepresentation of $u^{\boxtimes k_{x}}$. Then, there exists an intertwiner $P_{x}\in\mor_{\G}(k_{x},k_{x})$ such that $P_{x}\in \B(\h^{\otimes k_{x}}_{u})$ is an orthogonal projection and the subrepresentation $(P_{x}\otimes\id)u^{\boxtimes k_{x}}$ is equivalent to $u^{x}$. Moreover $\varphi(P_{x})$ defines an orthogonal projection on the Hilbert space $K_{k_{x}}$ and we set
\begin{equation*}
K_{x} := \varphi(P_{x})(K_{k_{x}}).
\end{equation*}

Now let us construct the morphism $\nes(T)$ for a given $T\in\mathrm{Mor}_{\mathbb{G}}(x\boxtimes y, z)$. Fix for each $x\in\irr(\G)$ an isometric embedding $\omega_{x}: \h_{x}\to \h^{\otimes k_{x}}_{u}$ such that $\omega_{x}\omega_{x}^{*} = P_{x}$. Define
\begin{equation*}
\nes(T) := \varphi(\omega_{z}T(\omega_{x}\otimes \omega_{y})^{*})\left(\iota_{k_{x},k_{y}}\right)_{\mid K_{x}\otimes K_{y}}: K_{x}\otimes K_{y}\to K_{z}.
\end{equation*}
\end{proof}

The second part of Theorem~\ref{thm:tkergodic} is the description of the C*-algebra $B$ and its action. To prove it, let us first recall how this C*-algebra is constructed in \cite{PR07}. It is enough to describe the core $\BB$ of $B$, and this is done as follows:
\begin{enumerate}
\item As a linear space,
\begin{equation*}
\BB = \bigoplus_{x\in\irr(\G)} \bar{K}_{x} \otimes \h_{x}
\end{equation*}
and the action is given on each summand by
\[
\alpha_{\mid \bar{K}_{x}\otimes \h_{x}} = \id_{\bar{K}_{x}}\otimes\delta_{u^{x}}.
\]

\item For each $v\in\rep(\G)$, there exists an element $Y^{v}\in\B(\h_{v},\F(v))\otimes\BB$ such that
\begin{equation*}
Y^{w}(T \otimes 1) = (\F(T) \otimes 1)Y^{v},
\end{equation*}
for all $T\in\mor_{\G}(v, w)$. Moreover, for any $x\in\irr(\G)$,
\[
(\omega_{\eta\xi}\otimes \id)(Y^{x}) = \bar{\eta}\otimes \xi,
\]
for all $\xi\in\h_{x}$ and all $\eta\in K_{x}$ (see the discussions around \cite[Equality (8.1)]{PR07}). 

\item For each pair $v,w\in\rep(\G)$, it holds
\[
(\omega_{\iota_{v,w}(\eta \otimes \nu),\xi \otimes \zeta} \otimes \id)(Y^{v \boxtimes w}) = (\omega_{\eta\xi} \otimes \id)(Y^{v})(\omega_{\nu\zeta} \otimes \id)(Y^{w})
\]
for all $\xi\in\h_{v}$, $\zeta\in\h_{w}$ and all $\eta\in \F(v)$, $\nu\in \F(w)$.

\item For each $v\in \rep(\G)$,
\[
(\id \otimes *)(Y^{\bar{v}})(j_{v} \otimes 1) = ((J^{*}_{v})^{-1} \otimes 1)Y^{v},
\]
where $j_{v}: \h_{v} \to \bar{\h}_{v}$ is the anti-linear invertible map satisfying
\[
\langle j_{v}(\xi), \bar{\xi'} \rangle = \langle \bar{R}_{v}(1), \xi\otimes\bar{\xi'} \rangle,
\]
for any $\xi,\xi'\in\h_{v}$, and $J_{v}: \F(v) \to \F(\bar{v})$ is the anti-linear invertible map satisfying
\begin{equation*}
\langle J_{v}(\eta) | \zeta \rangle = \langle \iota_{\bar{v},v}^{*}\F(R_{v})(1) | \zeta\otimes\eta \rangle,
\end{equation*}
for any $\eta\in\F(v)$, $\zeta\in\F(\bar{v})$ (see the discussions around \cite[Equality (8.2)]{PR07}). In particular, for each $k\in\N^{*}$, since there is a unitary intertwiner $T^{\otimes k}_{F}\in\mor_{\G}(u^{\boxtimes k},\overline{u^{\boxtimes k}})$, thus
\[
Y^{\overline{u^{\boxtimes k}}}(T^{\otimes k}_{F} \otimes 1) = (\F(T^{\otimes k}_{F}) \otimes 1)Y^{u^{\boxtimes k}}.
\]
Using the identities $j_{u^{\boxtimes k}} = T^{\otimes k}_{F}j_{k}$, $J_{u^{\boxtimes k}} = \F(T^{\otimes k}_{F})J_{k}$ and $J^{2}_{k} = \id_{K_{k}}$, it follows
\begin{align*}
(\id \otimes *)(Y^{u^{\boxtimes k}})(j_{k} \otimes 1) & = (\F(T^{\otimes k}_{F})^{*} \otimes 1)(\id \otimes *)(Y^{\overline{u^{\boxtimes k}}})(j_{u^{\boxtimes k}} \otimes 1) \\
& = (\F(T^{\otimes k}_{F})^{*} \otimes 1)((J^{*}_{u^{\boxtimes k}})^{-1} \otimes 1)Y^{u^{\boxtimes k}} \\
& = (J^{*}_{k} \otimes 1)Y^{u^{\boxtimes k}}.
\end{align*}
\end{enumerate} 

We can now complete the proof of Theorem~\ref{thm:tkergodic}.

\begin{proof}[Proof of Theorem~\ref{thm:tkergodic}, second part]
The statement of the theorem defines a universal $*$-algebra $\BB'$ of which $B$ is the universal completion. We will therefore prove that the algebraic core $\BB$ of the action described above is isomorphic to $\BB'$. For $k\in\mathbb{N}$, write $Y^{(k)} = Y^{u^{\boxtimes k}}$ and observe that they satisfy all the conditions of Theorem~\ref{thm:tkergodic}, so that there is a surjective $*$-homomorphism $\pi: \BB' \to \BB$ sending $(\omega\otimes\id)X^{(k)}$ to $(\omega\otimes\id)Y^{(k)}$ for all $\omega\in \B(\h^{\otimes k}_{u}, K_{k})^{*}$. Our task is therefore to prove the injectivity of $\pi$. For each $x\in\irr(\G)$ such that $u^{x}$ is a subrepresentation of $u^{\boxtimes k}$, we denote by $P^{(k)}_{x}\in\mor_{\G}(k, k)$ an intertwiner such that the map $P_{x}^{(k)}\in \B(\h^{\otimes k}_{u})$ is an orthogonal projection and the subrepresentation $(P_{x}^{(k)}\otimes\id)u^{\boxtimes k}$ is equivalent to $u^{x}$. It follows from condition \ref{con:intertwiners} in the statement of the theorem that
\begin{equation*}
X^{(k)} = \bigoplus_{u^{x}\prec u^{\boxtimes k}}(\varphi(P_{x}^{(k)}) \otimes 1)X^{(k)}(P_{x}^{(k)} \otimes 1).
\end{equation*}
If $i: K_{x} \into K_{k}$ denotes the inclusion and $\omega_{x}: \h_{x} \to \h^{\otimes k}_{u}$ denotes the isometry arising from the containment $u^{x} \prec u^{\boxtimes k}$, we set
\begin{equation*}
X^{x} := (i^{*}\varphi(P_{x}^{(k)}) \otimes 1)X^{(k)}(P_{x}^{(k)}\omega_{x} \otimes 1) \in \B(\h_{x},K_{x}) \otimes \BB,
\end{equation*}
Moreover, using condition \ref{con:tensor} in the statement, we see that the definition of $X^{x}$ does not depend on the choice of $k$. As a consequence, $\BB'$ is spanned by $\{(\omega\otimes\id)X^{x}: \omega\in\B(\h_{x},K_{x})^{*}, x\in\irr(\G)\}$, a set which is itself spanned by
\begin{equation*}
\{(\omega_{\eta_{j}\xi_{i}}\otimes\id)X^{x} \mid (i, j)\in I\times J, x\in\irr(\G)\},
\end{equation*}
where $(\xi_{i})_{i\in I}$ and $(\eta_{j})_{j\in J}$ are orthonormal basis of $\h_{x}$ and $K_{x}$ respectively. To conclude, observe that because $(\omega_{\xi_{i}\eta_{j}}\otimes\id)Y^{x} = \bar{\xi}_{i}\otimes\eta_{j}$, these coefficients are linearly independent. In other words, $\pi$ sends a generating family to a linearly independent family, hence it is injective and the proof is complete.
\end{proof}

\subsection{Combinatorial natural morphisms}

Since we are going to deal mainly with weak unitary tensor functors on $\rep(O^{+}_{F})$ constructed using Theorem~\ref{thm:tkergodic}, the following propositions will be useful.

\begin{prop}\label{prop:power_transformation_proved}
Let $\F_{1},\F_{2}: \rep(\G) \to \hil_{f}$ be two weak unitary tensor functors and let $\psi_{n}:\F_{1}(u^{\boxtimes n}) \to \F_{2}(u^{\boxtimes n})$ be maps for all $n\in\N$. For all $k,l\in\N$, $x \in \F_{i}(u^{\boxtimes k})$ and $y\in\F_{i}(u^{\boxtimes l})$, denote by $\lop^{k,l}_{x}$ and $\rop^{k,l}_{y}$ the linear maps $\lop^{u^{\boxtimes k},u^{\boxtimes l}}_{x}$ and $\rop^{u^{\boxtimes k},u^{\boxtimes l}}_{y}$ associated with the weak unitary tensor functor $\F_{i}$, respectively. Assume that the collection $\{\psi_{n}\}_{n\in\N}$ satisfy
\begin{enumerate}[label=\textup{(N\arabic*)}]
\item\label{item:power1} each $\psi_{n}$ is a linear map and $\psi_{0}=\id_{\C}$;
\item\label{item:power2} $\psi_{l}\F_{1}(T) = \F_{2}(T)\psi_{k}$, for any $T\in\mor_{\G}(k,l)$;
\item\label{item:power3} $\psi_{k+l}\iota^{1}_{k,l} = \iota^{2}_{k,l}(\psi_{k} \otimes \psi_{l})$, for any pair $k,l\in\N$;
\item\label{item:power4} $\psi_{k}(\rop^{k,l}_{b})^{*} = (\rop^{k,l}_{\psi_{l}(b)})^{*}\psi_{k+l}$, for any $k,l \in\N$, $b \in \F_{1}(u^{\boxtimes l})$,
\end{enumerate}
Then, there exits a natural morphism $\Psi:\F_{1}\nt\F_{2}$ verifying $\Psi_{u^{\boxtimes n}} = \psi_{n}$ for all $n\in\N$. In particular, if the collection $\{\psi_{n}\}_{n\in\N}$ satisfy also
\begin{enumerate}[label=\textup{(N5)}]
\item\label{item:power5} $\psi_{l}(\lop^{k,l}_{a})^{*} = (\lop^{k,l}_{\psi_{k}(a)})^{*}\psi_{k+l}$, for any $k,l \in\N$, $a \in \F_{1}(u^{\boxtimes k})$,
\end{enumerate}
then the natural morphism $\Psi:\F_{1}\nt\F_{2}$ verify the condition~\eqref{eq:natural_modular_preserving}. Moreover, in any case, $\Psi$ yields a natural equivalence if and only if each $\psi_{n}$ is a unitary isomorphism.
\end{prop}
\begin{proof}
For each $x\in\irr(\G)$, there exists $k_{x}\in\N$ such that $u^{x}\prec u^{\boxtimes k_{x}}$ through an isometric embedding $\omega_{x}\in\mor_{\G}(x,u^{k_{x}})$, then set
\begin{equation*}\label{eq:definition_natural}
\Psi_{x} := \F_{2}(\omega^{*}_{x})\psi_{k_{x}}\F_{1}(\omega_{x}) \in \B(\F_{1}(x),\F_{2}(x)).
\end{equation*}
Notice that
\[
\F_{2}(\omega_{x})\Psi_{x} = \F_{2}(\omega_{x}\omega^{*}_{x})\psi_{k_{x}}\F_{1}(\omega_{x}) = \psi_{k_{x}}\F_{1}(\omega_{x}\omega^{*}_{x})\F_{1}(\omega_{x}) = \psi_{k_{x}}\F_{1}(\omega_{x}),
\]
\begin{equation}\label{eq:condition_1}
\Psi^{*}_{x}\Psi_{x} = \F_{1}(\omega^{*}_{x})\psi^{*}_{k_{x}}\psi_{k_{x}}\F_{1}(\omega_{x}) \quad\text{and}\quad \Psi_{x}\Psi^{*}_{x} = \F_{2}(\omega^{*}_{x})\psi_{k_{x}}\psi^{*}_{k_{x}}\F_{2}(\omega_{x}),
\end{equation}
for any $x\in\irr(\G)$. Moreover, for any $T\in\mor_{\G}(x,y)$, it holds
\begin{align*}
\Psi_{y}\F_{1}(T) & = \F_{2}(\omega^{*}_{y})\psi_{k_{y}}\F_{1}(\omega_{y}T\omega^{*}_{x})\F_{1}(\omega_{x}) \\
& = \F_{2}(\omega^{*}_{y})\F_{2}(\omega_{y}T\omega^{*}_{x})\psi_{k_{x}}\F_{1}(\omega_{x}) \\
& = \F_{2}(T)\Psi_{x}.
\end{align*}

Now, for any $v\in\rep(\G)$ such that $v=\oplus_{x\prec v}x$ with isometries $i_{x}\in\mor_{\G}(x,v)$ satisfying $\id_{v} = \sum_{x\prec v} i_{x}i^{*}_{x}$, define the linear map
\[
\Psi_{v} := \sum_{x\prec v}\F_{2}(i_{x})\Psi_{x}\F_{1}(i^{*}_{x}) \in \B(\F_{1}(v),\F_{2}(v)).
\]
Notice that since $i^{*}_{x}i_{x'} = 0$ for any $x,x'\prec v$ such that $x \neq x'$, it follows
\begin{equation}\label{eq:condition_2}
\Psi^{*}_{v}\Psi_{v} = \sum_{x\prec v} \F_{1}(i_{x})\Psi^{*}_{x}\Psi_{x}\F_{1}(i^{*}_{x}) \quad\text{and}\quad \Psi_{v}\Psi^{*}_{v} = \sum_{x\prec v} \F_{2}(i_{x})\Psi_{x}\Psi^{*}_{x}\F_{2}(i^{*}_{x}),
\end{equation}
for any $v\in\rep(\G)$. Moreover, fixed $n\in\N$, since the equality $\F_2(\omega^{*}_{x})\psi_{n}\F_{1}(\omega_{x'}) = 0$ holds for any $x,x'\prec u^{\boxtimes n}$ such that $x \neq x'$, it holds
\begin{align*}
\Psi_{u^{\boxtimes n}} = \sum_{x\prec u^{\boxtimes n}}\F_{2}(\omega_{x})\Psi_{x}\F_{1}(\omega^{*}_{x}) = \sum_{x\prec u^{\boxtimes n}}\F_{2}(\omega_{x}\omega^{*}_{x})\psi_{n}\F_{1}(\omega_{x} \omega^{*}_{x}) = \psi_{n}.
\end{align*}
Additionally:
\begin{enumerate}
\item for any $S\in \mor_{\G}(x\boxtimes y, z)$ and any $S'\in \mor_{\G}(z,x\boxtimes y)$, by condition~\ref{item:power2},
\begin{align*}
\F_{2}(S)\Psi_{x\boxtimes y} & = \sum_{z'\prec x\boxtimes y}\F_{2}(S i_{z'})\Psi_{z'}\F_{1}(i^{*}_{z'}) \\
& = \sum_{z'\prec x\boxtimes y}\Psi_{z}\F_{1}(S i_{z'})\F_{1}(i^{*}_{z'}) \\
& = \Psi_{z}\F_{1}(S),
\end{align*}
and
\begin{align*}
\F_{2}(S')\Psi_{z} & = \sum_{z'\prec x\boxtimes y}\F_{2}(i_{z'})\F_{2}(i^{*}_{z'}S')\Psi_{z} \\
& = \sum_{z'\prec x\boxtimes y}\F_{2}(i_{z'})\Psi_{z'}\F_{1}(i^{*}_{z'} S') \\
& = \Psi_{x\boxtimes y}\F_{1}(S');
\end{align*}

\item for any $x,y\in\irr(\G)$, by condition~\ref{item:power3},
\begin{align*}
\iota^{2}_{x,y}(\Psi_{x} \otimes \Psi_{y}) & = \iota^{2}_{x,y}(\F_{2}(\omega^{*}_{x}) \otimes \F_{2}(\omega^{*}_{y}))(\psi_{k_{x}} \otimes \psi_{k_{y}})(\F_{1}(\omega_{x})\otimes\F_{1}(\omega_{y})) \\
& = \F_{2}(\omega^{*}_{x} \otimes \omega^{*}_{y})\iota^{2}_{k_{x},k_{y}}(\psi_{k_{x}} \otimes \psi_{k_{y}})(\F_{1}(\omega_{x})\otimes\F_{1}(\omega_{y})) \\
& = \F_{2}(\omega^{*}_{x} \otimes \omega^{*}_{y})\psi_{k_{x}+k_{y}}\iota^{1}_{k_{x},k_{y}}(\F_{1}(\omega_{x})\otimes\F_{1}(\omega_{y})) \\
& = \F_{2}(\omega^{*}_{x} \otimes \omega^{*}_{y})\psi_{k_{x}+k_{y}}\F_{1}(\omega_{x}\otimes\omega_{y})\iota^{1}_{x,y} \\
& = \Psi_{x\boxtimes y}\iota^{1}_{x,y};
\end{align*}

\item\label{item:D_computation} for any $x,y\in\irr(\G)$ and $i=1,2$,
\[
\F_{i}(\omega^{*}_{x})(\rop^{k_{x},k_{l}}_{\F_{i}(\omega_{y})(b_{i})})^{*} = (\rop^{x,y}_{b_{i}})^{*}\F_{i}(\omega^{*}_{x} \otimes \omega^{*}_{y}), \quad \text{for each } b_{i} \in \F_{i}(y),
\]
thus, using condition~\ref{item:power4}, it holds
\begin{align*}
\Psi_{x}(\rop^{x,y}_{b})^{*}\F_{1}(\omega^{*}_{x} \otimes \omega^{*}_{y}) & = \Psi_{x}\F_{1}(\omega^{*}_{x})(\rop^{k_{x},k_{y}}_{\F_{1}(\omega_{y})(b)})^{*} \\
& = \F_{2}(\omega^{*}_{x})\psi_{k_{x}}\F_{1}(\omega_{x}\omega^{*}_{x})(\rop^{k_{x},k_{y}}_{\F_{1}(\omega_{y})(b)})^{*} \\
& = \F_{2}(\omega^{*}_{x})\F_{2}(\omega_{x}\omega^{*}_{x})\psi_{k_{x}}(\rop^{k_{x},k_{y}}_{\F_{1}(\omega_{y})(b)})^{*} \\
& = \F_{2}(\omega^{*}_{x})(\rop^{k_{x},k_{y}}_{(\psi_{k_{y}}\F_{1}(\omega_{y}))(b)})^{*}\psi_{k_{x}+k_{y}} \\
& = \F_{2}(\omega^{*}_{x})(\rop^{k_{x},k_{y}}_{\F_{2}(\omega_{y})(\Psi_{y}(b))})^{*}\psi_{k_{x}+k_{y}} \\
& = (\rop^{x,y}_{\Psi_{y}(b)})^{*}\F_{2}(\omega^{*}_{x} \otimes \omega^{*}_{y})\psi_{k_{x}+k_{y}} \\
& = (\rop^{x,y}_{\Psi_{y}(b)})^{*}\Psi_{x\boxtimes y}\F_{1}(\omega^{*}_{x} \otimes \omega^{*}_{y}),
\end{align*}
which implies
\[
\Psi_{x}(\rop^{x,y}_{b})^{*} = (\rop^{x,y}_{\Psi_{y}(b)})^{*}\Psi_{x\boxtimes y},
\]
for each $b \in \F_{1}(y)$.
\end{enumerate}

Then, it is straightforward to check that using the conditions above one can prove that the collection $\Psi = \{\Psi_{v}\}_{v \in \rep(\G)}$ yields a natural morphism between $\F_{1}$ and $\F_{2}$ verifying $\Psi_{u^{\boxtimes n}} = \psi_{n}$ for all $n\in\N$.

Suppose now that the collection $\{\psi_{n}\}_{n\in\N}$ satisfy condition~\ref{item:power5}. Since for any $x,y\in\irr(\G)$ and $i=1,2$,
\[
\F_{i}(\omega^{*}_{y})(\lop^{k_{x},k_{y}}_{\F_{i}(\omega_{x})(a_{i})})^{*} = (\lop^{x,y}_{a_{i}})^{*}\F_{i}(\omega^{*}_{x} \otimes \omega^{*}_{y}),
\]
for each $a_{i} \in \F_{i}(x)$, then using a similar computation as the item~\eqref{item:D_computation}, it holds
\[
\Psi_{y}(\lop^{x,y}_{a})^{*} = (\lop^{x,y}_{\Psi_{x}(a)})^{*}\Psi_{x\boxtimes y},
\]
for each $a \in \F_{1}(x)$. Again, it is straightforward to check that the last implies the condition~\eqref{eq:natural_modular_preserving} for the natural morphism $\Psi$.

Finally, if each $\psi_{n}$ is unitary isomorphism, follows from \eqref{eq:condition_1} and \eqref{eq:condition_2}, that $\Psi_{v}$ is a unitary isomorphism for each $v\in\rep(\G)$, i.e. $\Psi$ yields a natural equivalence. The converse statement follows directly since $\Psi_{u^{\boxtimes n}} = \psi_{n}$ for each $n\in\N$.
\end{proof}

\begin{prop}\label{prop:power_transformation_YD_proved}
Let $\F_{i}: \rep(\G) \to \hil_{f}$ be two weak unitary tensor functors endowed each one with a compatible collection $\{{}^{i}\mathcal{A}^{w}_{v}\}_{v,w\in\rep(\G)}$ and let $\psi_{n}:\F_{1}(u^{\boxtimes n}) \to \F_{2}(u^{\boxtimes n})$ be maps for all $n\in\N$. Set ${}^{i}\mathrm{a}_{k} = \F_{i}(T^{*}_{F} \otimes \id_{k+1}){}^{i}\mathcal{A}^{u}_{u^{\boxtimes k}}$ for any $k\in\N$ and $i=1,2$. Assume that the collection $\{\psi_{n}\}_{n\in\N}$ satisfy conditions \ref{item:power1}, \ref{item:power2}, \ref{item:power3}, \ref{item:power4} and the condition
\begin{enumerate}[label=\textup{(N6)}]
\item\label{item:power6} $\psi_{k+2}{}^{1}\mathrm{a}_{k} = {}^{2}\mathrm{a}_{k}\psi_{k}$, for any $k,l\in\N$.
\end{enumerate}
Then, the natural morphism $\Psi:\F_{1}\nt\F_{2}$ verifying $\Psi_{u^{\boxtimes n}} = \psi_{n}$ for all $n\in\N$, found by Proposition~\ref{prop:power_transformation}, satisfy
\[
\Psi_{\bar{w}\boxtimes v \boxtimes w}{}^{1}\mathcal{A}^{w}_{v} = {}^{2}\mathcal{A}^{w}_{v}\Psi_{v},
\]
for all $v,w\in\rep(\G)$.
\end{prop}
\begin{proof}
For each $j=1,2$, for simplification, set ${}^{j}\mathrm{a}^{l}_{k} := \F_{j}(t^{*}_{l} \otimes \id_{k+l}){}^{j}\mathcal{A}^{u^{\boxtimes l}}_{u^{\boxtimes k}}$ for all $k,l\in\N$, where $t_{l} = T^{\otimes l}_{F}$. First, notice that ${}^{j}\mathrm{a}^{1}_{k} = {}^{j}\mathrm{a}_{k}$ and by induction ${}^{j}\mathrm{a}^{l+1}_{k} = {}^{j}\mathrm{a}^{l}_{k+2}{}^{j}\mathrm{a}_{k}$ for any $k,l\in\N$. If we suppose that $\psi_{k+2l}{}^{1}\mathrm{a}^{l}_{k} = {}^{2}\mathrm{a}^{l}_{k}\psi_{k}$ for any $k,l\in\N$, it follows
\begin{align*}
\psi_{k+2(l+1)}{}^{1}\mathrm{a}^{l+1}_{k} & = \psi_{(k+2)+2l}{}^{1}\mathrm{a}^{l}_{k+2}{}^{1}\mathrm{a}_{k}  = {}^{2}\mathrm{a}^{l}_{k+2}\psi_{k+2}{}^{1}\mathrm{a}_{k} = {}^{2}\mathrm{a}^{l+1}_{k}\psi_{k}.
\end{align*}
for any $k,n\in\N$. Then, the condition~\ref{item:power6} implies by induction that
\[
\psi_{k+2l}{}^{1}\mathrm{a}^{l}_{k} = {}^{2}\mathrm{a}^{l}_{k}\psi_{k}
\]
for any $k,l\in\N$.

Now, recall that given $x,y \in \irr(\G)$ and isometric intertwiners $\omega_{x}\in\mor_{\G}(x,u^{\boxtimes k_{x}})$, $\omega_{y}\in\mor_{\G}(y,u^{\boxtimes k_{y}})$, it holds
\[
{}^{j}\mathcal{A}^{y}_{x} = \F_{j}(\bar{\omega}^{*}_{y}t_{k_{y}} \otimes \omega^{*}_{x} \otimes \omega^{*}_{y}){}^{j}\mathrm{a}^{k_{y}}_{k_{x}}\F_{j}(\omega_{x}),
\]
and given $v,w\in\rep(\G)$ with irreducible decompositions $v \cong \oplus x$, $w \cong \oplus y$ via isometric intertwiners $i_{x}\in\mor_{\G}(x,v)$, $i_{y}\in\mor_{\G}(y,w)$, it holds 
\[
{}^{j}\mathcal{A}^{w}_{v} = \sum_{x \prec v,y \prec w}\F_{j}(\bar{i}_{y} \otimes i_{x} \otimes i_{y}){}^{j}\mathcal{A}^{y}_{x}\F_{j}(i^{*}_{x}).
\]
Hence, keeping the notations given in the proof of Proposition~\ref{prop:power_transformation}, we have
\begin{align*}
{}^{2}\mathcal{A}^{y}_{x}\Psi_{x} & = \F_{2}(\bar{\omega}^{*}_{y}t_{k_{y}} \otimes \omega^{*}_{x} \otimes \omega^{*}_{y}){}^{2}\mathrm{a}^{k_{y}}_{k_{x}}\F_{2}(\omega_{x}\omega^{*}_{x})\psi_{k_{x}}\F_{1}(\omega_{x}) \\
& = \F_{2}(\bar{\omega}^{*}_{y}t_{k_{y}} \otimes \omega^{*}_{x} \otimes \omega^{*}_{y}){}^{2}\mathrm{a}^{k_{y}}_{k_{x}}\psi_{k_{x}}\F_{1}(\omega_{x}\omega^{*}_{x})\F_{1}(\omega_{x}) \\
& = \F_{2}(\bar{\omega}^{*}_{y}t_{k_{y}} \otimes \omega^{*}_{x} \otimes \omega^{*}_{y})\psi_{k_{x}+2k_{y}}{}^{1}\mathrm{a}^{k_{y}}_{k_{x}}\F_{1}(\omega_{x}) \\
& = \Psi_{\bar{y} \boxtimes x \boxtimes y}\F_{1}(\bar{\omega}^{*}_{y}t_{k_{y}} \otimes \omega^{*}_{x} \otimes \omega^{*}_{y}){}^{1}\mathrm{a}^{k_{y}}_{k_{x}}\F_{1}(\omega_{x}) \\
& = \Psi_{\bar{y} \boxtimes x \boxtimes y}{}^{1}\mathcal{A}^{y}_{x},
\end{align*}
and thus
\begin{align*}
{}^{2}\mathcal{A}^{w}_{v}\Psi_{v} & = \sum_{x,x' \prec v,y \prec w}\F_{2}(\bar{i}_{y} \otimes i_{x} \otimes i_{y}){}^{2}\mathcal{A}^{y}_{x}\F_{2}(i^{*}_{x})\F_{2}(i_{x'})\Psi_{x'}\F_{1}(i^{*}_{x'}) \\
& = \sum_{x \prec v,y \prec w}\F_{2}(\bar{i}_{y} \otimes i_{x} \otimes i_{y}){}^{2}\mathcal{A}^{y}_{x}\Psi_{x}\F_{1}(i^{*}_{x}) \\
& = \sum_{x \prec v,y \prec w}\F_{2}(\bar{i}_{y} \otimes i_{x} \otimes i_{y})\Psi_{\bar{y} \boxtimes x \boxtimes y}{}^{1}\mathcal{A}^{y}_{x}\F_{1}(i^{*}_{x}) \\
& = \sum_{x \prec v,y \prec w}\Psi_{\bar{w} \boxtimes v \boxtimes w}\F_{1}(\bar{i}_{y} \otimes i_{x} \otimes i_{y}){}^{1}\mathcal{A}^{y}_{x}\F_{1}(i^{*}_{x}) \\
& = \Psi_{\bar{w} \boxtimes v \boxtimes w}{}^{1}\mathcal{A}^{w}_{v}.
\end{align*}
\end{proof}

\section{Complements on computations with planar tangles}\label{appendix:A-tangles}

For any $k,k' \in \N$ satisfying $k' \geq k \geq 2$, set $\e^{k'}_{k} := I^{k'}_{k}\circ\e^{k}$ which is a $k'$-tangle. Given $k,l \in \N$, consider now the following $(k+l)$-tangle with no internal boxes
\[
\tilde{A}(k,l) := \left\{
\begin{array}{cl}
\uu^{l} &, \text{ if } k = 0_{\pm} ; \\
\uu^{k} &, \text{ if } l = 0_{\pm} ; \\
\displaystyle\prod^{l}_{j=1}\prod^{k}_{i=1}\e^{k+l}_{k+j-i+1}& \text{, otherwise}. 
\end{array}
\right.
\]

\begin{rem}
We are using the simplify notation
\[
\displaystyle\prod^{l}_{j=1}\prod^{k}_{i=1}\e^{k+l}_{k+j-i+1} := M^{k+l}_{(l)}\circ (M^{k+l}_{(k)}\circ (\e^{k+l}_{k+j-i+1})^{k}_{i=1})^{l}_{j=1} 
\]
for all $k,l\in \N^{*}$. For example, we have
\begin{align*}
\displaystyle\prod^{3}_{j=1}\prod^{2}_{i=1}\e^{k+l}_{k+j-i+1} & = M^{5}_{(3)}\circ (M^{5}_{(2)}\circ(\e^{5}_{2+j-i+1})^{2}_{i=1})^{3}_{j=1} \\
& = M^{5}_{(3)}\circ (M^{5}_{(2)}\circ(\e^{5}_{j+2},\e^{5}_{j+1}))^{3}_{j=1} \\
& = M^{5}_{(3)}\circ (M^{5}_{(2)}\circ(\e^{5}_{3},\e^{5}_{2}),M^{5}_{(2)}\circ(\e^{5}_{4},\e^{5}_{3}),M^{5}_{(2)}\circ(\e^{5}_{5},\e^{5}_{4})) \\
& = M^{5}_{(6)}\circ (\e^{5}_{3},\e^{5}_{2},\e^{5}_{4},\e^{5}_{3},\e^{5}_{5},\e^{5}_{4})
\end{align*}
and
\begin{align*}
\displaystyle\prod^{2}_{j=1}\prod^{3}_{i=1}\e^{k+l}_{k+j-i+1} & = M^{5}_{(2)}\circ (M^{5}_{(3)}\circ(\e^{5}_{3+j-i+1})^{3}_{i=1})^{2}_{j=1} \\
& = M^{5}_{(2)}\circ (M^{5}_{(3)}\circ(\e^{5}_{j+3},\e^{5}_{j+2},\e^{5}_{j+1}))^{2}_{j=1} \\
& = M^{5}_{(2)}\circ (M^{5}_{(3)}\circ(\e^{5}_{4},\e^{5}_{3},\e^{5}_{2}),M^{5}_{(3)}\circ(\e^{5}_{5},\e^{5}_{4},\e^{5}_{3})) \\
& = M^{5}_{6}\circ (\e^{5}_{4},\e^{5}_{3},\e^{5}_{2},\e^{5}_{5},\e^{5}_{4},\e^{5}_{3}).
\end{align*}
\end{rem}

\begin{rem}
Consider $k,l\in\N^{*}$. Intuitively $\tilde{A}(k,l)$ is built as a concatenation of $l$ blocks formed by Jones tangles, where each block contains exactly $k$ Jones tangles and they are order in a decreasing way on its colors. The first element of the first block of $\tilde{A}(k,l)$ is the Jones $(k+1)$-tangle $\e^{k+1}$. If $\tilde{A}(k,l)$ has more than two blocks, then the following rule is used: if the first element of a block is a Jones $n$-tangle then the first element of the next block is a Jones $(n+1)$-tangle.
\end{rem}

Given a planar algebra $\P$. Since $\P$ is an algebra over the (coloured) planar operad, $Z^{\P}_{\tilde{A}(k,l)}: \C \to \P_{k+l}$ denotes the linear map associated with the tangle $\tilde{A}(k,l)$ and
\[
\tilde{a}(k,l) := Z^{\P}_{\tilde{A}(k,l)}(1) = \left\{
\begin{array}{cl}
1_{\P_{l}} & \text{if } k = 0_{\pm}, \\
1_{\P_{k}} & \text{if } l = 0_{\pm}, \\
\displaystyle\prod^{l}_{j=1}\prod^{k}_{i=1}Z^{\P}_{\e^{k+l}_{k+j-i+1}}(1) & \text{otherwise}.
\end{array}
\right.
\]
yields an element of $\P_{k+l}$. The main result of this appendix is to give useful results about the tangles $\tilde{A}$. In order to do that, we are going to prove algebraic relations for the elements $\tilde{a}$.

\begin{lem}\label{lem:commutativity}
For any $l \geq 2$, $k\in\N$ it follows the equality of $(k+l)$-tangles
\[
M^{k+l}\circ (\e^{k+l},I^{k+l}_{k}) = M^{k+l}\circ (I^{k+l}_{k}, \e^{k+l}).
\]
In particular, given a planar algebra $\P$ it holds
\[
Z^{\P}_{\e^{k+l}}(1)\iota^{k+l}_{k}(x) = \iota^{k+l}_{k}(x)Z^{\P}_{\e^{k+l}}(1),
\]
for any $l\geq 2$, $k\in\N$ and $x \in \P_{k}$.
\end{lem}
\begin{proof}
It follows from a straightforward graphical calculus verification.
\end{proof}

We are going to start defining some auxiliar tangles. Let $s,n\in\N$ such that $s\geq n\geq 1$, set
\begin{equation}\tag{CC'}\label{eq:defi_C_C'}
C(s,n) := \prod^{n}_{i=1}\e^{s+1-n+i} \quad\text{and}\quad C'(s,n) := \prod^{n}_{i=1}\e^{s+2-i},
\end{equation}
which are $(s+1)$-tangles with no internal boxes. Observe that $C(s,n)^{\dagger} = C'(s,n)$,
\[
C(s+1,n) = C(s,n-1)\e^{s+2}, \qquad C(s,n) = \e^{s-n+2}C(s,n-1);
\]
\[
C'(s+1,n) = \e^{s+2}C'(s,n-1), \qquad C'(s,n) = C'(s,n-1)\e^{s-n+2},
\]
for $s\geq n\geq 2$, and $C(s,1) = \e^{s+1} = C'(s,1)$. Then, it is not complicated to see that
\begin{equation}\tag{GCC'}\label{eq:defi_C_C'_graphic}
C(s,n) = %
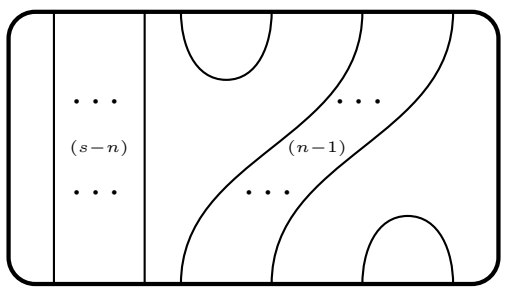
\begin{tikzpicture}[scale=0.6,baseline=5ex]
\def \rw {3}	
\def \rh {3}	
\def \s {\rw/3}	
\def \p {\s/3}	
\def \e {0.2}	
\def \l {0.5}	
\def \ch {\rh/4}

\begin{scope}[shift={(\l,0)}]
\draw (0,0) -- ++(0,\rh);
\path (\p,2*\rh/3) -- ++(\p,0) node[scale=0.8, midway] {$\cdots$};
\path (\p,\rh/2) -- ++(\p,0) node[scale=0.6, midway] {$\scriptscriptstyle(s-n)$};
\path (\p,\rh/3) -- ++(\p,0) node[scale=0.8, midway] {$\cdots$};
\draw (\s,0) -- ++(0,\rh);
\end{scope}	

\begin{scope}[shift={(\l+\s+2*\e,0)}]
\coordinate (t1) at (0,\rh);
\coordinate (t2) at (\s,\rh);
\coordinate (t3) at (2*\s,\rh);
\coordinate (t4) at (\rw,\rh);
\coordinate (b1) at (0,0);
\coordinate (b2) at (\s,0);
\coordinate (b3) at (2*\s,0);
\coordinate (b4) at (\rw,0);

\draw (t3) to[out=-90,in=90] (b1);
\path (2*\s-\p,2*\rh/3) -- ++(2*\p,0) node[scale=0.8, midway] {$\cdots$};
\path (\s+\p,\rh/2) -- ++(\p,0) node[scale=0.6, midway] {$\scriptscriptstyle(n-1)$};
\path (\s-\p,\rh/3) -- ++(2*\p,0) node[scale=0.8, midway] {$\cdots$};
\draw (t4) to[out=-90,in=90] (b2);

\draw (t1) to[out=-90,in=180] ++(\s/2,-\ch) to[out=0,in=-90] (t2);
\draw (b3) to[out=90,in=180] ++(\s/2,\ch) to[out=0,in=90] (b4);
\end{scope}




\draw[thick,rounded corners=5pt] (0,0) rectangle (\l+\s+2*\e+\rw+\l,\rh);
\end{tikzpicture}
\quad\text{and}\quad C'(s,n) = %
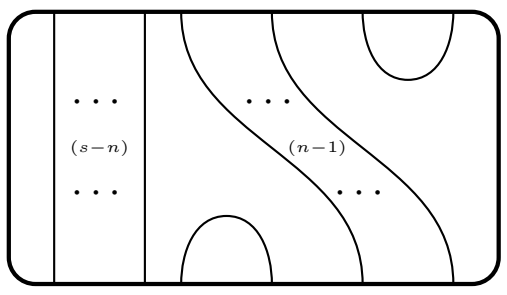
\begin{tikzpicture}[scale=0.6,baseline=5ex]
\def \rw {3}	
\def \rh {3}	
\def \s {\rw/3}	
\def \p {\s/3}	
\def \e {0.2}	
\def \l {0.5}	
\def \ch {\rh/4}

\begin{scope}[shift={(\l,0)}]
\draw (0,0) -- ++(0,\rh);
\path (\p,2*\rh/3) -- ++(\p,0) node[scale=0.8, midway] {$\cdots$};
\path (\p,\rh/2) -- ++(\p,0) node[scale=0.6, midway] {$\scriptscriptstyle(s-n)$};
\path (\p,\rh/3) -- ++(\p,0) node[scale=0.8, midway] {$\cdots$};
\draw (\s,0) -- ++(0,\rh);
\end{scope}	

\begin{scope}[shift={(\l+\s+2*\e,0)}]
\coordinate (t1) at (0,\rh);
\coordinate (t2) at (\s,\rh);
\coordinate (t3) at (2*\s,\rh);
\coordinate (t4) at (\rw,\rh);
\coordinate (b1) at (0,0);
\coordinate (b2) at (\s,0);
\coordinate (b3) at (2*\s,0);
\coordinate (b4) at (\rw,0);

\draw (t1) to[out=-90,in=90] (b3);
\path (\s-\p,2*\rh/3) -- ++(2*\p,0) node[scale=0.8, midway] {$\cdots$};
\path (\s+\p,\rh/2) -- ++(\p,0) node[scale=0.6, midway] {$\scriptscriptstyle(n-1)$};
\path (2*\s-\p,\rh/3) -- ++(2*\p,0) node[scale=0.8, midway] {$\cdots$};
\draw (t2) to[out=-90,in=90] (b4);

\draw (b1) to[out=90,in=180] ++(\s/2,\ch) to[out=0,in=90] (b2);
\draw (t3) to[out=-90,in=180] ++(\s/2,-\ch) to[out=0,in=-90] (t4);
\end{scope}

\draw[thick,rounded corners=5pt] (0,0) rectangle (\l+\s+2*\e+\rw+\l,\rh);
\end{tikzpicture}
\,,
\end{equation}
where the marked point is always the leftmost top point. These auxiliar tangles allows to give another description for the elements $\tilde{a}(k,l)$ for any $k,l\in\N^{*}$: Indeed, considering
\[
c(s,n) := Z^{\P}_{C(s,n)}(1) = \prod^{n}_{i=1}Z^{\P}_{\e^{s+1}_{s+1-n+i}}(1), \quad c'(s,n) := Z^{\P}_{C'(s,n)}(1) = \prod^{n}_{i=1}Z^{\P}_{\e^{s+1}_{s+2-i}}(1),
\]
we have by definition
\[
\tilde{a}(k,l) = \displaystyle\prod^{l}_{j=1}\prod^{k}_{i=1}Z^{\P}_{\e^{k+l}_{k+j-i+1}}(1) = \displaystyle\prod^{l}_{j=1}\iota^{k+l}_{k+j}(c'(k+j-1,k));
\]
on the other hand, as we will show later
\[
\tilde{a}(k,l) = \displaystyle\prod^{k}_{j=1}\iota^{k+l}_{l-j+k+1}(c(l-j+k,l)).
\]


\begin{lem}\label{lem:decomposition_a}
For any $n,k,l\in\N^{*}$, we have
\begin{equation*}
\tilde{a}(n+k,l) = \left(\prod^{l}_{t=1}\prod^{n}_{i=1}Z^{\P}_{\e^{n+k+l}_{n+k+t-i+1}}(1)\right)\iota^{n+k+l}_{k+l}(\tilde{a}(k,l)).
\end{equation*}
In particular,
\[
\tilde{a}(1+k,l) = c(k+l,l)\tilde{a}(k,l).
\]
\end{lem}
\begin{proof}
First, observe that
\begin{align*}
\tilde{a}(n+k,l) & = \prod^{l}_{j=1}\prod^{n+k}_{i=1}Z^{\P}_{\e^{n+k+l}_{n+k+j-i+1}}(1) \\
& = \prod^{l}_{j=1}\left(\prod^{n}_{i=1}Z^{\P}_{\e^{n+k+l}_{n+k+j-i+1}}(1)\right)\left(\prod^{n+k}_{i=n+1}Z^{\P}_{\e^{n+k+l}_{n+k+j-i+1}}(1)\right),
\end{align*}
then, we can write
\[
\tilde{a}(n+k,l) = \prod^{l}_{j=1}\tilde{a}(j)b(j) = \tilde{a}(1)\left[\prod^{l-1}_{t=1}b(t)\tilde{a}(t+1)\right]b(l),
\]
where
\[
\tilde{a}(j) := \prod^{n}_{i=1}Z^{\P}_{\e^{n+k+l}_{n+k+j-i+1}}(1) \quad\text{and}\quad b(j) := \prod^{n+k}_{i=n+1}Z^{\P}_{\e^{n+k+l}_{n+k+j-i+1}}(1).
\]
Since
\begin{align*}
\min_{1\leq i\leq n}\{n+k+(t+t')-i+1\} - \max_{n+1\leq i\leq n+k}\{n+k+t-i+1\} 
= t' + 1,
\end{align*}
it follows by Lemma~\ref{lem:commutativity} that
\[
b(t)\tilde{a}(t+t')=\tilde{a}(t+t')b(t)
\]
for any $1 \leq t \leq l-1$ and $1\leq t' \leq l-t$. Then
\begin{align*}
\tilde{a}(n+k,l) 
& = \tilde{a}(1)\left[\prod^{l-1}_{t=1}\tilde{a}(t+1)\right]\left[\prod^{l-1}_{t=1}b(t)\right]b(l) = \left[\prod^{l}_{t=1}\tilde{a}(t)\right]\left[\prod^{l}_{t=1}b(t)\right].
\end{align*}
Finally, observe that
\[
\prod^{l}_{t=1}\tilde{a}(t) = \prod^{l}_{t=1}\prod^{n}_{i=1}Z^{\P}_{\e^{n+k+l}_{n+k+t-i+1}}(1)
\]
and
\[
\prod^{l}_{t=1}b(t) = \prod^{l}_{t=1}\prod^{n+k}_{i=n+1}Z^{\P}_{\e^{n+k+l}_{n+k+t-i+1}}(1) = \prod^{l}_{t=1}\prod^{k}_{i=1}Z^{\P}_{I^{n+k+l}_{k+l}\circ\e^{k+l}_{k+t-i+1}}(1) = \iota^{n+k+l}_{k+l}(\tilde{a}(k,l)),
\]
the last equalities imply the statement of the lemma.
\end{proof}

\begin{lem}\label{lem:multiplication_a}
For any $n,k,l\in\N$, we have
\begin{equation*}
\iota^{n+k+l}_{n+k}(\tilde{a}(n,k))\iota^{n+k+l}_{k}(x)\tilde{a}(n+k,l) = \tilde{a}(n,k+l)\iota^{n+k+l}_{k}(x)\iota^{n+k+l}_{k+l}(\tilde{a}(k,l)).
\end{equation*}
for all $x \in \P_{k}$.
\end{lem}
\begin{proof}
The proof is trivial if $nkl = 0_{+}$. Now fix $n,k,l \in \N^{*}$ and $x\in\P_{k}$. First observe that
\[
\tilde{a}(n,k+l)= \iota^{n+k+l}_{n+k}(\tilde{a}(n,k))\left(\prod^{k+l}_{j=k+1}\prod^{n}_{i=1}Z^{\P}_{\e^{n+k+l}_{n+j-i+1}}(1)\right)
\]
then because $x\in\P_{K}$ and
\[
\min\{n+j-i+1: k+1 \leq j\leq k+l, 1\leq i \leq n\} \geq k+2
\]
then
\begin{align*}
\tilde{a}(n,k+l)\iota^{n+k+l}_{k}(x) & = \iota^{n+k+l}_{n+k}(\tilde{a}(n,k))\iota^{n+k+l}_{k}(x)\left(\prod^{k+l}_{j=k+1}\prod^{n}_{i=1}Z^{\P}_{\e^{n+k+l}_{n+j-i+1}}(1)\right) \\
& = \iota^{n+k+l}_{n+k}(\tilde{a}(n,k))\iota^{n+k+l}_{k}(x)\left(\prod^{l}_{t=1}\prod^{n}_{i=1}Z^{\P}_{\e^{n+k+l}_{n+k+t-i+1}}(1)\right).
\end{align*}
Hence, by Lemma~\ref{lem:decomposition_a}, it follows
\begin{align*}
\iota^{n+k+l}_{n+k}(\tilde{a}(n,k))\iota^{n+k+l}_{k}(x)\tilde{a}(n+k,l) 
& = \tilde{a}(n,k+l)\iota^{n+k+l}_{k}(x)\iota^{n+k+l}_{n+k}(\tilde{a}(k,l)).
\end{align*}
\end{proof}

\begin{lem}\label{lem:involution_a}
If $\P$ is a planar $*$-algebra, we have additionally
\begin{equation*}
\tilde{a}(k,l)^{*} = \tilde{a}(l,k),
\end{equation*}
for any $k,l\in\N$.
\end{lem}
\begin{proof}
If $kl\neq 0_{+}$, then
\begin{align*}
\tilde{a}(k,l)^{*} & = \left(\prod^{l}_{j=1}\prod^{k}_{i=1}Z^{\P}_{\e^{k+l}_{k+j-i+1}}(1)\right)^{*} = \prod^{1}_{j=l}\prod^{1}_{i=k}Z^{\P}_{\e^{k+l}_{k+j-i+1}}(1)^{*} \\
& = \prod^{1}_{j=l}\prod^{1}_{i=k}Z^{\P}_{\e^{k+l}_{l+(k+1-i)-(l+1-j)+1}}(1) = \prod^{l}_{j'=1}\prod^{k}_{i'=1}Z^{\P}_{\e^{k+l}_{l+i'-j'+1}}(1).
\end{align*}
The equality above shows that $\tilde{a}(k,k)^{*} = \tilde{a}(k,k)$ for any $k\in\N$. Now, we claim that
\[
\tilde{a}(k+l,k)^{*} = \tilde{a}(k,k+l)
\]
for any $k\in\N^{*}$ and $l\in\N$. Indeed, fixed $k\geq 1$ and $l\in\N$, on one hand
\begin{align*}
\tilde{a}(k,k+l+1) & = \prod^{k+l+1}_{j=1}\prod^{k}_{i=1}Z^{\P}_{\e^{2k+l+1}_{k+j-i+1}}(1) \\
& = \left(\prod^{k+l}_{j=1}\prod^{k}_{i=1}Z^{\P}_{\e^{2k+l+1}_{k+j-i+1}}(1)\right)\left(\prod^{k}_{i=1}Z^{\P}_{\e^{2k+l+1}_{k+k+l+1-i+1}}(1)\right) \\
& = \iota^{2k+l+1}_{2k+l}(\tilde{a}(k,k+l))c'(2k+l,k) \\
& = \iota^{2k+l+1}_{2k+l}(\tilde{a}(k,k+l))c(2k+l,k)^{*}.
\end{align*}
On the other hand, by Lemma~\ref{lem:decomposition_a},
\begin{align*}
\tilde{a}(k+l+1,k) & = \tilde{a}(1+(k+l),k) 
= c(2k+l,k)\iota^{2k+l+1}_{2k+l}(\tilde{a}(k+l,k)).
\end{align*}
Finally, if $\tilde{a}(k+l,k)^{*} = \tilde{a}(k,k+l)$, then
\begin{align*}
\tilde{a}(k,k+l+1)^{*} & = 
c(2k+l,k)\iota^{2k+l+1}_{2k+l}(\tilde{a}(k,k+l)^{*}) \\
& = c(2k+l,k)\iota^{2k+l+1}_{2k+l}(\tilde{a}(k+l,k)) \\
& = \tilde{a}(k+l+1,k),
\end{align*}
which imply by mathematical induction, the affirmation of our claim. Additionally, as direct consequence we have $\tilde{a}(k,k+l)^{*} = (\tilde{a}(k+l,k)^{*})^{*} = \tilde{a}(k+l,k)$ for any $k\in\N^{*}$ and $l\in\N$.
\end{proof}

Using the algebraic relations above, we obtain the main result about the tangles $\tilde{A}$.

\begin{prop}
For any $k,l\in\N$, we have
\begin{equation}\tag{AT1}\label{eq:picture_til_A}
\tilde{A}(k,l) = %
\left\{
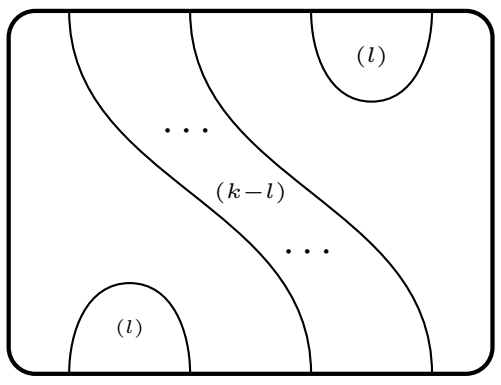
\begin{array}{cl}
\begin{tikzpicture}[scale=0.8,baseline=7ex]
\def \rw {3}	
\def \rh {3}	
\def \s {\rw/3}	
\def \p {\s/3}	
\def \e {0.2}	
\def \l {0.5}	
\def \ch {\rh/4}

\begin{scope}[shift={(\l,0)}]
\coordinate (t1) at (0,\rh);
\coordinate (t2) at (\s,\rh);
\coordinate (t3) at (2*\s,\rh);
\coordinate (t4) at (\rw,\rh);
\coordinate (b1) at (0,0);
\coordinate (b2) at (\s,0);
\coordinate (b3) at (2*\s,0);
\coordinate (b4) at (\rw,0);

\draw (t1) to[out=-90,in=90] (b3);
\path (\s-\p,2*\rh/3) -- ++(2*\p,0) node[scale=0.8, midway] {$\cdots$};
\path (\s+\p,\rh/2) -- ++(\p,0) node[scale=0.8, midway] {$\scriptscriptstyle(k-l)$};
\path (2*\s-\p,\rh/3) -- ++(2*\p,0) node[scale=0.8, midway] {$\cdots$};
\draw (t2) to[out=-90,in=90] (b4);

\draw (b1) to[out=90,in=180] ++(\s/2,\ch) to[out=0,in=90] (b2);
\path (\p,\rh/8) -- ++(\p,0) node[scale=0.7, midway] {$\scriptscriptstyle(l)$};
\draw (t3) to[out=-90,in=180] ++(\s/2,-\ch) to[out=0,in=-90] (t4);
\path (2*\s+\p,7*\rh/8) -- ++(\p,0) node[scale=0.8, midway] {$\scriptscriptstyle(l)$};
\end{scope}

\draw[thick,rounded corners=5pt] (0,0) rectangle (\rw+2*\l,\rh);
\end{tikzpicture}
& \text{if } k \geq l, \\ \\
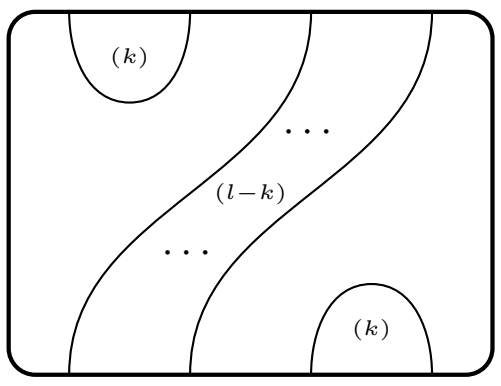
\begin{tikzpicture}[scale=0.8,baseline=7ex]
\def \rw {3}	
\def \rh {3}	
\def \s {\rw/3}	
\def \p {\s/3}	
\def \e {0.2}	
\def \l {0.5}	
\def \ch {\rh/4}

\begin{scope}[shift={(\l,0)}]
\coordinate (t1) at (0,\rh);
\coordinate (t2) at (\s,\rh);
\coordinate (t3) at (2*\s,\rh);
\coordinate (t4) at (\rw,\rh);
\coordinate (b1) at (0,0);
\coordinate (b2) at (\s,0);
\coordinate (b3) at (2*\s,0);
\coordinate (b4) at (\rw,0);

\draw (t3) to[out=-90,in=90] (b1);
\path (2*\s-\p,2*\rh/3) -- ++(2*\p,0) node[scale=0.8, midway] {$\cdots$};
\path (\s+\p,\rh/2) -- ++(\p,0) node[scale=0.8, midway] {$\scriptscriptstyle(l-k)$};
\path (\s-\p,\rh/3) -- ++(2*\p,0) node[scale=0.8, midway] {$\cdots$};
\draw (t4) to[out=-90,in=90] (b2);

\draw (t1) to[out=-90,in=180] ++(\s/2,-\ch) to[out=0,in=-90] (t2);
\path (\p,7*\rh/8) -- ++(\p,0) node[scale=0.8, midway] {$\scriptscriptstyle(k)$};
\draw (b3) to[out=90,in=180] ++(\s/2,\ch) to[out=0,in=90] (b4);
\path (2*\s+\p,\rh/8) -- ++(\p,0) node[scale=0.8, midway] {$\scriptscriptstyle(k)$};
\end{scope}

\draw[thick,rounded corners=5pt] (0,0) rectangle (\rw+2*\l,\rh);
\end{tikzpicture}
& \text{if } k \leq l. 
\end{array}
\right.
\end{equation}
Moreover, the planar tangles $\tilde{A}$ satisfy
\small
\begin{equation}\tag{AT2}\label{eq:multiplication_til_A}
M^{n+k+l}_{(3)}\circ(I^{n+k+l}_{n+k}\circ\tilde{A}(n,k),I^{n+k+l}_{k},\tilde{A}(n+k,l)) = M^{n+k+l}_{(3)}\circ(\tilde{A}(n,k+l),I^{n+k+l}_{k},I^{n+k+l}_{k+l}\circ\tilde{A}(k,l))
\end{equation}
\normalsize
and
\begin{equation}\tag{AT3}\label{eq:involution_til_A}
\tilde{A}(k,l)^{\dagger} = \tilde{A}(l,k)
\end{equation}
for all $n,k,l\in\N$.
\end{prop}
\begin{proof}
Equality~\eqref{eq:multiplication_til_A} and equality~\eqref{eq:involution_til_A} follow directly from Lemma~\ref{lem:multiplication_a} and Lema~\ref{lem:involution_a}, respectively. Now, suppose $k\geq l$. By Lemma~\ref{lem:decomposition_a}, we know that
\[
\tilde{A}(k+1,l) = M^{l+k+1}\circ(C(k+l,l), I^{l+k+1}_{l+k}\circ \tilde{A}(k,l)),
\]
and
\[
\tilde{A}(k,l+1) = M^{l+k+1}\circ(I^{l+k+1}_{l+k}\circ \tilde{A}(k,l),C'(k+l,k)).
\]
From these equalities, the proof of the first case of the equality~\eqref{eq:picture_til_A} follows by mathematical induction. Now suppose $k<l$. Since $\tilde{A}(k,l) = \tilde{A}(l,k)^{\dagger}$, then using the result above, and the fact that the adjoint of a tangle is obtain by flipping the tangle with respect to a horizontal axis with the appropriated change of position of the marked points, the result is complete.
\end{proof}

\bibliographystyle{smfplain}
\bibliography{planar}

\end{document}